\documentclass[11pt]{article}
\usepackage[english]{babel}
\usepackage[T1]{fontenc}
\usepackage[utf8]{inputenc}
\usepackage{amsbsy}
\usepackage{amsmath}
\usepackage{amssymb}
\usepackage{amsfonts}
\usepackage{amsthm}
\usepackage{bm}
\usepackage{graphicx}
\usepackage[active]{srcltx}
\usepackage{upgreek}

\newcommand{\bell}{\bm{\ell}}
\newcommand{\blambda}{\bm{\lambda}}

\newcommand{\C}{\mathbb{C}}

\newcommand{\R}{\mathbb{R}}

\newcommand{\boA}{\mathcal{A}}
\newcommand{\boB}{\mathcal{B}}
\newcommand{\boC}{\mathcal{C}}
\newcommand{\boD}{\mathcal{D}}
\newcommand{\boE}{\mathcal{E}}

\newcommand{\boH}{\mathcal{H}}
\newcommand{\boI}{\mathcal{I}}
\newcommand{\boJ}{\mathcal{J}}

\newcommand{\boL}{\mathcal{L}}
\newcommand{\boM}{\mathcal{M}}
\newcommand{\boN}{\mathcal{N}}
\newcommand{\boO}{\mathcal{O}}

\newcommand{\boQ}{\mathcal{Q}}
\newcommand{\boR}{\mathcal{R}}
\newcommand{\boS}{\mathcal{S}}
\newcommand{\boT}{\mathcal{T}}

\newcommand{\boV}{\mathcal{V}}

\newcommand{\boX}{\mathcal{X}}

\newcommand{\goc}{\mathfrak{c}}

\newcommand{\gop}{\mathfrak{p}}

\newtheorem{corollary}{Corollary}
\newtheorem{lemma}[corollary]{Lemma}
\newtheorem{proposition}[corollary]{Proposition}
\newtheorem{remark}[corollary]{Remark}
\newtheorem{theorem}{Theorem}
\newtheorem{step}{Step}
\newtheorem*{theorem*}{Theorem}
\theoremstyle{definition}
\newtheorem*{merci}{Acknowledgments}

\theoremstyle{remark}

\begin{document}

\title{Solitonic travelling waves for the Gross-Pitaevskii equation \\ in a strip}
\author{
\renewcommand{\thefootnote}{\arabic{footnote}} Philippe Gravejat\footnotemark[1]~ and Shrish Parmeshwar\footnotemark[2]}
\footnotetext[1]{CY Cergy Paris Universit\'e, Laboratoire Analyse, G\'eom\'etrie, Mod\'elisation (UMR CNRS 8088), F-95302 Cergy-Pontoise, France. E-mail: {\tt philippe.gravejat@cyu.fr}}
\footnotetext[2]{Department of Mathematical Sciences, University of Bath, Bath, BA2 7AY, United Kingdom. E-mail: {\tt sp667@bath.ac.uk}}
\maketitle

\begin{abstract}
We provide a perturbative construction of solitonic travelling waves for the Gross-Pitaev\-skii equation on a strip supplemented with Neumann boundary conditions. These special solutions are characterized by the propagation of an exponentially decaying profile at a fixed speed along the axis of the strip. Given any non-zero subsonic speed, we show their emergence from the one-dimensional dark solitons for explicit critical widths of the strip depending on the speed. This complements a first work~\cite{AftGrSa1} in which the stationary case was addressed and the corresponding solitonic vortices were built from the one-dimensional black soliton.
\end{abstract}

\section{Introduction}
\label{sec:intro}

Let $\boS_\ell$ denote the two-dimensional strip $\R \times (0, \ell)$ of positive width $\ell$. On this strip, the Gross-Pitaevskii equation writes as
$$
i \partial_t \Psi + \Delta \Psi + \Psi \big( 1 - |\Psi|^2 \big) = 0,
$$
for a time-dependent complex-valued function $\Psi : \boS_\ell \times \R \to \C$. In Physics, this equation appears as a classical model for giving account of various phenomenons, typically Bose-Einstein condensation~\cite{Gross1, Pitaevs1}, superfluidity~\cite{Coste1}, or dark solitons in nonlinear optics~\cite{KivsLut1}. Analyzing this equation on the strip is specifically motivated by recent experiments in elongated condensates in which solitonic vortices were observed (see e.g.~\cite{DSTPDLF1} and the references therein). In these experiments, the confinement to an elongated geometry is actually induced by an elongated harmonic trap. Restricting the geometry to the strip $\boS_\ell$ is a first, but simplifying, step in order to rigorously account for the creation of solitonic structures in these experiments. 

These structures are related to the complete integrability by means of the inverse scattering transform of the Gross-Pitaevskii equation on the line $\R$~\cite{ShabZak2}. This equation is known to have special solutions $\Psi_c$ called dark solitons, which propagate at a given speed $c$ without being distorted. These travelling wave solutions take the form
$$
\Psi_c(x, t): = S_c(x + c t),
$$
for speeds $c \in(- \sqrt{2}, \sqrt{2})$, and for explicit nonlinear profiles
\begin{equation}
\label{def:S_c}
S_c(x) := \sqrt{2} \omega_c \tanh \big( \omega_c \, x) - \frac{i c}{\sqrt{2}}, \quad \forall x \in \R,
\end{equation}
where we have set
$$
\omega_c := \frac{\sqrt{2 - c^2}}{2}.
$$
Here the critical speed $\sqrt{2}$ is the sound speed of the Gross-Pitaevskii equation, in other words the minimal group velocity for the linearized equation around the constant solutions of modulus one. Note that, due to the invariances by translation and constant phase shift of the equation, these dark solitons actually generate a three-parameter family of special solutions corresponding to the nonlinear profiles
$$
R_{c, a, \theta}(x) := S_c(x - a) \, e^{i\theta},
$$
for $(c , a, \theta) \in (- \sqrt{2}, \sqrt{2}) \times \R^2$.

Dark solitons are known to be stable structures for the Gross-Pitaevskii equation on the line. More precisely, they were proved to be both orbitally and asymptotically stable along the flow of this equation~\cite{BetGrSa2, BeGrSaS1, BetGrSm2, GravSme1, CuccJen1}. This property originates in the fact that they can be constructed as minimizers of the Hamiltonian of the equation, the Ginzburg-Landau energy
$$
E(\psi) := \int_\R \Big( \frac{1}{2} |\psi'|^2 + \frac{1}{4} \big( 1 - |\psi|^2 \big) ^2\Big),
$$
under a fixed momentum. In this claim, the momentum refers to a rigorously defined quantity (see e.g.~\cite{BetGrSa2, BeGrSaS1}) corresponding to the formal expression
$$
p(\psi) = \int_\R \text{Re} \big( i \psi' \, \bar{\psi} \big).
$$

As a consequence of the minimizing nature of the soliton $S_c$, one can describe rather well the spectral properties of the (one-dimensional) linearized operator $\boL_c$ around this soliton, which is given by
\begin{equation}
\label{eq:L-c}
\boL_c(U) := - i c U' - U'' - U \big( 1 - |S_c|^2 \big) + 2 \text{Re} \big( U \, \bar{S}_c \big) S_c.
\end{equation}
In Appendix~\ref{sec:spectral} below, we prove this operator to have a unique negative eigenvalue, which is given by the explicit formula
\begin{equation}
\label{def:lambda-c}
- \lambda_c := - \Big( \sqrt{1 - 2 \omega_c^2 + 4 \omega_c^4} - 1 + \omega_c^2 \Big).
\end{equation}
Moreover, the kernel of this operator is spanned by the geometric invariances of the equation, i.e. by the derivative $S_c'$ accounting for the invariance by translation, and by the function $i S_c$ accounting for the invariance by constant phase shift.

For $c = 0$, that is in the stationary case corresponding to the black soliton
$$
S_0(x) = \tanh \Big( \frac{x}{\sqrt{2}} \Big),
$$
the eigenspace corresponding to the negative eigenvalue $- \lambda_0 = - 1/2$ is explicitly spanned by the function
$$
\chi_0(x) = \frac{1}{\cosh \big( \frac{x}{\sqrt{2}} \big)}.
$$
In~\cite{AftGrSa1}, this latter property was used to construct rigorously solitonic vortices for the Gross-Pitaevskii equation on the strip $\boS_\ell$, when the width $\ell$ is close to the critical widths
$$
\ell_k := \sqrt{2} \pi k,
$$
whatever the integer $k \geq 1$ is. More precisely, it was proved in~\cite{AftGrSa1} that there exist positive numbers $\delta_k$ such that, for $\ell \in (\ell_k, \ell_k + \delta_k)$, there exists a stationary solution $\Psi_k^\ell$ to the Gross-Pitaevskii equation supplemented with Neumann boundary conditions, which satisfies the following properties.

First this solution bifurcates from the black soliton $S_0$ in the sense that it depends smoothly on the width $\ell$, and that it satisfies
$$
\Psi_k^\ell(x, y) = S_0(x) + i \, \Lambda \, \sqrt{\frac{\ell - \ell_k}{\ell_k}} \, \chi_0(x) \, \cos \Big( \frac{\pi k y}{\ell} \Big) + \boO \Big( \ell - \ell_k \Big),
$$
in $W^{2, \infty}(\boS_\ell)$ as $\ell \to \ell_k$, for a universal positive number $\Lambda$. As a consequence, there exists a universal positive number $\boE$ such that the energy of $\Psi_k^\ell$ can be expanded as
$$
E(\Psi_k^\ell) = E(S_0) - \frac{(\ell - \ell_k)^2}{\ell_k} \, \boE + \boO \Big( (\ell - \ell_k)^\frac{5}{2} \Big),
$$
as $\ell \to \ell_k$.

Second, for $\ell \in (\ell_k, \ell_k + \min \{ \delta_k, k \, \delta_1 \big\})$, the solution $\Psi_k^\ell$ is obtained from the solution $\Psi_1^{\ell/k}$ by applying the geometric transformation
$$
\Psi_k^\ell \Big( x , y + \frac{j \, \ell}{k} \Big) = R^j \Psi_1^\frac{\ell}{k} \big( x, y \big), \quad \forall (x, y) \in \R \times \Big( 0, \frac{\ell}{k} \Big),
$$
for any $0 \leq j \leq k - 1$, where we have set
$$
R \Psi(x, y) = \Psi(x, \ell - y), \quad \forall (x, y) \in \R \times \Big( 0, \frac{\ell}{k} \Big).
$$
Since the solution $\Psi_1^\ell$ is shown to have a single zero, which is a vortex of degree $- 1$ located at $(0, \ell/2)$, the function $\Psi_k^\ell$ has exactly $k$ vortices, located on the line $x = 0$ at the ordinates $y_j = \ell \, (2 j + 1)/(2 k)$ for $0 \leq j < k$, and with degree $(- 1)^{j + 1}$. This property explains the name of solitonic vortices, which is commonly given to the stationary solutions $\Psi_k^\ell$.

Our main goal in the sequel is to extend the previous construction of these solitonic vortices to the {\it construction of solitonic travelling waves with non-zero speeds $c \in (- \sqrt{2}, \sqrt{2})$}, which similarly bifurcate from the dark solitons $S_c$ for critical widths $\ell_{k, c}$.

In order to provide a rigorous framework for this construction, we now introduce the natural energy set for the Gross-Pitaevskii equation on the strip
$$
\boX(\boS_\ell) := \big\{ \psi \in L_\text{loc}^1(\boS_\ell, \C) : \nabla \psi \in L^2(\boS_\ell) \text{ and } 1 - |\psi|^2 \in L^2(\boS_\ell) \big\},
$$
on which the Ginzburg-Landau energy is well-defined. For $\sigma > 0$, we also consider the space of functions with uniform exponential decay at rate $\sigma$ in the direction $x$
$$
L_\sigma^\infty(\boS_\ell) := \big\{ \psi \in L^\infty(\boS_\ell, \C) : (x, y) \mapsto \psi(x, y) \, e^{\sigma |x|} \in L^\infty(\boS_\ell) \big\},
$$
and similarly, the space of bounded functions with first and second order derivatives decaying exponentially in the direction $x$ at rate $\sigma$
$$
Z_\sigma^{2, \infty}(\boS_\ell) := \big\{ \psi \in L^\infty(\boS_\ell, \C) : \nabla \psi \in L_\sigma^\infty(\boS_\ell) \text{ and } D^2 \psi \in L_\sigma^\infty(\boS_\ell) \big\}.
$$
Note that the functions in the space $Z_\sigma^{2, \infty}(\boS_\ell)$ do not necessarily decay exponentially in the direction $x$. A typical example of such a behaviour is given by the dark solitons $S_c$, which have non-zero limits at infinity.

With these notations at hand, we can state our main result.

\begin{theorem}
\label{thm:main}
(i) For $c \in (-\sqrt{2}, \sqrt{2})$, $c \neq 0$, and $k \geq 1$, set
\begin{equation}
\label{def:ell-c}
\ell_{c, k} := \frac{\pi \, k}{\sqrt{\lambda_c}}.
\end{equation}
There exist two positive numbers $\delta_{c, k}$ and $\sigma_{c, k}$ such that there exists a smooth branch $\ell \mapsto \Psi_{c, k}^\ell$ from $(\ell_{c, k}, \ell_{c, k} + \delta_{c, k})$ to $Z_{\sigma_{c, k}}^{2, \infty}(\boS_\ell)$ of solutions $\Psi_{c, k}^\ell$ to the travelling wave equation
\begin{equation}
\label{eq:TW-c}
i c \partial_x \Psi + \Delta \Psi + \Psi \big( 1 - |\Psi|^2 \big) = 0 \quad \text{ on } \boS_\ell,
\end{equation}
with Neumann boundary conditions
\begin{equation}
\label{eq:cond-Neumann}
\partial_y \Psi(x, 0) = \partial_y \Psi(x, \ell) = 0, \quad \forall x \in \R.
\end{equation}
The functions $\Psi_{c, k}^\ell$ are also in $\boX(\boS_\ell)$, and the maps $\ell \mapsto \nabla \Psi_{c, k}^\ell$ and $\ell \mapsto 1 - |\Psi_{c, k}^\ell|^2$ are smooth with values into $L^2(\boS_\ell)$. 

\noindent (ii) The real part of the solution $\Psi_{c, k}^\ell$ is odd with respect to the variable $x$, while its imaginary part is even, that is
\begin{equation}
\label{eq:symmetry}
\Psi_{c, k}^\ell(- x, y) = - \bar{\Psi}_{c, k}^\ell(x, y), \quad \forall (x, y) \in \boS_\ell.
\end{equation}
When $|\ell - \ell_{c, k}| < \delta_{c, k}$, the functions $S_c$, $\Psi_{c, k}^\ell$ and $\bar{\Psi}_{- c, k}^\ell$ are the only solutions to~\eqref{eq:TW-c} and~\eqref{eq:cond-Neumann}, which satisfy this symmetry in a neighbourhood in $\boX(\boS_\ell) \cap Z_{\sigma_{c, k}}^{2, \infty}(\boS_\ell)$ of the dark soliton $S_c$. When $\ell \in (\ell_{c, k} - \delta_{c, k}, \ell_{c, k}]$, the dark soliton $S_c$ is therefore the unique solution of this form in this neighbourhood.

\noindent (iii) For $\ell \in (\ell_{c, 1}, \ell_{c, 1} + \delta_{c, 1})$, the travelling wave solution $\Psi_{c, 1}^\ell$ satisfies
\begin{equation}
\label{eq:R-symm-1}
\Psi_{- c, 1}^\ell = R \bar{\Psi}_{c, 1}^\ell. 
\end{equation}
Moreover, for $k \geq 2$, there exists a number $\tau_{c, k} \in (0, \min \{ \delta_{c, k}, k \, \delta_{c, 1} \}]$ such that, for $\ell \in (\ell_{c, k}, \ell_{c, k} + \tau_{c, k})$, the solution $ \Psi_{c, k}^\ell$ writes in terms of the solution $\Psi_{c, 1}^{\ell/k}$ according to the symmetry
\begin{equation}
\label{eq:R-symm-k}
\Psi_{c, k}^\ell \Big( x , y + \frac{j \, \ell}{k} \Big) = R^j \Psi_{c, 1}^\frac{\ell}{k} \big( x, y \big), \quad \forall 0 \leq j \leq k - 1 \text{ and } \forall (x, y) \in \R \times \Big( 0, \frac{\ell}{k} \Big).
\end{equation}

\noindent (iv) There exists a positive number $\kappa_c$ such that
\begin{equation}
\label{eq:expand-Psi-c}
\Psi_{c, k}^\ell(x, y) = S_c(x) + \kappa_c \, \sqrt{\frac{\ell - \ell_{c, k}}{\ell_{c, k}}} \, \chi_{c}(x) \, \cos \Big( \frac{\pi k y}{\ell} \Big) + \boO \Big( \ell - \ell_{c, k} \Big) \quad \text{ in } Z^{2, \infty}(\boS_\ell),
\end{equation}
as $\ell \to \ell_{c, k}$.
\end{theorem}

\begin{remark}
\label{rem:depend-ell}
The dependence on the width $\ell$ of the solutions $\Psi_{c, k}^\ell$ is intrinsic in the sense that their construction depends on the number $\ell$, but it is also related to their definition on strips $\boS_\ell$ depending on $\ell$. It is naturally possible to define these solutions on a fixed strip, but we believe that our choice to consider them on different strips clarifies the exposition of Theorem~\ref{thm:main}.

However, the nature of their smoothness with respect to $\ell$ is then unclear since these functions are valued in function spaces depending on $\ell$. In order to make rigorous the smoothness statements above, we actually have to fix the strip under consideration by setting for instance
$$
\tilde{\Psi}_{c, k}^\ell(x, z) := \Psi_{c, k}^\ell \Big( x, \frac{\ell \, z}{\ell_{c, k}} \Big), \quad \forall (x, z) \in \boS_{\ell_{c, k}},
$$
and then writing that the map $\ell \mapsto \tilde{\Psi}_{c, k}^\ell$ is smooth from $(\ell_{c, k}, \ell_{c, k} + \delta_{c, k})$ to $Z_{\sigma_{c, k}}^{2, \infty}(\boS_{\ell_{c, k}})$ (and similarly for the maps $\ell \mapsto \nabla \tilde{\Psi}_{c, k}^\ell$ and $\ell \mapsto 1 - |\tilde{\Psi}_{c, k}^\ell|^2$ with values into $L^2(\boS_{\ell_{c, k}})$).
\end{remark}

\begin{remark}
\label{rem:parity-c}
When $\Psi$ is a travelling wave solution to the Gross-Pitaevskii equation with speed $c$, its complex conjugate $\bar{\Psi}$ is a travelling wave solution with speed $- c$. As a consequence of this observation, and of the proof of Theorem~\ref{thm:main}, the numbers $\delta_{- c, k}$ and $\sigma_{- c, k}$ can be chosen equal to the numbers $\delta_{c, k}$ and $\sigma_{c, k}$. In this case, the travelling wave solution $\Psi_{- c, k}^\ell$ is well-defined for a width $\ell$ as soon as the travelling wave solution $\Psi_{c, k}^\ell$ is well-defined for this width.

It is then natural to ask for the relation between the travelling wave solutions $\Psi_{- c, k}^\ell$ and $\Psi_{c, k}^\ell$. We could have imposed the property that one of these travelling wave solutions is the complex conjugate of the other one. In the previous statement, we actually fix the definition of both these travelling wave solutions by imposing that the number $\kappa_c$ in~\eqref{eq:expand-Psi-c} is positive.

For this choice, it follows from~\eqref{eq:R-symm-1} and~\eqref{eq:R-symm-k} that the travelling wave solution $\Psi_{- c, k}^\ell$ is equal to the function $R \bar{\Psi}_{c, k}$ when the integer $k$ is odd. When this integer is even, it is not so direct to relate these two travelling wave solutions, but we can check from~\eqref{eq:R-symm-1} and~\eqref{eq:R-symm-k} that
$$
\Psi_{- c, k}^\ell \Big( x , y + \frac{j \, \ell}{k} \Big) = R^{j + 1} \bar{\Psi}_{c, 1}^\frac{\ell}{k} \big( x, y \big), \quad \forall 0 \leq j \leq k - 1 \text{ and } \forall (x, y) \in \R \times \Big( 0, \frac{\ell}{k} \Big).
$$
\end{remark}

\begin{remark}
The introduction of the number $\tau_{c, k}$ in Statement $(iii)$ is a technical artefact of our proof. We believe this number to be equal to $\delta_{c, k}$, which should in turn be equal to $k \, \delta_{c, 1}$. The proof of formula~\eqref{eq:R-symm-k} is indeed related to the uniqueness result given by the application of the Banach fixed point theorem in Proposition~\ref{prop:fixed-point} below. This result holds when $\ell$ is close enough to $\ell_{c, k}$, but the nature of this closeness could depend on the integer $k$ in this statement. This explains why we have possibly to decrease the interval of widths for which formula~\eqref{eq:R-symm-k} does hold. 
\end{remark}

Due to the fact that the travelling wave solutions $\Psi_{c, k}^\ell$ belong to the space $Z_{\sigma_{c, k}}^{2, \infty}(\boS_\ell)$, they necessarily have limits at infinity, which are of modulus one since these solutions have finite energy. Moreover their decay with respect to these limits is exponential. This property is reminiscent from the exponential decay of the dark solitons, but differs from the algebraic decay of the finite energy travelling waves in the whole plane (see~\cite{Graveja3, Graveja5, Graveja6}). This motivates the name of solitonic travelling waves, which is commonly given to these special solutions.

As a consequence of this observation, Theorem~\ref{thm:main} appears as the natural extension of the perturbative construction of stationary solitonic vortices in~\cite{AftGrSa1} to the case of solitonic travelling waves with arbitrary subsonic speed. This construction relies on a similar bifurcation approach, again based on a Lyapunov-Schmidt reduction, though some parts of the proof are different. We refer to the main elements in the proof below for more detail about this approach, and also about the differences with the one in~\cite{AftGrSa1}.

In Physics, solitonic travelling waves were numerically observed and theoretically investigated in~\cite{KomiPap3, BraMuMa1} in the context of three-dimensional elongated Bose-Einstein condensates with harmonic trapping. This geometry is naturally more relevant with respect to the recent experiments on Bose-Einstein condensates (see e.g.~\cite{DSTPDLF1} and the references therein). Most of our analysis can be extended with little modification to three-dimensional strips of the form $\R \times (0, \ell) \times (0, \ell')$. Similarly it might be extended to elongated harmonic traps in dimensions two and three (although such an extension would be more subtle). In particular, we believe that the spectral mechanism underlying the emergence of the solitonic travelling waves from dark solitons is essentially the same in all these situations.

This mechanism is related to the property that the eigenvalues of the two-dimensional linearized operator around the dark soliton $S_c$ decrease when the width $\ell$ of the strip increases. For the critical values $\ell_{c, k}$, one eigenvalue becomes equal to zero, and the corresponding additional eigenfunction in the kernel of this linearized operator creates a new branch of travelling wave solutions for widths slightly larger to $\ell_{c, k}$, which are shown to be solitonic travelling waves. Note that for these larger widths, the linearized operator around the dark soliton $S_c$ has an additional negative eigenvalue, while the linearized operator around the solitonic travelling waves is only expected to have an additional null direction, which is given by its derivative with respect to the transverse variable $y$. In this sense, the solitonic travelling waves are more stable than the dark solitons, a fact which was already pointed out numerically in~\cite{KomiPap3,BraMuMa1}.

At a mathematical level, it is also possible to construct solitonic travelling waves by finding critical points of the energy $E$ under a fixed momentum $p$, the speed of the travelling wave then being the Lagrange multiplier corresponding to this constrained critical point. In this direction, the minimization of the energy under this constraint was solved in~\cite{deLGrSm2, deLGrSm1} (see also~\cite{MariMur1}). As in Theorem~\ref{thm:main}, critical widths appear below which all minimizing travelling waves are dark solitons and above which they cannot only depend on the $x$ variable. A natural question is to relate these critical widths with the widths $\ell_{c, k}$ in Theorem~\ref{thm:main}. When the speed $c$ is zero, this question was solved in~\cite{AftaNgu1}. For any width $\ell \in (0, \ell_{0,1}]$, the black soliton is the unique minimizing stationary solution, and it is no more for $\ell > \ell_{0, 1}$.

Finally it is also natural to ask about the evolution of the branches of solitonic travelling waves for larger widths. Again in the stationary case, a complete branch of solitonic stationary solutions was built in~\cite{AftaSan1} by an alternative variational argument. It would be of interest to investigate the same question for non zero speeds, in particular, to analyze to what extent possible reconnections between different branches can hold.

\section{Main elements in the proof of Theorem~\ref{thm:main}}
\label{sec:sketch}

Given a non-zero subsonic speed $c$, the strategy for proving Theorem~\ref{thm:main} is similar to the one developed in~\cite{AftGrSa1} for constructing the solitonic vortices in the case $c = 0$. Benefiting from the spectral description of the linearized operator $\boL_c$ in Appendix~\ref{sec:spectral}, the main ingredient in the proof is to apply a Lyapunov-Schmidt reduction to the decomposition of the travelling wave equation~\eqref{eq:TW-c} in Fourier sectors.

Our main goal is indeed to construct a solution $\Psi$ to this equation under the form of a perturbation of the dark soliton $S_c$. Since this equation is complemented with the Neumann boundary conditions, it is natural to extend it as a $2 \ell$-periodic even function with respect to the transverse variable $y$. Taking into account the one-dimensional nature of the dark soliton, it is also natural to search for the solution under the form
$$
\Psi(x, y) = \Psi_0(x) + W(x, y),
$$
where $\Psi_0$ will eventually be a {\it one-dimensional} perturbation of the function $S_c$, while $W$ will be a small transverse perturbation. Finally it is helpful to take into account the intrinsic symmetries of the dark soliton, which reduce to the identity
\begin{equation}
\label{eq:sym-S-c}
S_c(- x) = - \overline{S_c(x)},
\end{equation}
in view of~\eqref{def:S_c}.

This brief analysis leads to introduce as in~\cite{AftGrSa1} the doubled symmetrized strip $\boD_\ell := \R \times (- \ell, \ell)$, the corresponding energy set
$$
\boX(\boD_\ell) := \big\{ \psi \in L_\text{loc}^1(\boD_\ell, \C) : \nabla \psi \in L^2(\boD_\ell) \text{ and } 1 - |\psi|^2 \in L^2(\boD_\ell) \big\},
$$
as well as the {\it symmetric} subset $\boX_s(\boD_\ell)$ containing the functions $\psi \in \boX(\boD_\ell)$, which satisfy the following conditions
\begin{equation}
\label{eq:sym-funct}
\psi(x, - y) = \psi(x, y) = - \overline{\psi(- x, y)}, \quad \forall (x, y) \in \boD_\ell.
\end{equation}
Note that in the sequel, we will similarly add a subscript $s$ for denoting the subset $X_s(\boD_\ell)$ of a function set $X(\boD_\ell)$, corresponding to the functions $\psi \in X(\boD_\ell)$ which satisfy the symmetry conditions in~\eqref{eq:sym-funct} (at least almost everywhere).

Considering without further ado the functions $\psi \in \boX(\boD_\ell)$ as $2 \ell$-periodic functions with respect to the $y$ variable, and taking advantage of the corresponding Fourier theory, we can decompose them under the form $\psi(x, y) = \psi_0(x) + w(x, y)$, where
$$
\psi_0(x) := \frac{1}{\ell} \int_0^\ell \psi(x, y) \, dy,
$$
is the zeroth Fourier mode of the function $\psi$ with respect to the $y$ variable. Imposing this definition for the one-dimensional function $\psi_0$, we derive from the Poincar\'e-Wirtinger inequality that the function $w$ is actually in $H^1(\boD_\ell)$, which simplifies the technical analysis in the sequel. We can also check that the function $\psi_0$ belongs to the one-dimensional energy set
$$
\boX(\R) := \big\{ \psi \in L_\text{loc}^1(\R, \C) : \psi' \in L^2(\R) \text{ and } 1 - |\psi|^2 \in L^2(\R) \big\}.
$$

When the function $\psi$ additionally satisfies the symmetries in~\eqref{eq:sym-funct}, the function $w$ reduces to the sum of the other even Fourier modes, that is
\begin{equation}
\label{eq:dec-Fourier}
w(x, y) := \sum_{k = 1}^\infty w_k(x) \, \cos \Big( \frac{\pi k y}{\ell} \Big),
\end{equation}
with
\begin{equation}
\label{def:w-k}
w_k(x) := \frac{2}{\ell} \int_0^\ell \psi(x, y) \, \cos \Big( \frac{\pi k y}{\ell} \Big) \, dy.
\end{equation}
Note that in this case, all the functions $\psi_0$ and $w_k$ satisfy the symmetry property in~\eqref{eq:sym-S-c} for the dark soliton. As for the doubled strip $\boD_\ell$ just above, we will denote by $X_s(\R)$ the subset of a function set $X(\R)$ corresponding to the functions $\psi \in X(\R)$ satisfying this symmetry property (again at least almost everywhere).

Decomposing a possible solution to the travelling wave equation as $\Psi = \Psi_0 + W$, we can rewrite this equation as the system
\begin{equation}
\label{eq:sys-TW-c}
\begin{cases}
- i c \Psi_0' - \Psi_0'' - \Psi_0 \big( 1 - |\Psi_0|^2 \big) = - F_0, \\
- i c \partial_x W - \Delta W - W \big( 1 - |\Psi_0|^2 \big) + 2 \text{Re} \big( W \bar{\Psi}_0 \big) \Psi_0 = - F + F_0,
\end{cases}
\end{equation}
where we have set
\begin{equation}
\label{def:F-0}
F := 2 \text{Re} \big( W \bar{\Psi}_0 \big) W + |W|^2 \big( \Psi_0 + W \big), \quad \text{ and } \quad F_0(x) := \frac{1}{\ell} \int_0^\ell F(x, y) \, dy.
\end{equation}
In order to construct a solution to the previous system, we observe that the right-hand sides of the two previous equations depend on quadratic and cubic powers of the small transverse perturbation $W$. As a consequence, we can apply a fixed point argument once we have inverted the left-hand sides and established some Lipschitz continuity for the corresponding inverses. This leads to the following five main steps in the proof of Theorem~\ref{thm:main}.

\subsection{Inversion of the first equation in~\eqref{eq:sys-TW-c}}
\label{sub:invert-first}

Our strategy to invert this first equation is different from the one followed in~\cite{AftGrSa1} in the case $c =0$. Instead of inverting this equation nonlinearly by a variational argument, we now invert it linearly after transforming the equation nonlinearly. Beyond the fact that this new procedure provides a further insight on this inversion problem, it presents the advantage of simplifying the inversion process.

Our nonlinear transformation of the equation relies on the hydrodynamical formulation of the Gross-Pitaevskii equation (see e.g.~\cite{CarDaSa1, Mohamad1}). When a function $\psi$ in the energy set $\boX(\R)$ does not vanish on the line, we can lift it as $\psi := |\psi| \exp(i \theta)$, where the real-valued phase function $\theta$ is continuous on the line. The natural hydrodynamical variables, at least for the inversion which we have in mind, are then defined by
$$
N := 1 - |\psi|^2, \quad \text{ and } \quad V := \theta'.
$$
The function $N$ naturally belongs to $H^1(\R)$, while the function $V$ is in $L^2(\R)$. In particular, the counterpart of the energy set $\boX(\R)$ in the hydrodynamical formulation is the non-vanishing set
$$
\boN\boV(\R) := \Big\{ (N, V) \in H^1(\R) \times L^2(\R) : \max_{x \in \R} \, N(x) < 1 \Big\}, 
$$
which we can endow with the canonical norm of the product space $H^1(\R) \times L^2(\R)$. The maximum in the previous definition is well-defined due to the Sobolev embedding theorem of $H^1(\R)$ in the space of continuous bounded functions $\boC_b^0(\R)$. Moreover the condition on this maximum guarantees that the modulus $|\psi| = \sqrt{1 - N}$ is bounded from below by some positive number, which is helpful for establishing a correspondence between the original and hydrodynamical formulations.

An example of non-vanishing function with finite energy is given by the dark soliton $S_c$ for $c \neq 0$. The corresponding hydrodynamical soliton is given by the pair $Q_c := (N_c, V_c)$, with
\begin{equation}
\label{def:N-V-c}
N_c(x) = \frac{2 \, \omega_c^2}{\cosh(\omega_c \, x)^2}, \quad \text{ and } \quad V_c(x) = \frac{c \omega_c^2}{\cosh(\omega_c \, x)^2 - 2 \, \omega_c^2}.
\end{equation}
These formulae can be derived from the hydrodynamical version of the dark soliton equation, which can be reduced to the system~\footnote{Note the analogy between the ordinary differential equation for the function $N_c$ in this system and the one for the function $N_0$ in~\eqref{eq:N-0}.}
\begin{equation}
\label{eq:N-V-c}
\begin{cases}
- N_c'' + (2 - c^2) N_c - 3 N_c^2 = 0, \\
\displaystyle V_c = \frac{c \, N_c}{2 (1 - N_c)}.
\end{cases}
\end{equation}

As a consequence of the Sobolev embedding theorem for the function $|\psi|^2 - |S_c|^2$, observe here that any function $\psi$ in a neighbourhood of the dark soliton $S_c$ for the distance $d_\boX$ given by
$$
d_\boX \big( \psi_1, \psi_2 \big)^2 := \big\| \psi_1' - \psi_2' \big\|_{L^2(\R)}^2 + \big\| |\psi_1|^2 - |\psi_2|^2 \big\|_{L^2(\R)}^2 + \big| \psi_1(0) - \psi_2(0) \big|^2,
$$
does not vanish on the line, so that the corresponding hydrodynamical pair $Q := (N, V)$ is well-defined in $\boN\boV(\R)$. In particular, we can look for a solution to the first equation in~\eqref{eq:sys-TW-c} under the hydrodynamical form $\Psi_0 := \sqrt{1 - N_0} \, e^{i \theta_0}$, where the functions $N_0$ and $\theta_0$ are expected to be of class $\boC^2$ on the line, when the function $F_0$ is supposed to be continuous on $\R$. 

In this case, we are allowed to multiply this equation by the functions $\Psi_0'$ and $i \Psi_0$ in order to obtain
$$
\Big( \frac{1}{4} N_0^2 - \frac{1}{2} \big| \Psi_0' \big|^2 \Big)' = - \text{Re} \big( \Psi_0' \, \bar{F}_0 \big),
$$
and
$$
\Big( \text{Re} \big( i \Psi_0' \, \bar{\Psi}_0 \big) + \frac{c}{2} N_0 \Big)' = - \text{Re} \big( i \, \Psi_0 \, \bar{F}_0 \big).
$$
At this stage, it follows, e.g. from~\cite{Gerard2}, that any function in the energy set $\boX(\R)$ is bounded. Due to the fact that the function $\Psi_0$ has finite energy, the function $N_0$ therefore belongs to $H^1(\R)$. When the function $\Psi_0$ solves the first equation in~\eqref{eq:sys-TW-c}, and the function $F_0$ is assumed to be in $L^2(\R)$, the derivative $\Psi_0'$ is also in $H^1(\R)$. As a consequence of the Sobolev embedding theorem, both these functions tend to $0$ at $\pm \infty$. In particular, we can integrate the two previous equations in order to obtain
\begin{equation}
\label{eq:pre-N-0}
\big| \Psi_0' \big|^2 = \frac{1}{2} N_0^2 + 2 G_0, \quad \text{ and } \quad \text{Re} \big( i \Psi_0' \, \bar{\Psi}_0 \big) = - \frac{c}{2} N_0 - H_0,
\end{equation}
where we have set
\begin{align}
\label{def:G-0}
G_0(x) & := \int_{- \infty}^x \text{Re} \big( \Psi_0'(t) \, \bar{F}_0(t) \big) \, dt = - \int_x^{+ \infty} \text{Re} \big( \Psi_0'(t) \, \bar{F}_0(t) \big) \, dt, \\
\label{def:H-0}
H_0(x) & := \int_{- \infty}^x \text{Re} \big( i \, \Psi_0(t) \, \bar{F}_0(t) \big) \, dt = - \int_x^{+ \infty} \text{Re} \big( i \, \Psi_0(t) \, \bar{F}_0(t) \big) \, dt.
\end{align}
Note here that both the functions $G_0$ and $H_0$ are well-defined when the function $F_0$ is in $L^1(\R) \cap L^2(\R)$. Moreover, the identities in the previous definitions necessarily hold when both the functions $\Psi_0$ and $F_0$ are supposed to satisfy the symmetry properties in~\eqref{eq:sym-S-c} of the dark soliton $S_c$. 

Since $\text{Re}(i \Psi_0' \, \bar{\Psi}_0) = - (1 - N_0) \, V_0$, with $V_0 := \theta_0'$, we can rewrite the second identity in~\eqref{eq:pre-N-0} as
\begin{equation}
\label{eq:V-0}
\frac{c}{2} N_0 - \big( 1 - N_0 \big) V_0 = - H_0.
\end{equation}
As a consequence, the computation of the function $V_0$ from the functions $N_0$ and $H_0$ is completely explicit.

Concerning the function $N_0$, we can differentiate it twice and invoke the first equation in~\eqref{eq:sys-TW-c} in order to obtain
$$
- N_0'' = - 2 c \text{Re} \big( i \Psi_0' \, \bar{\Psi}_0 \big) - 2 N_0 + 2 N_0^2 + 2 \text{Re} \big( \Psi_0 \, \bar{F}_0 \big) + 2 \big| \Psi_0' \big|^2.
$$
Introducing the two equations in~\eqref{eq:pre-N-0} in the previous equation, we are finally led to
\begin{equation}
\label{eq:N-0}
- N_0'' + \big( 2 - c^2 \big) N_0 - 3 N_0^2 = J_0 := 2 \text{Re} \big( \Psi_0 \, \bar{F}_0 \big) + 4 G_0 + 2 c H_0.
\end{equation}

When the function $N_0 := N_c + n$ is a perturbation of the function $N_c$, we can rewrite the previous equation as
\begin{equation}
\label{eq:boN}
\boN_c(n) := - n'' + \big( 2 - c^2 \big) n - 6 N_c \, n = 3 n^2 + J_0.
\end{equation}
The Sturm-Liouville operator $\boN_c$ in the left-hand side of this equation is self-adjoint on $L^2(\R)$, with domain $H^2(\R)$. By the Weyl criterion, its essential spectrum is equal to $[2 - c^2, + \infty)$. Differentiating the first equation in~\eqref{eq:N-V-c} is enough to check that the kernel of $\boN_c$ is spanned by the derivative $N_c'$. Since this derivative has a single zero at $x = 0$ by~\eqref{eq:N-V-c}, the operator $\boN_c$ also has a unique negative eigenvalue.

Under the symmetry condition in~\eqref{eq:sym-S-c} for the solution $\Psi_0$, the perturbation $n$ is even, while the derivative $N_c'$ is odd. When the right-hand side of~\eqref{eq:boN} is an even function in $L^2(\R)$, we can invoke this symmetry condition in order to rewrite this equation as the fixed-point equation
$$
n = \boN_c^{- 1} \big( 3 n^2 + J_0 \big).
$$
It then remains to apply the Banach fixed point theorem in order to construct the function $N_0$, and then the function $V_0$. In order to apply this theorem properly, we now introduce the Sobolev spaces with uniform exponential weights
$$
W_\sigma^{k, \infty}(\R) := \big\{ f \in L_\sigma^\infty(\R) : f^{(j)} \in L_\sigma^\infty(\R), \forall 1 \leq j \leq k \big\},
$$
for any positive number $\sigma$ and any integer $k \geq 1$. Applying the fixed point theorem in these spaces gives the following statement.

\begin{proposition}
\label{prop:const-N-V-0}
Let $\sigma \in (0, 2 \omega_c)$. There exist two positive numbers $\alpha$ and $A$, depending only on $c$ and $\sigma$, such that the three following statements hold.

$(i)$ Given any even function $J \in L_\sigma^\infty(\R) \cap \boC^0(\R)$ such that
\begin{equation}
\label{eq:cond-J}
\big\| J \big\|_{L_\sigma^\infty(\R)} \leq \alpha,
\end{equation}
there exists an even function $N \in W_\sigma^{2, \infty}(\R) \cap \boC^2(\R)$ such that
\begin{equation}
\label{eq:N-J}
- N'' + \big( 2 - c^2 \big) N - 3 N^2 = J.
\end{equation}
The function $N$ satisfies
\begin{equation}
\label{eq:cont-N-N-c}
\big\| N - N_c \big\|_{W_\sigma^{2, \infty}(\R)} \leq A \, \big\| J \big\|_{L_\sigma^\infty(\R)},
\end{equation}
and its dependence in $W_\sigma^{2, \infty}(\R)$ on the function $J \in L_\sigma^\infty(\R)$ is smooth.

$(ii)$ Given any even function $H \in W_\sigma^{1, \infty}(\R) \cap \boC^1(\R)$ such that
\begin{equation}
\label{eq:cond-H}
\big\| H \big\|_{W_\sigma^{1 ,\infty}(\R)} \leq \alpha,
\end{equation}
the function $V$ defined as
\begin{equation}
\label{eq:V-N-H}
V := \frac{1}{1 - N} \Big( \frac{c}{2} N + H \Big),
\end{equation}
is even, belongs to $W_\sigma^{1, \infty}(\R) \cap \boC^1(\R)$ and satisfies
\begin{equation}
\label{eq:cont-V-V-c}
\big\| V - V_c \big\|_{W_\sigma^{1, \infty}(\R)} \leq A \, \Big( \big\| H \big\|_{W_\sigma^{1, \infty}(\R)} + \big\| J \big\|_{L_\sigma^\infty(\R)} \Big).
\end{equation}
Moreover, the dependence of the function $V \in W_\sigma^{1, \infty}(\R)$ on the functions $H$ and $J$ in $W_\sigma^{1, \infty}(\R)$, respectively in $L_\sigma^\infty(\R)$, is smooth.

$(iii)$ Denoting by $(N_1, V_1)$, respectively $(N_2, V_2)$, the pairs corresponding to the functions $J_1$ and $H_1$, respectively $J_2$ and $H_2$, and under the previous conditions for these latter functions, we have
\begin{equation}
\label{eq:Lipschitz-N-V}
\big\| N_1 - N_2 \big\|_{W_\sigma^{2, \infty}(\R)} + \big\| V_1 - V_2 \big\|_{W_\sigma^{1, \infty}(\R)} \leq A \Big( \big\| J_1 - J_2 \big\|_{L_\sigma^\infty(\R)} + \big\| H_1 - H_2 \big\|_{W_\sigma^{1, \infty}(\R)} \Big). 
\end{equation}
\end{proposition}

Once the functions $N_0$ and $V_0$ are constructed, we can recover the function $\Psi_0$ by using the symmetry properties, which it is supposed to satisfy. We indeed infer from~\eqref{eq:sym-S-c} that the continuous phase function $\theta_0$ satisfies
$$
\theta_0(- x) = \pi - \theta_0(x) \text{ modulo } 2 \pi, \quad \forall x \in \R.
$$
As a consequence, its value $\theta_0(0)$ at $x = 0$ is necessarily equal to $\pm \pi/2$ modulo $\pi$, and we can fix it equal to $\pi/2$ in order that $\theta_0(0) = \theta_c(0)$ modulo $2 \pi$. This choice leads to the statement in Lemma~\ref{lem:const-Psi-0} below.

In view of Proposition~\ref{prop:const-N-V-0}, the natural setting for proving this statement is given by the function set
$$
Y_\sigma^{2, \infty}(\R) := \big\{ \psi_0 \in \boX(\R) : \psi_0' \in W_\sigma^{1, \infty}(\R) \big\}.
$$
Note that this set is not a vector space. However, it naturally appears as a subset of the vector space
$$
Z_\sigma^{k, \infty}(\R) := \big\{ \psi_0 \in L^\infty(\R, \C) : \psi_0^{(j)} \in L_\sigma^\infty(\R), \forall 1 \leq j \leq k \big\},
$$
for $k = 2$. Endowing this class of vector spaces with their natural norms
$$
\big\| \psi_0 \big \|_{Z_\sigma^{k, \infty}(\R)} := \big\| \psi_0 \big\|_{L^\infty(\R)} + \big\| \psi_0' \big\|_{W_\sigma^{k - 1, \infty}(\R)},
$$
we can show the following lemma.

\begin{lemma}
\label{lem:const-Psi-0}
Let $\sigma \in (0, 2 \omega_c)$. There exists a positive number $B$, depending only on $c$ and $\sigma$, such that the following statements hold.

$(i)$ Consider two even functions $N \in W_\sigma^{2, \infty}(\R) \cap \boC^2(\R)$ and $V \in W_\sigma^{1, \infty}(\R) \cap \boC^1(\R)$ such that
\begin{equation}
\label{eq:cond-N-V}
\big\| N - N_c \big\|_{W_\sigma^{2, \infty}(\R)} + \big\| V - V_c \big\|_{W_\sigma^{1, \infty}(\R)} \leq \beta,
\end{equation}
for some number $\beta \in (0, \omega_c^2/4)$, and set
\begin{equation}
\label{eq:theta}
\theta(x) = \frac{\pi}{2} + \int_0^x V(t) \, dt, \quad \forall x \in \R.
\end{equation}
Then the function $\Psi := \sqrt{1 - N} \, e^{i \theta}$ is well-defined and of class $\boC^2$ on $\R$, and it belongs to the set $Y_\sigma^{2, \infty}(\R)$. Moreover, it satisfies the symmetry property in~\eqref{eq:sym-S-c}, as well as the estimate
\begin{equation}
\label{eq:diff-Psi-S-c}
\big\| \Psi - S_c \big\|_{Z_\sigma^{2, \infty}(\R)} \leq B \, \beta.
\end{equation}

$(ii)$ The dependence of the function $\Psi \in Z_\sigma^{2, \infty}(\R)$ on the functions $N$ and $V$ in $W_\sigma^{2, \infty}(\R)$, respectively in $W_\sigma^{1, \infty}(\R)$, is smooth. Denoting by $\Psi_1$, respectively $\Psi_2$, the functions corresponding to the pairs $(N_1, V_1)$, respectively $(N_2, V_2)$, and under the previous conditions for these latter functions, we also have
\begin{equation}
\label{eq:Lipschitz-Psi}
\big\| \Psi_1 - \Psi_2 \big\|_{Z_\sigma^{2, \infty}(\R)} \leq B \Big( \big\| N_1 - N_2 \big\|_{W_\sigma^{2, \infty}(\R)} + \big\| V_1 - V_2 \big\|_{W_\sigma^{1, \infty}(\R)} \Big). 
\end{equation}
\end{lemma}

Due to the previous approach for solving the first equation in~\eqref{eq:sys-TW-c}, it is not so clear that the function $\Psi_0$ corresponding to the pair $(N_0, V_0)$ given by Proposition~\ref{prop:const-N-V-0} for the functions $H_0$ in~\eqref{def:H-0} and $J_0$ in~\eqref{eq:N-0} solves this equation. Assuming some continuity and integrability for the function $F_0$, we can provide the following derivation of this equation.

\begin{lemma}
\label{lem:deriv-eq-Psi-0}
Let $\sigma \in (0, 2 \omega_c)$. Given a continuous function $F_0 \in L_s^1(\R) \cap L_s^2(\R)$, consider two even functions $N_0 \in W_\sigma^{2, \infty}(\R) \cap \boC^2(\R)$ and $V_0 \in W_\sigma^{1, \infty}(\R) \cap \boC^1(\R)$, which solve~\eqref{eq:V-0} and~\eqref{eq:N-0}. Assume that they satisfy the condition in~\eqref{eq:cond-N-V} for some number $\beta \in (0, \omega_c^2/4)$, and define the phase function $\theta_0$ according to~\eqref{eq:theta}. Then the function $\Psi_0 := \sqrt{1 - N_0} \, \exp(i \theta_0)$ is a classical solution to the equation
$$
- i c \Psi_0' - \Psi_0''- \Psi_0 \big( 1 - |\Psi_0|^2 \big) = - F_0.
$$
\end{lemma}

\subsection{Inversion of the second equation in~\eqref{eq:sys-TW-c}}
\label{sub:high-sectors}

In contrast, our strategy to invert the second equation in~\eqref{eq:sys-TW-c} is similar to the one followed in~\cite{AftGrSa1}. We introduce the operator $\boT$ given by the left-hand side of this equation, that is
\begin{equation}
\label{def:boT}
\boT(w) := - i c \partial_x w - \Delta w - w \big( 1 - |\psi_0|^2 \big) + 2 \text{Re} \big( w \, \bar{\psi}_0 \big) \, \psi_0.
\end{equation}
In this expression, the function $\psi_0$ is supposed to belong to $\boX_s(\R)$ and to be close enough to the dark soliton $S_c$ in a sense to be precised.

In our context, the operator $\boT$ naturally acts on the functions $w$ with no zeroth Fourier mode, that is on the space
$$
L_0^2(\boD_\ell) := \Big\{ w \in L^2(\boD_\ell) : \frac{1}{2 \ell} \int_{- \ell}^\ell w(x, y) \, dy = 0, \, \forall x \in \R \Big\},
$$
its domain being more precisely given by the intersection $H_0^2(\boD_\ell) := L_0^2(\boD_\ell) \cap H^2(\boD_\ell)$. Since the function $\psi_0$ only depends on the $x$ variable, we can decompose this operator in Fourier modes with respect to the $y$ variable as
$$
\boT(w)(x, y) := \sum_{k = 1}^\infty \boT_k(w_k) (x) \, \cos \Big( \frac{k \pi y}{\ell} \Big), 
$$
where the functions $w_k$ are given by~\eqref{def:w-k}, and the operators $\boT_k$ are defined by
$$
\boT_k \big( w_k \big) := - i c w_k' - w_k'' + \frac{k^2 \pi^2}{\ell^2} w_k - w_k \big( 1 - |\psi_0|^2 \big) + 2 \text{Re} \big( w_k \, \bar{\psi}_0 \big) \, \psi_0.
$$

When the function $\psi_0$ is a perturbation of the dark soliton $S_c$, the operators $\boT_k$ appear as perturbations of the operators $\boL_{c, k} := \boL_c + \pi^2 k^2/\ell^2$. In view of the spectral analysis of the operator $\boL_c$ developed in Appendix~\ref{sec:spectral} below, the operators $\boL_{c, k}$ are self-adjoint on $L^2(\R)$, with domain $H^2(\R)$. Moreover their essential spectrum is equal to $[\pi^2 k^2/\ell^2, + \infty)$. In case the operators $\boL_{c, k}$ be invertible, note that this property would be enough to guarantee that the corresponding inverses are bounded. Finally the kernel of these operators is reduced to the set $\{ 0 \}$, except if
$$
\pi^2 k^2 = \ell^2 \, \lambda_c.
$$
Here, $\lambda_c$ refers to the unique negative eigenvalue of the operator $\boL_c$, which is explicitly given by~\eqref{eq:neg-value}. 

The previous condition is fulfilled for a given integer $k \geq 1$ if and only if the width $\ell$ is equal to the critical width $\ell_{c, k}$ in~\eqref{def:ell-c}. In this case, the kernel of the operator $\boL_{c, k}$ is spanned by the negative eigenfunction $\chi_c$ of the operator $\boL_c$, which is also explicitly given by~\eqref{def:chi-c}. As a consequence, this operator cannot be invertible on $L^2(\R)$, but it is, when it is restricted to the orthogonal complement $\{ \chi_c \}^\perp$ in $L^2(\R)$ of the function $\chi_c$. More precisely, denoting by $\pi_c$ the orthogonal projection on the orthogonal complement $\{ \chi_c \}^\perp$, the operator $\pi_c \, \boL_{c, k}$ is invertible on this subspace, with bounded inverse. Note here that, at the same time, all the operators $\boL_{c, j}$, with $j \neq k$, are invertible on $L^2(\R)$, with bounded inverses.

When the perturbation $\psi_0$ is close enough to the dark soliton $S_c$, and when the width $\ell$ of the strip is also close enough to the critical width $\ell_{c, k}$, the previous analysis extends to the operator $\boT$. More precisely, set
\begin{equation}
\label{def:chi-k}
\chi_k(x, y) := \chi_c(x) \, \cos \Big( \frac{\pi k y}{\ell} \Big), \quad \forall (x, y) \in \boD_\ell,
\end{equation}
and consider the orthogonal projection $\pi_k$ on the orthogonal complement $\{ \chi_k \}^\perp$ in $L^2(\boD_\ell)$ of the function $\chi_k$, which is given by the formula
\begin{equation}
\label{def:pi-k}
\pi_k \big( w \big) := w - \frac{\langle w, \chi_k \rangle_{L^2(\boD_\ell)}}{\| \chi_k \|_{L^2(\boD_\ell)}^2} \, \chi_k.
\end{equation}
Then, we can show that the operator $\pi_k \, \boT$ (as before restricted to the functions in $L_0^2(\boD_\ell)$ with no zeroth Fourier mode) is invertible on the orthogonal complement $\{ \chi_k \}^\perp$. This claim can be more properly rephrased as the following proposition. 

\begin{proposition}
\label{prop:inv-boT}
Let $k \geq 1$. There exist two positive numbers $\delta$ and $\gamma$, depending only on $c$ and $k$, such that, when
\begin{equation}
\label{eq:cond-ell}
\big| \ell - \ell_{c, k} \big| \leq \delta,
\end{equation}
and for any function $\psi_0 \in \boX_s(\R)$ satisfying
\begin{equation}
\label{eq:cond-unif-psi-0}
\big\| \psi_0 - S_c \big\|_{L^\infty(\R)} + \big\| N_0 - N_c \big\|_{L^\infty(\R)} \leq \gamma,
\end{equation}
the following statements hold.

$(i)$ There exists a positive number $C_1$, depending only on $c$ and $k$, such that, given any function $g \in L_{0, s}^2(\boD_\ell)$, there exists a unique function $w \in H_{0, s}^2(\boD_\ell) \cap \{ \chi_k \}^\perp$ such that
\begin{equation}
\label{def:w}
\pi_k \big( \boT(w) - g \big) = 0.
\end{equation}
Moreover, the function $w$ satisfies
\begin{equation}
\label{eq:cont-H-2-w}
\big\| w \big\|_{H^2(\boD_\ell)} \leq C_1 \, \big\| g \big\|_{L^2(\boD_\ell)}.
\end{equation}

$(ii)$ There exists a positive number $\sigma_0 \in (0, \omega_c/2)$ such that, when $0 < \tau < \sigma < \sigma_0$, we can find a positive number $C_2$, depending only on $c$, $k$, $\sigma$ and $\tau$, such that, given any function $g \in L_{0, s}^2(\boD_\ell) \cap L_\sigma^\infty(\boD_\ell)$, the function $w$ given by~\eqref{def:w} is of class $\boC^1$ on $\boD_\ell$ and belongs to $W_\tau^{1, \infty}(\boD_\ell)$, with
\begin{equation}
\label{eq:cont-w-weighted}
\big\| w \big\|_{W_\tau^{1, \infty}(\boD_\ell)} \leq C_2 \, \big\| g \big\|_{L_\sigma^\infty(\boD_\ell)}.
\end{equation}
\end{proposition}

The exponentially weighted uniform control on the function $w$ and on its derivatives in~\eqref{eq:cont-w-weighted} follows from the elliptic nature of the operator $\boT$. This control contains a loss in the exponential decay rate since the function $w$ is only in $W_\tau^{1, \infty}(\boD_\ell)$ for $\tau < \sigma$, while the function $g$ is in $L_\sigma^\infty(\boD_\ell)$. However this loss is not problematic in our following approach for constructing the solutions $\Psi_0$ and $W$ to~\eqref{eq:sys-TW-c} by a fixed point argument. The nonlinearities in the right-hand sides of~\eqref{eq:sys-TW-c} are indeed superlinear with respect to the function $W$, which is sufficient to by-pass the loss just observed in estimate~\eqref{eq:cont-w-weighted}.

\subsection{Implementation of the fixed point argument with differentiable parameters}

Once the two equations in~\eqref{eq:sys-TW-c} are inverted (up to the orthogonal projection $\pi_k$ in~\eqref{def:w}), we can write them as a fixed point system. Concerning the first equation in~\eqref{eq:sys-TW-c}, we can combine Proposition~\ref{prop:const-N-V-0} and Lemma~\ref{lem:const-Psi-0} to rewrite it as
\begin{equation}
\label{eq:fixed-point-0}
\Psi_0 = \boI_0 \big( \Psi_0, W \big).
\end{equation}
The definition of the map $\boI_0$ in this equality is not so direct due to the hydrodynamical framework, which we have used in Subsection~\ref{sub:invert-first}. Using the functional setting given by the space $Z_\sigma^{1, \infty}(\R)$, we first define properly the various nonlinearities $F_0$, $G_0$, $H_0$ and $J_0$, which appear in the hydrodynamical framework. For further use, we also investigate the definition and the properties of the function $F$ in~\eqref{def:F-0}. More precisely, we show the following statement.

\begin{lemma}
\label{lem:nonlinear}
Let $\sigma$ be a positive number.

$(i)$ The maps $F_0$, $G_0$ and $J_0$ are well-defined and smooth from $Z_\sigma^{1, \infty}(\R) \times L_\sigma^\infty(\boD_\ell)$ towards $L_{2 \sigma}^\infty(\R)$. The map $H_0$ is well-defined and smooth from $Z_\sigma^{1, \infty}(\R) \times L_\sigma^\infty(\boD_\ell)$ towards $W_{2 \sigma}^{1, \infty}(\R)$, and the map $F$ is well-defined and smooth from $Z_\sigma^{1, \infty}(\R) \times L_\sigma^\infty(\boD_\ell)$ towards $L_{2 \sigma}^\infty(\boD_\ell)$.

$(ii)$ The functions $G_0(\psi_0, w)$, $H_0(\psi_0, w)$ and $J_0(\psi_0, w)$ are even when the functions $\psi_0$ and $w$ satisfy the symmetry conditions in~\eqref{eq:sym-S-c}, respectively~\eqref{eq:sym-funct}, while the functions $F_0(\psi_0, w)$ and $F(\psi_0, w)$ satisfy the symmetry properties in~\eqref{eq:sym-S-c}, respectively~\eqref{eq:sym-funct}. All these functions are also continuous when the function $w$ is continuous, and the function $H_0(\psi_0, w)$ is additionally continuously differentiable.

$(iii)$ Moreover, there exists a universal constant $D$ such that
\begin{align*}
\Big\| F_0 \big( \tilde{\psi}_0, \tilde{w} \big) - F_0 \big( \psi_0, w \big) \Big\|_{L_{2 \sigma}^\infty(\R)} + & \Big\| F \big( \tilde{\psi}_0, \tilde{w} \big) - F \big( \psi_0, w \big) \Big\|_{L_{2 \sigma}^\infty(\boD_\ell)} \\
\leq D \Big( \big\| \psi_0 - \tilde{\psi}_0 \big\|_{L^\infty(\R)} \, \big\| w \big\|_{L_\sigma^\infty(\boD_\ell)}^2 + & \big\| \tilde{w} - w \big\|_{L_\sigma^\infty(\boD_\ell)} \, \big( \big\| \tilde{w} \big\|_{L_\sigma^\infty(\boD_\ell)} + \big\| w \big\|_{L_\sigma^\infty(\boD_\ell)} \big) \times \\
& \times \big( \big\| \tilde{\psi}_0 \big\|_{L^\infty(\R)} + \big\| \tilde{w} \big\|_{L_\sigma^\infty(\boD_\ell)} + \big\| w \big\|_{L_\sigma^\infty(\boD_\ell)}\big) \Big),
\end{align*}
\begin{align*}
\Big\| \text{Re} \big( \tilde{\psi}_0 & \, \overline{F_0( \tilde{\psi}_0, \tilde{w})} \big) - \text{Re} \big( \psi_0 \, \overline{F_0( \psi_0, w)} \big) \Big\|_{L_{2 \sigma}^\infty(\R)} \\
\leq & D \Big( \big\| \psi_0 - \tilde{\psi}_0 \big\|_{L^\infty(\R)} \, \big\| F_0 \big( \psi_0, w \big) \big\|_{L_{2 \sigma}^\infty(\R)} + \big\|\tilde{\psi}_0 \big\|_{L^\infty(\R)} \, \big\| F_0 \big( \psi_0, w \big) - F_0 \big( \tilde{\psi}_0, \tilde{w} \big) \big\|_{L_{2 \sigma}^\infty(\boD_\ell)} \Big),
\end{align*}
\begin{align*}
\Big\| G_0 \big( & \tilde{\psi}_0, \tilde{w} \big) - G_0 \big( \psi_0, w \big) \Big\|_{L_{2 \sigma}^\infty(\R)} \\
\leq & \frac{D}{\sigma} \Big( \big\| \psi_0' - \tilde{\psi}_0' \big\|_{L^\infty(\R)} \, \big\| F_0 \big( \psi_0, w \big) \big\|_{L_{2 \sigma}^\infty(\R)} + \big\| \tilde{\psi}_0' \big\|_{L^\infty(\R)} \, \big\| F_0 \big( \psi_0, w \big) - F_0 \big( \tilde{\psi}_0, \tilde{w} \big) \big\|_{L_{2 \sigma}^\infty(\boD_\ell)} \Big),
\end{align*}
and
\begin{align*}
\Big\| H_0 \big( \tilde{\psi}_0, \tilde{w} \big) - H_0 \big( \psi_0, w \big) \Big\|_{W_{2 \sigma}^{1, \infty}(\R)} \leq D \Big( 1 + \frac{1}{\sigma} \Big) & \, \Big( \big\| \psi_0 - \tilde{\psi}_0 \big\|_{L^\infty(\R)} \, \big\| F_0 \big( \psi_0, w \big) \big\|_{L_{2 \sigma}^\infty(\R)} \\
& + \big\|\tilde{\psi}_0 \big\|_{L^\infty(\R)} \, \big\| F_0 \big( \psi_0, w \big) - F_0 \big( \tilde{\psi}_0, \tilde{w} \big) \big\|_{L_{2 \sigma}^\infty(\boD_\ell)} \Big),
\end{align*}
for any pairs $(\tilde{\psi}_0, \tilde{w})$ and $(\psi_0, w)$ in $Z_\sigma^{1, \infty}(\R) \times L_\sigma^\infty(\boD_\ell)$.
\end{lemma}

With Lemma~\ref{lem:nonlinear} at hand, the map $\boI_0$ in~\eqref{eq:fixed-point-0} can be defined as follows. Consider two functions $\psi_0 \in Z_{\sigma, s}^{1, \infty}(\R)$ and $w \in \boC^0(\boD_\ell) \cap L_{\sigma, s}^\infty(\boD_\ell)$ satisfying the conditions
$$
\big\| \psi_0 - S_c \big\|_{Z_\sigma^{1, \infty}(\R)} + \big\| w \big\|_{L_\sigma^\infty(\boD_\ell)} \leq \epsilon,
$$
for a positive number $\epsilon$ to be fixed later. Then the maps $H_0(\psi_0, w)$ and $J_0(\psi_0, w)$ are well-defined, even and continuous on the line. They also belong to the spaces $W_{2 \sigma}^{1, \infty}(\R)$, respectively $L_{2 \sigma}^\infty(\R)$. As a consequence of Statement $(iii)$ in Lemma~\ref{lem:nonlinear} for $\tilde{\psi}_0 = S_c$ and $\tilde{w} = 0$, they moreover satisfy the conditions in~\eqref{eq:cond-J} and~\eqref{eq:cond-H} when $\epsilon$ is small enough, and for $\sigma \in (0, \omega_c)$. Proposition~\ref{prop:const-N-V-0} then provides the existence of two solutions $N_0 \in W_\sigma^{2, \infty}(\R) \cap \boC^2(\R)$ and $V_0 \in W_\sigma^{1, \infty}(\R) \cap \boC^1(\R)$ to the system~\eqref{eq:N-J}--\eqref{eq:V-N-H}. By~\eqref{eq:cont-N-N-c} and~\eqref{eq:cont-V-V-c}, and decreasing if necessary the value of the number $\epsilon$, the functions $N_0$ and $V_0$ satisfy the condition in~\eqref{eq:cond-N-V}. In this case, Lemma~\ref{lem:const-Psi-0} yields a unique function $\Psi_0$ corresponding to the hydrodynamical pair $(N_0, V_0)$, and which belongs to the subset $Y_{\sigma, s}^{2, \infty}(\R)$ of the space $Z_{\sigma, s}^{2, \infty}(\R)$. Following this process leads to the definition of the map $\boI_0$, which returns the function $\Psi_0 \in Z_{\sigma, s}^{2, \infty}(\R)$ from the functions $\psi_0 \in Z_{\sigma, s}^{1, \infty}(\R)$ and $w \in \boC^0(\boD_\ell) \cap L_{\sigma, s}^\infty(\boD_\ell)$.

In order to solve the fixed point equation in~\eqref{eq:fixed-point-0}, it remains to check that this function is a contracting map on some closed ball of $Z_{\sigma, s}^{1, \infty}(\R)$ when the number $\epsilon$ is chosen small enough. This mainly follows from the various Lipschitz estimates in~\eqref{eq:Lipschitz-N-V},~\eqref{eq:Lipschitz-Psi} and Statement $(iii)$ of Lemma~\ref{lem:nonlinear}. Moreover, we will also infer from Proposition~\ref{prop:const-N-V-0}, Lemma~\ref{lem:const-Psi-0} and Lemma~\ref{lem:nonlinear} that the dependency on the function $W$ of the function $\boI_0$ is smooth so that the solution $\Psi_0$ to~\eqref{eq:fixed-point-0} will depend smoothly on the function $W$.

We similarly rewrite the second equation in~\eqref{eq:sys-TW-c} as a fixed point equation. Here the main difficulty comes from Proposition~\ref{prop:inv-boT} due to which we can only invert the operator $\boT$ on the orthogonal complement $\{ \chi_k \}^\perp$. This invertibility defect prevents us from writing a fixed point equation for the whole variable $W$. Instead we write a projected fixed point equation for the component $Z := \pi_k(W)$ of this variable in the orthogonal complement $\{ \chi_k \}^\perp$.

More precisely, we now decompose the variable $W$ as $W = Z + \lambda \, \chi_k$ where $\lambda$ stands for the real coordinate of the variable $W$ along the function $\chi_k$. Going back to the second equation in~\eqref{eq:sys-TW-c}, we can project it on the orthogonal complement $\{ \chi_k \}^\perp$ as
$$
\pi_k \Big( \boT \big( Z \big) + F \big( \Psi_0, Z + \lambda \, \chi_k \big) - F_0 \big( \Psi_0, Z + \lambda \, \chi_k \big) + \lambda \boT \big( \chi_k \big) \Big) = 0. 
$$
When the width $\ell$ and the function $\Psi_0$ satisfy the conditions in~\eqref{eq:cond-ell}, respectively in~\eqref{eq:cond-unif-psi-0}, we can rely on Proposition~\ref{prop:inv-boT} in order to define the map $\boI_Z$, which returns the solution $Z$ to~\eqref{def:w} corresponding to the function $g := - F(\Psi_0, Z + \lambda \, \chi_k) + F_0(\Psi_0, Z + \lambda \, \chi_k) - \lambda \boT(\chi_k)$. The previous projected equation can then be rewritten as the fixed point equation
$$
Z = \boI_Z \big( \Psi_0, Z + \lambda \chi_k \big).
$$
By Proposition~\ref{prop:inv-boT}, the map $\boI_Z$ takes values into $W_{\sigma, s}^{1, \infty}(\boD_\ell)$ when the function $g$ is for instance in $L_{2 \sigma, s}^\infty(\boD_\ell)$ with $\sigma \in (0, \sigma_0/2)$. Invoking Lemma~\ref{lem:nonlinear}, we can check its contracting nature in the $Z$ variable on some suitable closed ball of $L_{\sigma, s}^\infty(\boD_\ell)$, as well as its smooth dependence on the function $\Psi_0$ and the parameter $\lambda$. This allows us to invoke the differentiable version of the fixed point theorem in order to prove the following statement.

\begin{proposition}
\label{prop:fixed-point}
Let $k \geq 1$, $\sigma \in (0, \sigma_0/2)$ and $\ell \in (\ell_{c, k} - \delta, \ell_{c, k} + \delta)$, where $\sigma_0$ and $\delta$ are defined in Proposition~\ref{prop:inv-boT}. There exist two numbers $\epsilon$ and $\varrho$ in $(0, 1)$ such that the following statements hold.

$(i)$ Given any real number $|\lambda| < \varrho$, there exist two functions $\Psi_0^\lambda \in Y_{\sigma, s}^{2, \infty}(\R)$ and $Z^\lambda \in L_{0, s}^2(\boD_\ell) \cap W_{\sigma,s}^{2, \infty}(\boD_\ell) \cap \{ \chi_k \}^\perp$ such that $\Psi_0^\lambda$ and $Z^\lambda$ are classical solutions of the equations
\begin{equation}
\label{eq:proj-syst-0}
- i c \, \big( \Psi_0^\lambda \big)' - \big( \Psi_0^\lambda \big)'' - \Psi_0^\lambda \big( 1 - |\Psi_0^\lambda|^2 \big) = - F_0 \big( \Psi_0^\lambda, Z^\lambda + \lambda \chi_k \big),
\end{equation}
and
\begin{equation}
\label{eq:proj-syst-Z}
\begin{split}
\pi_k \bigg( - i c \, \partial_x \big( Z^\lambda + & \lambda \, \chi_k \big) - \Delta \big( Z^\lambda + \lambda \, \chi_k \big) - \big( Z^\lambda+ \lambda \, \chi_k \big) \, \big( 1 - |\Psi_0^\lambda|^2 \big) \\
+ & 2 \, \text{Re} \big( \Psi_0^\lambda \, (\bar{Z}^\lambda + \lambda \, \bar{\chi}_k) \big) \, \Psi_0^\lambda + F \big( \Psi_0^\lambda, Z^\lambda + \lambda \chi_k \big) - F_0 \big( \Psi_0^\lambda, Z^\lambda + \lambda \chi_k \big) \bigg) = 0.
\end{split}
\end{equation}
Moreover, these maps are the unique solutions of the previous system such that
\begin{equation}
\label{eq:cond-uniqueness}
\big\| \Psi_0^\lambda - S_c \big\|_{Z_\sigma^{1, \infty}(\R)} < \epsilon, \quad \text{ and } \quad \big\| Z^\lambda \big\|_{L_\sigma^\infty(\boD_\ell)} < \epsilon.
\end{equation}

$(ii)$ The map $\lambda \to (\Psi_0^\lambda, Z^\lambda)$ is smooth from $(- \varrho, \varrho)$ towards $Z_\sigma^{2, \infty}(\R) \times W_\sigma^{2, \infty}(\boD_\ell)$, and the map $\lambda \mapsto N_0^\lambda := 1 - |\Psi_0^\lambda|^2$, from $(- \varrho, \varrho)$ to $L^2(\R)$.
\end{proposition}

\subsection{End of the construction of the solution $\Psi_{c, k}^\ell$}

In view of Proposition~\ref{prop:fixed-point}, the function $\Psi^\lambda := \Psi_0^\lambda + Z^\lambda + \lambda \, \chi_k$ given by this proposition is a solution to~\eqref{eq:sys-TW-c} whenever we can choose the parameter $\lambda \in (- \varrho, \varrho)$ so as to drop the orthogonal projection $\pi_k$ in~\eqref{eq:proj-syst-Z}. In view of~\eqref{def:pi-k}, this amounts to choose this parameter such that the quantity
\begin{equation}
\label{def:J}
\begin{split}
J \big( \ell, \lambda \big) := \Big\langle & - i c \, \partial_x \big( Z^\lambda + \lambda \, \chi_k \big) - \Delta \big( Z^\lambda + \lambda \, \chi_k \big) - \big( Z^\lambda + \lambda \, \chi_k \big) \, \big( 1 - |\Psi_0^\lambda|^2 \big) \\
& + 2 \, \text{Re} \big( \Psi_0^\lambda \, (\bar{Z}^\lambda + \lambda \, \bar{\chi}_k) \big) \, \Psi_0^\lambda + F \big( \Psi_0^\lambda, Z^\lambda + \lambda \chi_k \big) - F_0 \big( \Psi_0^\lambda, Z^\lambda + \lambda \chi_k \big), \chi_k \Big\rangle_{L^2(\boD_\ell)},
\end{split}
\end{equation}
vanishes. As in~\cite{AftGrSa1}, we can rely on a differential argument in order to find a curve of parameters $\lambda$, depending on the width $\ell$, so that this condition is guaranteed. This is the reason why we have introduced the dependency on the width $\ell$ in the quantity $J(\ell, \lambda)$ above.

The starting point of this differential argument is to recall that the dark soliton $S_c$ is a solution to the travelling wave equation in~\eqref{eq:TW-c} for any width $\ell$. As a consequence, the functions $\psi_0 := S_c$ and $z := 0$ solve the system~\eqref{eq:proj-syst-0}--\eqref{eq:proj-syst-Z} for $\lambda = 0$. Since they satisfy the condition for the uniqueness of the functions $\Psi_0^0$ and $Z^0$ in~\eqref{eq:cond-uniqueness}, we conclude that
\begin{equation}
\label{eq:Psi-W-lambda=0}
\Psi_0^0 = S_c, \quad \text{ and } \quad Z^0 = 0.
\end{equation}
As a consequence, we compute
\begin{equation}
\label{eq:J-0-ell}
J \big( \ell, 0 \big) = 0.
\end{equation}
Therefore, the set $\boR$ of pairs $(\ell, \lambda) \in (\ell_{c, k} - \delta, \ell_{c, k} + \delta) \times (- \varepsilon, \varepsilon)$ such that $J(\ell, \lambda) = 0$ contains the interval $(\ell_{c, k} - \delta, \ell_{c, k} + \delta) \times \{ 0 \}$, and we can expect to construct further smooth branches in this set by a bifurcation argument from this interval.

This is precisely what we are going to carry out in the neighbourhood of the pair $(\ell, \lambda) = (\ell_{c, k}, 0)$. In this direction, we first have to describe the differential properties of the function $J$ in this neighbourhood. By Statement $(ii)$ in Proposition~\ref{prop:fixed-point}, this function is smooth with respect to the parameter $\lambda$. Since its dependency on the width $\ell$ can be described by a linear change of variables, it is actually smooth on $(\ell_{c, k} - \delta, \ell_{c, k} + \delta) \times (- \varepsilon, \varepsilon)$. Moreover, we can show the following lemma.

\begin{lemma}
\label{lem:diff-J}
$(i)$ Let $k \geq 1$. The function $J$ is smooth on $(\ell_{c, k} - \delta, \ell_{c, k} + \delta) \times (- \varepsilon, \varepsilon)$. Moreover, it satisfies
$$
J \big( \ell_{c, k}, 0 \big) = \partial_\ell J \big( \ell_{c, k}, 0 \big) = \partial_\lambda J \big( \ell_{c, k}, 0 \big) = \partial_{\ell, \ell} J \big( \ell_{c, k}, 0 \big) = \partial_{\lambda, \lambda} J \big( \ell_{c, k}, 0 \big) = 0,
$$
as well as
$$
\partial_{\ell, \lambda} J \big( \ell_{c, k}, 0 \big) = - \frac{4 \lambda_c \, (\alpha_c^2 + 3)}{3 \omega_c} < 0,
$$
where the number $\alpha_c$ is defined in Lemma~\ref{lem:neg-value}.

$(ii)$ There exists a positive number $\nu_c$, depending only on $c$, such that
$$
\partial_{\lambda, \lambda, \lambda} J \big( \ell_{c, k}, 0 \big) = \nu_c \,\ell_{c, k}.
$$
\end{lemma}

In view of Lemma~\ref{lem:diff-J}, we can apply the Morse lemma in order to describe the geometry of the vanishing set $\boR$ in the neighbourhood of the pair $(\ell_{c, k}, 0)$. More precisely, going back to~\eqref{eq:J-0-ell}, we can write the function $J$ as
$$
J \big( \ell, \lambda \big) = \lambda \, K \big( \ell, \lambda \big) := \lambda \int_0^1 \partial_\lambda J \big( \ell, \lambda \, t \big) \, dt. 
$$
The function $K$ in this identity is smooth on $(\ell_{c, k} - \delta, \ell_{c, k} + \delta) \times (- \varepsilon, \varepsilon)$, and we deduce from Lemma~\ref{lem:diff-J} that
$$
K \big( \ell_{c, k}, 0 \big) = \partial_\lambda J \big( \ell_{c, k}, 0 \big) = 0, \quad \text{ and } \quad \partial_\ell K \big( \ell_{c, k}, 0 \big) = \partial_{\ell, \lambda} J \big( \ell_{c, k}, 0 \big) < 0.
$$
Hence we can invoke the implicit function theorem to find two numbers $\delta_1 \in (0, \delta)$ and $\varrho_1 \in (0, \varrho)$, and a smooth function $\bell : (- \varrho_1, \varrho_1) \to (\ell_{c, k} - \delta_1, \ell_{c, k} + \delta_1)$ such that, for any $\ell \in (\ell_{c, k} - \delta_1, \ell_{c, k} + \delta_1)$ and any $\lambda \in (- \varrho_1, \varrho_1)$,
\begin{equation}
\label{eq:equiv-d-lambda}
K \big( \ell, \lambda \big) = 0 \Longleftrightarrow \ell = \bell \big( \lambda \big).
\end{equation}
This equivalence first provides a complete description of the intersection of the set $\boR$ with the product set $(\ell_{c, k} - \delta_1, \ell_{c, k} + \delta_1) \times (- \varrho_1, \varrho_1)$. This intersection indeed reduces to the union of the smooth curves $\lambda = 0$ and $\ell = \bell(\lambda)$ intersecting at $(\ell_{c, k}, 0)$.

Second it allows to complete the construction of the solution $\Psi_{c, k}^\ell$ in Theorem~\ref{thm:main}. For $\ell$ being fixed in a subinterval of $(\ell_{c, k} - \delta_1, \ell_{c, k} + \delta_1)$ to be precised, this solution is naturally defined as the function $\Psi^\lambda = \Psi_0^\lambda + Z^\lambda + \lambda \, \chi_k$ corresponding to a parameter $\lambda$ such that $\ell = \bell \big( \lambda \big)$. In order to define this solution in terms of the width $\ell$, we therefore have to invert this identity.

In view of~\eqref{eq:equiv-d-lambda}, we first notice that $\bell(0) = \ell_{c, k}$. Invoking once again~\eqref{eq:equiv-d-lambda}, we know that
\begin{equation}
\label{eq:der-K}
K \big( \bell(\lambda), \lambda \big) = 0, \quad \forall \lambda \in (- \varrho_1, \varrho_1).
\end{equation}
Differentiating this inequality, we obtain
$$
\bell'(\lambda) \, \partial_\ell K \big( \bell(\lambda), \lambda \big) + \partial_\lambda K \big( \bell(\lambda), \lambda \big) = 0.
$$
Since
$$
\partial_\ell K \big( \ell_{c, k}, 0 \big) < 0, \quad \text{ and } \quad \partial_\lambda K \big( \ell_{c, k}, 0 \big) = \int_0^1 \partial_{\lambda, \lambda} J \big( \ell_{c, k}, 0 \big) \, t \, dt = 0,
$$
we also have $\bell'(0) = 0$. Differentiating again~\eqref{eq:der-K}, and choosing $\lambda = 0$, we are led to the identity
$$
\bell''(0) \, \partial_\ell K \big( \ell_{c, k}, 0 \big) + \partial_{\lambda, \lambda} K \big( \ell_{c, k}, 0 \big) = 0.
$$
Since
$$
\partial_{\lambda, \lambda} K \big( \ell_{c, k}, 0 \big) = \int_0^1 \partial_{\lambda, \lambda, \lambda} J \big( \ell_{c, k}, 0 \big) \, t^2 \, dt = \frac{\nu_c \, \ell_{c, k}}{3},
$$
we conclude that
\begin{equation}
\label{eq:sec-der-bell}
\bell''(0) = \frac{\omega_c \, \nu_c \, \ell_{c, k}}{4 \lambda_c \, (\alpha_c^2 + 3)} > 0.
\end{equation}
Hence there exist two positive numbers $(\varrho_-, \varrho_+) \in (0, \varrho_1)^2$ such that the derivative $\bell'$ is positive on $(0, \varrho_+)$ and negative on $(- \varrho_-, 0)$. In particular, the function $\bell$ is a smooth diffeomorphism from these two intervals to an interval of the form $(\ell_{c, k}, \ell_{c, k} + \delta_{c, k})$, which we can choose identical in both cases by possibly decreasing the values of either $\varrho_-$ or $\varrho_+$. By~\eqref{eq:equiv-d-lambda}, the inverse $\blambda_+$ of the function $\bell$ from $(\ell_{c, k}, \ell_{c, k} + \delta_{c, k})$to $(0, \varrho_+)$ satisfies
$$
K \big( \ell, \blambda_+(\ell) \big) = 0.
$$
As a consequence of Proposition~\ref{prop:fixed-point}, the function
\begin{equation}
\label{def:Psi-ell}
\Psi_{c, k}^\ell := \Psi^{\blambda_+(\ell)} = \Psi_0^{\blambda_+(\ell)} + W^{\blambda_+(\ell)} + \blambda_+(\ell) \, \chi_k,
\end{equation}
is solution to the travelling wave equation~\eqref{eq:TW-c}. Note that the function $\Psi^{\blambda_-(\ell)}$ corresponding to the inverse $\blambda_-$ from $(\ell_{c, k}, \ell_{c, k} + \delta_{c, k})$ to $(- \varrho_-, 0)$ is similarly a solution to~\eqref{eq:TW-c}. It now remains to check that these solutions satisfy all the properties stated in Theorem~\ref{thm:main}.

\subsection{End of the proof of Theorem~\ref{thm:main}}

We first complete the proof of Statement $(i)$. For $c \in (- \sqrt{2}, \sqrt{2})$, $c \neq 0$, we fix $\delta_{c, k}$ as above, and we choose an exponential rate $\sigma_{c, k}$ in $(0, \sigma_0/2)$, where $\sigma_0$ is defined in Proposition~\ref{prop:inv-boT}. The function $\Psi_{c, k}^\ell$ in~\eqref{def:Psi-ell} is then solution to~\eqref{eq:TW-c} on the strip $\boS_\ell$. Moreover, it satisfies the Neumann boundary conditions on this strip due to its symmetry properties. In view of Proposition~\ref{prop:fixed-point} and formula~\eqref{def:Psi-ell}, this function is moreover in $\boX(\boS_\ell) \cap Z_{\sigma_{c, k}}^{2, \infty}(\boS_\ell)$, and by construction, it satisfies the symmetry properties in~\eqref{eq:symmetry}.

Concerning the smoothness of the map $\ell \mapsto \Psi_{c, k}^\ell$, we introduce as in Remark~\ref{rem:depend-ell} the rescaled functions $\tilde{\Psi}_{c, k}^\ell$, which are all defined on the double strip $\boD_{\ell_{c, k}}$. Arguing as in the proof of Statement $(i)$ of Lemma~\ref{lem:diff-J}, we can establish that the map $(\ell, \lambda) \mapsto (\Psi_0^\lambda, \tilde{W}^\lambda)$ is smooth with values into $Z_{\sigma_{c, k}}^{2, \infty}(\R) \times W_{\sigma_{c, k}}^{2, \infty}(\boD_{\ell_{c,k}})$. Here the notation $\tilde{W}^\lambda$ stands for the rescaled version of the function $W^\lambda$ by the change of variables $z = y \, \ell_{c, k} / \ell$. As a consequence of~\eqref{def:Psi-ell}, and of the smoothness of the function $\blambda$, the map $\ell \mapsto \tilde{\Psi}_{c, k}^\ell$ is then smooth from $(\ell_{c, k}, \ell_{c, k} + \delta_{c, k})$ to $Z_{\sigma_{c, k}}^{2, \infty}(\boS_{\ell_{c, k}})$. In particular, the map $\ell \mapsto \nabla \tilde{\Psi}_{c, k}^\ell$ is smooth with values into $L^2(\boS_{\ell_{c ,k}})$. Note also from Proposition~\ref{prop:fixed-point} that the map $(\ell, \lambda) \mapsto 1 - |\Psi_0^\lambda|^2$ is smooth with values into $L^2(\R)$, so that the map $\ell \mapsto 1 - |\tilde{\Psi}_{c, k}^\ell|^2$ is smooth with values into $L^2(\boS_{\ell_{c ,k}})$.

In order to establish the local classification result in Statement $(ii)$, we go back to Proposition~\ref{prop:fixed-point}. This proposition guarantees that the solutions $\Psi = \Psi_0 + Z + \lambda \chi_k \in \boX(\boS_\ell)$ to~\eqref{eq:TW-c}, satisfying the symmetry properties in~\eqref{eq:symmetry}, and lying in the neighbourhood of the dark soliton $S_c$ defined by the inequalities
\begin{equation}
\label{eq:neighbour-S-c}
\big\| \Psi_0 - S_c \big\|_{Z_\sigma^{1, \infty}(\R)} < \epsilon, \quad \big\| Z \big\|_{L_\sigma^\infty(\boD_\ell)} < \epsilon, \quad \text{ and } \quad \big| \lambda \big| < \rho,
\end{equation}
are given by $\Psi_0 = \Psi_0^\lambda$ and $Z = Z^\lambda$, with $\boJ(\ell, \lambda) = 0$. When $\lambda$ is reduced to the interval $(- \varrho_-, \varrho_+)$, it follows from the discussion above that either $\lambda = 0$, in case the solution $\Psi$ is the dark soliton $S_c$, or $\lambda = \blambda_+(\ell)$, in case it is the solution $\Psi_{c, k}^\ell$, or finally, $\lambda = \blambda_-(\ell)$, in case it is the function $\Psi_{c, k}^{\blambda_-(\ell)}$. Hence we are reduced to prove that this latter function is equal to the complex conjugate of the function $\Psi_{- c, k}^\ell$.

In this direction, we recall from Remark~\ref{rem:parity-c} that taking the complex conjugate provides a complete correspondence between solving the travelling wave system in~\eqref{eq:sys-TW-c} for a speed $c$ and for the opposite speed $- c$. As a consequence of this claim, we can check that the numbers $\alpha$ and $A$ in Proposition~\ref{prop:const-N-V-0}, the number $B$ in Lemma~\ref{lem:const-Psi-0}, the numbers $\delta$, $\gamma$, $\sigma_0$, $C_1$ and $C_2$ in Proposition~\ref{prop:inv-boT}, as well as the numbers $\varepsilon$ and $\varrho$ in Proposition~\ref{prop:fixed-point}, can be chosen identical for the speeds $\pm c$. In particular, the neighbourhood of the dark soliton $S_{- c}$ in~\eqref{eq:neighbour-S-c} can be chosen as the complex conjugate of the neighbourhood for the dark soliton $S_c$.

In other words, when a function $\Psi = \Psi_0 + Z + \lambda \, \chi_k$ is in this neighbourhood for the dark soliton $S_c$, its complex conjugate $\bar{\Psi} = \bar{\Psi}_0 + \bar{Z} - \lambda \, \chi_{- c, k}$ belongs to the corresponding neighbourhood of the dark soliton $S_{- c}$. Here we have made explicit the dependence on the speed $c$ of the eigenfunction $\chi_{c, k} := \chi_k$, and also observed that $\bar{\chi}_{c, k} = - \chi_{- c, k}$ due to the fact that the real number $\alpha_c$ in~\eqref{def:alpha-c} is odd with respect to the speed $c$. When $\Psi$ is additionally a solution to~\eqref{eq:TW-c} for the speed $c$, its complex conjugate $\bar{\Psi}$ is a solution with speed $- c$, so that, by the previous classification argument, but now for the speed $- c$, this latter function is equal to $\bar{\Psi} = \Psi_{- c, k}^\ell$ for $- \lambda > 0$. In conclusion, the solution $\Psi_{c, k}^{\blambda_-(\ell)}$ is necessarily equal to the complex conjugate of the function $\Psi_{- c, k}^\ell$. Note here that, similarly as above, the number $\delta_{- c, k}$ can be chosen equal to the number $\delta_{c, k}$, while the numbers $\rho_{c, +}$ and $\rho_{c, -}$ can be taken so as to satisfy the identities $\rho_{- c, +} = \rho_{c, -}$ and $\rho_{- c, -} = \rho_{c, +}$, due to the fact that $\bar{\chi}_{c, k} = - \chi_{- c, k}$.

Concerning the symmetry property in~\eqref{eq:R-symm-1}, we observe that, when $\Psi = \Psi_0 + Z + \lambda \, \chi_{c, 1}$ is a solution to~\eqref{eq:TW-c} on $\boS_\ell$ with Neumann boundary conditions, the function $R \Psi = \Psi_0 + R Z + \lambda \, R \chi_{c, 1}$ is also a solution to this equation. Moreover, the functions $S_c$ and $\chi_{c, 1}$ satisfy
$$
R S_c \big( x, y \big) = S_c \big( x \big), \quad \text{ and } \quad R \chi_{c, 1} \big( x, y \big) = - \chi_c \big( x \big) \, \cos \Big( \frac{\pi y}{\ell} \Big) = - \chi_{c, 1} \big( x, y \big), \quad \forall (x, y) \in \boS_\ell.
$$
Hence, the function $R \Psi$ is a solution of the form $\Psi_0 + R Z - \lambda \, \chi_{c, 1}$ in the neighbourhood of the dark soliton $S_c$, with $R Z$ being orthogonal to the function $\chi_{c, 1}$. When $\Psi = \Psi_{c, 1}^\ell$, that is for $\lambda = \blambda_+(\ell)$ positive, the previous classification result guarantees that the solution $R \Psi_{c, 1}^\ell$ is equal to the function $\bar{\Psi}_{- c, 1}^\ell$, which gives~\eqref{eq:R-symm-1}.

Before establishing~\eqref{eq:R-symm-k}, we first show the expansion in~\eqref{eq:expand-Psi-c}. Going back to~\eqref{eq:sec-der-bell}, we know that
$$
\bell(\lambda) - \ell_{c, k} \sim \frac{1}{2} \bell''(0) \, \lambda^2 \sim \frac{\omega_c \, \nu_c \, \ell_{c, k}}{8 \lambda_c \, (\alpha_c^2 + 3)} \lambda^2,
$$
as $\lambda \to 0$. Hence we have
\begin{equation}
\label{eq:equiv-lambda}
\bm{\lambda}_+(\ell) \sim \sqrt{\frac{8 \lambda_c \, (\alpha_c^2 + 3)}{\omega_c \, \nu_c \, \ell_{c, k}} \, \big( \ell - \ell_{c, k} \big)},
\end{equation}
when $\ell \to \ell_{c, k}$. On the other hand, combining the smoothness of the maps $(\ell, \lambda) \mapsto \Psi_0^\lambda$ and $(\ell, \lambda) \mapsto Z^\lambda$ with values into $Z_{\sigma_{c, k}}^{2, \infty}(\R)$, respectively into $W_{\sigma_{c, k}}^{2, \infty}(\boD_\ell)$, with the formulae in~\eqref{eq:der-lambda-Psi-W} and in~\eqref{eq:der-ell-Psi-W}, we check that
\begin{equation}
\label{eq:DL-Psi0-W}
\Psi_0^\lambda = S_c + \boO \big( |\ell - \ell_{c, k}|^2 + |\lambda|^2 \big), \quad \text{ and } \quad Z^\lambda = \boO \big( |\ell - \ell_{c, k}|^2 + |\lambda|^2 \big),
\end{equation}
as $\ell \to \ell_{c, k}$ and $\lambda \to 0$. As a consequence of~\eqref{def:Psi-ell}, we are led to 
\begin{align*}
\Psi_{c, k}^\ell = \Psi_0^{\blambda_+(\ell)} + Z^{\blambda_+(\ell)} + \blambda_+(\ell) \, \chi_k = S_c + \sqrt{\frac{8 \lambda_c \, (\alpha_c^2 + 3)}{\omega_c \, \nu_c \, \ell_{c, k}} \, \big( \ell - \ell_{c, k} \big)} \, \chi_k + \boO \big( \ell - \ell_{c, k} \big),
\end{align*}
in the limit $\ell \to \ell_{c, k}$, and this expansion holds in $Z_{\sigma_{c, k}}^{2, \infty}(\boD_\ell)$, and so, in $Z_{\sigma_{c, k}}^{2, \infty}(\boS_\ell)$. It is then sufficient to set
$$
\kappa_c := \sqrt{\frac{8 \lambda_c \, (\alpha_c^2 + 3)}{\omega_c \, \nu_c}},
$$
in order to obtain~\eqref{eq:expand-Psi-c}.

We finally conclude the proof of Theorem~\ref{thm:main} by establishing the formula in~\eqref{eq:R-symm-k}. Consider the function $\Psi$ defined by
$$
\Psi \Big( x, y + \frac{j \, \ell}{k} \Big) = R^j \Psi_{c, 1}^\frac{\ell}{k} \big( x, y \big), \quad \forall 0 \leq j \leq k - 1 \text{ and } \forall (x, y) \in \R \times \Big( 0, \frac{\ell}{k} \Big).
$$
This function is well-defined on the strip $\boS_\ell$ when $\ell \in (\ell_{c, k}, \ell_{c, k} + k \delta_{c, 1})$, and by construction, it is a solution in $\boX(\boS_\ell) \cap Z_{\sigma_{c, k}}^{2, \infty}(\boS_\ell)$ to~\eqref{eq:TW-c}. In view of~\eqref{eq:expand-Psi-c}, it is, by construction again, a perturbation of the dark soliton $S_c$ in the limit $\ell \to \ell_{c, k}$. Thus, we can find a number $\tau_{c, k} \in (0, \min \{ \delta_{c, k}, k \, \delta_{c, 1} \}]$ such that this function is in the neighbourhood of the dark soliton $S_c$ where we can classify the travelling wave solutions as the dark soliton $S_c$, the solution $\Psi_{c, k}^\ell$ and the function $\bar{\Psi}_{- c, k}^\ell$. By construction, the function $\Psi$ cannot be equal to the function $S_c$. Moreover, due to the fact that it is equal to the function $\Psi_{c, 1}^\frac{\ell}{k}$ on the strip $(0,\ell/k)$, it necessarily writes as $\Psi = \Psi_0 + Z + \mu \, \chi_{c, k}$, where $\mu$ is a positive number. Hence it must be equal to the solution $\Psi_{c, k}^\ell$, which completes the proofs of~\eqref{eq:R-symm-k} and of Theorem~\ref{thm:main}. \qed

\subsection{Outline of the paper}

Section~\ref{sec:zero-fourier-sector} is devoted to the proofs of Proposition~\ref{prop:const-N-V-0}, Lemma~\ref{lem:const-Psi-0} and Lemma~\ref{lem:deriv-eq-Psi-0} related to the inversion of the equation for the zero mode $\Psi_0$. Section~\ref{sec:higher-fourier-sectors} deals with the inversion of the equation for the function $W$ in Proposition~\ref{prop:inv-boT}. In Section~\ref{sec:fixed-point}, we give the proofs of Lemma~\ref{lem:nonlinear} and Proposition~\ref{prop:fixed-point} related to our main fixed point arguments, while we provide in Section~\ref{sec:differentiable} the lengthy, but compulsory computations leading to the statement in Lemma~\ref{lem:diff-J}. Finally, we gather in a separate appendix the spectral properties of the linearized operator $\boL_c$, which are useful to complete the proof of Theorem~\ref{thm:main}.

\section{Analysis in the zeroth Fourier sector}
\label{sec:zero-fourier-sector}

\subsection{Proof of Proposition~\ref{prop:const-N-V-0}}

We split the proof into three steps according to the three statements in Proposition~\ref{prop:const-N-V-0}.

\begin{step}
Proof of Statement $(i)$.
\end{step}

As described in the introduction, the starting point in the proof of this statement is to rewrite~\eqref{eq:N-J} under the form
$$
\boN_c(n) = 3 n^2 + J,
$$
where $\boN_c$ is the Sturm-Liouville operator introduced in~\eqref{eq:boN}. Recall that this operator is self-adjoint on $L^2(\R)$, with domain $H^2(\R)$, and that it transforms even functions into even functions. Note also that it has a unique negative eigenvalue, that its kernel is spanned by the odd function $N_c'$, and that its essential spectrum is equal to $[2 - c^2, + \infty)$. As a consequence of these properties, this operator is invertible when restricted to even square integrable functions, with bounded inverse. More precisely, given any even function $j \in L^2(\R)$, there exists a unique even function $n \in H^2(\R)$ such that
\begin{equation}
\label{eq:n-j}
\boN_c(n) = j.
\end{equation}
Moreover, there exists a positive number $A_c$, depending only on $c$, such that
\begin{equation}
\label{vergobret}
\big\| n \big\|_{H^2(\R)} \leq A_c \, \big\| j \big\|_{L^2(\R)}.
\end{equation}
In principle, the norm in the left-hand side of this inequality should be the $L^2$-norm. The fact that we can enhance this inequality to the $H^2$-norm follows from standard elliptic theory for the elliptic equation~\eqref{eq:n-j}.

The second point in the proof is to extend the previous inequality to Lebesgue spaces with exponential weights. More precisely, our goal is to prove that, given any number $\sigma \in (0, 2 \omega_c)$, and any even continuous function $j \in L_\sigma^\infty(\R)$, we have
\begin{equation}
\label{druide}
\big\| n \big\|_{W_\sigma^{2 , \infty}(\R)} \leq A \, \big\| j \big\|_{L_\sigma^\infty(\R)},
\end{equation}
for a positive number $A$, depending only on $c$ and $\sigma$. In order to verify this claim, note first that a function $j \in L_\sigma^\infty(\R)$ is square integrable, so that the function $n$ in the previous inequality is uniquely defined in $H^2(\R)$. In particular it is of class $\boC^1$ on $\R$. By continuity of the function $j$ and by~\eqref{eq:n-j} again, this function is actually of class $\boC^2$ on $\R$, that is a classical solution to~\eqref{eq:n-j}.

At this stage, we can rewrite~\eqref{eq:n-j} as
$$
- n'' + \big( 2 - c^2) n = j(n) := 6 N_c \, n + j.
$$
When the function $j(n)$ belongs to $L_\sigma^\infty(\R)$, the classical solution $n$ in $H^2(\R)$ of this equation is given by the representation formula
$$
n(x) = \frac{1}{2 \sqrt{2 - c^2}} \bigg( e^{\sqrt{2 - c^2} x} \int_x^{+ \infty} j(n)(t) \, e^{- \sqrt{2 - c^2} t} \, dt + e^{- \sqrt{2 - c^2} x} \int_{- \infty}^x j(n)(t) \, e^{\sqrt{2 - c^2} t} \, dt \bigg),
$$
from which we can derive the estimate
\begin{equation}
\label{barde}
\big\| n \big\|_{W_\sigma^{2 , \infty}(\R)} \leq A \, \big\| j(n) \big\|_{L_\sigma^\infty(\R)},
\end{equation}
where $A$ denotes, here as in the sequel, a positive number depending only on $c$ and $\sigma$, and possibly changing from an inequality to the next one.

As a consequence, we are left with showing that the function $j(n)$ is in $L_\sigma^\infty(\R)$. In this direction, we infer from the explicit formula for the function $N_c$ in~\eqref{def:N-V-c} and from~\eqref{vergobret} that
$$
\big\| j(n) \big\|_{L_\sigma^\infty(\R)} \leq A \, \big\| n \big\|_{L^\infty(\R)} + \big\| j \big\|_{L_\sigma^\infty(\R)} \leq A \big\| n \big\|_{H^2(\R)} + \big\| j \big\|_{L_\sigma^\infty(\R)}
\leq A \big\| j \big\|_{L^2(\R)} + \big\| j \big\|_{L_\sigma^\infty(\R)}.
$$
Since
$$
\big\| f \big\|_{L^2(\R)} \leq \frac{1}{\sqrt{\sigma}} \big\| f \big\|_{L_\sigma^\infty(\R)}, \quad \forall f \in L_\sigma^\infty(\R),
$$
we conclude that
$$
\big\| j(n) \big\|_{L_\sigma^\infty(\R)} \leq A \big\| j \big\|_{L_\sigma^\infty(\R)}.
$$
Combining with~\eqref{barde} is enough to obtain~\eqref{druide}.

The final point in the proof is to apply the differential version of the fixed point theorem to the functional
$$
\Xi_c(n) := \boN_c^{- 1} \big( 3 n^2 + J \big). 
$$
Since the function $J$ is even and belongs to $L_\sigma^\infty(\R)$, and since the function $n^2$ is in $L_\sigma^\infty(\R)$ when the function $n$ is, the functional $\Xi_c$ is well-defined from the closed subspace of even functions in $L_\sigma^\infty(\R)$ into itself. Moreover, the map $(n , J)$ being smooth from $L_\sigma^\infty(\R)^2$ to $L_\sigma^\infty(\R)$, and the inverse $\boN_c^{- 1}$ being also smooth by continuous linearity, so is the map $(n, J) \mapsto \Xi_c(n)$. In view of~\eqref{druide}, we additionally know that
$$
\big\| \Xi_c(n_1) - \Xi_c(n_2) \big\|_{L_\sigma^\infty(\R)} \leq 3 A \, \big\| n_1^2 - n_2^2 \big\|_{L_\sigma^\infty(\R)} \leq 3 A \, \Big( \big\| n_1 \big\|_{L_\sigma^\infty(\R)} + \big\| n_2 \big\|_{L_\sigma^\infty(\R)} \Big) \big\| n_1 - n_2 \big\|_{L_\sigma^\infty(\R)}.
$$
Hence the functional $\Xi_c$ is a $1/2$-contracting map on the closed ball of even functions $n$ in $L_\sigma^\infty(\R)$ such that 
\begin{equation}
\label{eq:n-ball}
\big\| n \big\|_{L_\sigma^\infty(\R)} \leq \frac{1}{12 A}.
\end{equation}
Finally when the function $J$ satisfies the condition in~\eqref{eq:cond-J} for a positive number $\alpha \leq 1/(24 A^2)$, any function $n$ in this ball also satisfies
$$
\big\| \Xi_c(n) \big\|_{L_\sigma^\infty(\R)} \leq A \Big( 3 \big\| n^2 \big\|_{L_\sigma^\infty(\R)} + \big\| J \big\|_{L_\sigma^\infty(\R)} \Big) \leq \frac{1}{48 A} + \frac{1}{24 A} \leq \frac{1}{12 A}.
$$
As a conclusion, we can apply the fixed point theorem to the functional $\Xi_c$ on this ball in order to find a function $n$ such that $n = \Xi_c(n)$. By construction, the even function $N = N_c + n$ is then solution to~\eqref{eq:N-J}. It is moreover in $W_\sigma^{2, \infty}(\R)$, since the inverse $\boN_c^{- 1}$ is valued in this space, and of class $\boC^2$ on $\R$ due to the continuity of the function $J$.

From the differentiable version of the fixed point theorem, we also infer that the function $N$ depends smoothly in $L_\sigma^\infty(\R)$ on the function $J \in L_\sigma^\infty(\R)$. Since the inverse $\boN_c^{- 1}$ is smooth with values into $W_\sigma^{2, \infty}(\R)$, we deduce from the fixed point equation $n = \Xi_c(n)$ that the function $N$ actually depends smoothly in $W_\sigma^{2, \infty}(\R)$ on the function $J \in L_\sigma^\infty(\R)$.

Finally we deduce from~\eqref{druide} and~\eqref{eq:n-ball} that
$$
\big\| N - N_c \big\|_{W_\sigma^{2 , \infty}(\R)} = \big\| n \big\|_{W_\sigma^{2 , \infty}(\R)} \leq A \Big( 3 \big\| n \big\|_{L_\sigma^\infty(\R)}^2 + \big\| J \big\|_{L_\sigma^\infty(\R)} \Big) \leq \frac{1}{4} \big\| N - N_c \big\|_{L_\sigma^\infty(\R)} + A \big\| J \big\|_{L_\sigma^\infty(\R)},
$$
so that
$$
\big\| N - N_c \big\|_{W_\sigma^{2 , \infty}(\R)} \leq \frac{4}{3} A\big\| J \big\|_{L_\sigma^\infty(\R)}.
$$
Up to increasing again the value of the number $A$, this completes the proof of Statement $(i)$

\begin{step}
Proof of Statement $(ii)$.
\end{step}

We first observe from~\eqref{def:N-V-c} and~\eqref{eq:cont-N-N-c} that we can decrease if necessary the value of the number $\alpha$ so that
\begin{equation}
\label{eq:low-1-N}
1 - N(x) \geq 1 - N_c(x) - A \, \alpha \geq \frac{c^2}{4}, \quad \forall x \in \R. 
\end{equation}
In this case, the function $V$ is well-defined by~\eqref{eq:V-N-H}. Since the even functions $N$, respectively $H$, are in $W_\sigma^{2, \infty}(\R) \cap \boC^2(\R)$, respectively in $W_\sigma^{1, \infty}(\R) \cap \boC^1(\R)$, the function $V$ is also even and belongs to $W_\sigma^{1, \infty}(\R) \cap \boC^1(\R)$.

By Statement $(i)$, the function $N$ additionally depends smoothly in $W_\sigma^{2, \infty}(\R)$ on the function $J \in L_\sigma^\infty(\R)$. As a consequence of~\eqref{eq:V-N-H} and~\eqref{eq:low-1-N}, the function $V$ in turn depends smoothly in $W_\sigma^{1, \infty}(\R)$ on the functions $H \in W_\sigma^{1, \infty}(\R)$ and $J \in L_\sigma^\infty(\R)$.

Concerning~\eqref{eq:cont-V-V-c}, we infer from~\eqref{eq:N-V-c} and~\eqref{eq:V-N-H} that
$$
V - V_c = \frac{c \, (N - N_c)}{2 (1 - N)} + \frac{c \, N_c \, (N - N_c)}{2 (1 - N)(1 - N_c)} + \frac{H}{1 - N}. 
$$
Combining~\eqref{def:N-V-c},~\eqref{eq:cont-N-N-c} and~\eqref{eq:low-1-N}, we first obtain
$$
\big\| V - V_c \big\|_{L_\sigma^\infty(\R)} \leq A \, \Big( \big\| H \big\|_{L_\sigma^\infty(\R)} + \big\| J \big\|_{L_\sigma^\infty(\R)} \Big),
$$
for some further positive number $A$. Differentiating the previous identity for the difference $V - V_c$, we also have
\begin{align*}
V' - V_c' = & \frac{c \, (N' - N'_c)}{2 (1 - N)} + \frac{c \, (N - N_c) \, N'}{2 (1 - N)^2} + \frac{c \, N_c' \, (N - N_c)}{2 (1 - N)(1 - N_c)} + \frac{c \, N_c \, (N' - N_c')}{2 (1 - N)(1 - N_c)} \\
& + \frac{c \, N_c \, (N - N_c) \, N'}{2 (1 - N)^2 (1 - N_c)} + \frac{c \, N_c \, (N - N_c) N_c'}{2 (1 - N) (1 - N_c)^2} + \frac{H'}{1 - N} + \frac{H \, N'}{(1 - N)^2}.
\end{align*}
Arguing similarly, we obtain~\eqref{eq:cont-V-V-c}, which completes the proof of Statement $(ii)$.

\begin{step}
Proof of Statement $(iii)$.
\end{step}

Set $n_1 := N_1 - N_c$ and $n_2 := N_2 - N_c$. By construction, we have
$$
n_1 - n_2 = \boN_c^{- 1} \Big( 3 \big( n_1^2 - n_2^2 \big) + J_1 - J_2 \Big),
$$
so that by~\eqref{druide},
$$
\big\| n_1 - n_2 \big\|_{W_\sigma^{2 , \infty}(\R)} \leq A \, \bigg( 3 \Big( \big\| n_1 \big\|_{L_\sigma^\infty(\R)} + \big\| n_2 \big\|_{L_\sigma^\infty(\R)} \Big) \big\| n_1 - n_2 \big\|_{L_\sigma^\infty(\R)} + \big\| J_1 - J_2 \big\|_{L_\sigma^\infty(\R)} \bigg).
$$
Invoking~\eqref{eq:n-ball} for both the functions $n_1$ and $n_2$ is then enough to guarantee that
$$
\big\| n_1 - n_2 \big\|_{W_\sigma^{2 , \infty}(\R)} \leq \frac{1}{2} \big\| n_1 - n_2 \big\|_{L_\sigma^\infty(\R)} + A \big\| J_1 - J_2 \big\|_{L_\sigma^\infty(\R)},
$$
and to conclude that
\begin{equation}
\label{forgeron}
\big\| N_1 - N_2 \big\|_{W_\sigma^{2 , \infty}(\R)} \leq 2 A \big\| J_1 - J_2 \big\|_{L_\sigma^\infty(\R)}.
\end{equation}
Concerning the difference $V_1 - V_2$, we infer from~\eqref{eq:V-N-H} that
$$
V_1 - V_2 = \frac{c \, (N_1 - N_2)}{2 (1 - N_1)} + \frac{c \, N_2 \, (N_1 - N_2)}{2 (1 - N_1)(1 - N_2)} + \frac{H_1 - H_2}{1 - N_1} + \frac{H_2 \, (N_1 - N_2)}{(1 - N_1)(1 - N_2)}.
$$
Invoking~\eqref{eq:low-1-N} for both the functions $N_1$ and $N_2$, and using~\eqref{forgeron}, we can increase if necessary the value of the number $A$ so that
$$
\big\| V_1 - V_2 \big\|_{L_\sigma^\infty(\R)} \leq A \Big( \big\| J_1 - J_2 \big\|_{L_\sigma^\infty(\R)} + \big\| H_1 - H_2 \big\|_{L_\sigma^\infty(\R)} \Big).
$$
Differentiating the previous expression of the difference $V_1 - V_2$ and arguing similarly is then sufficient to complete the proofs of~\eqref{eq:Lipschitz-N-V} and of Proposition~\ref{prop:const-N-V-0}. \qed

\subsection{Proof of Lemma~\ref{lem:const-Psi-0}}

Consider first two even functions $N \in W_\sigma^{2, \infty}(\R) \cap \boC^2(\R)$ and $V \in W_\sigma^{1, \infty}(\R) \cap \boC^1(\R)$ satisfying the condition in~\eqref{eq:cond-N-V}. Since the number $\beta$ in this condition is less than $c^2/4$, it follows from this condition, the fact that
\begin{equation}
\label{la-tene}
\big\| f \big\|_{L^\infty(\R)} \leq \big\| f \big\|_{L_\sigma^\infty(\R)}, \quad \forall f \in L_\sigma^\infty(\R),
\end{equation}
and the formula for the function $N_c$ in~\eqref{def:N-V-c} that
\begin{equation}
\label{celte}
1 - N \geq 1 - 2 \omega_c^2 - \beta \geq \frac{c^2}{4} > 0.
\end{equation}
In view of this inequality and of the definition of the function $\theta$ in~\eqref{eq:theta}, the function $\Psi$ is well-defined and of class $\boC^2$ on $\R$.

Since the function $V$ is even, we also check that
$$
\theta(- x) = \frac{\pi}{2} - \int_0^x V(t) \, dt = \pi - \theta(x),
$$
and then deduce that
$$
\Psi(- x) = \sqrt{1 - N(- x)} \, e^{i \theta( -x)} = \sqrt{1 - N(x)} \, e^{i (\pi - \theta(x))} = - \overline{\Psi(x)}.
$$

Note additionally that
\begin{equation}
\label{gaulois}
\Big| e^{i \theta(x)} - e^{i \theta_c(x)} \Big| = \Big| e^{i \int_0^x (V(t) - V_c(t)) \, dt} - 1 \Big| \leq \bigg| \int_0^x \big| V(t) - V_c(t) \big| \, dt \bigg| \leq \frac{1}{\sigma} \big\| V - V_c \big\|_{L_\sigma^\infty(\R)}.
\end{equation}
Since
$$
\Big| \Psi - S_c \Big| \leq \frac{|N - N_c|}{\sqrt{1 - N} + \sqrt{1 - N_c}} + \sqrt{1 - N_c} \, \Big| e^{i \theta} - e^{i \theta_c} \Big|,
$$
it then follows from~\eqref{celte} and~\eqref{gaulois} that
\begin{equation}
\label{galate}
\big\| \Psi - S_c \big\|_{L^\infty(\R)} \leq \frac{2}{|c|} \big\| N - N_c \big\|_{L_\sigma^\infty(\R)} + \frac{1}{\sigma} \, \big\| V - V_c \big\|_{L_\sigma^\infty(\R)}.
\end{equation}

Similarly we derive from the formula
\begin{equation}
\label{corent}
\Psi' = \Big( - \frac{N'}{2 \sqrt{1 - N}} + i \, \sqrt{1 - N} \, V \Big) \, e^{i \theta},
\end{equation}
that
\begin{align*}
\big\| \Psi' - S_c' \big\|_{L_\sigma^\infty(\R)} \leq & \bigg( \Big\| \frac{N_c'}{2 \sqrt{1 - N_c}} \Big\|_{L_\sigma^\infty(\R)} + \Big\| \sqrt{1 - N_c} \, V_c \Big\|_{L_\sigma^\infty(\R)} \bigg) \, \Big\| e^{i \theta} - e^{i \theta_c}\Big\|_{L^\infty(\R)} \\
& + \Big\| \frac{N_c' - N'}{2 \sqrt{1 - N}} \Big\|_{L_\sigma^\infty(\R)} + \Big\| \frac{N_c - N}{2 \sqrt{1 - N} \sqrt{1 - N_c} (\sqrt{1 - N} + \sqrt{1 - N_c})} \Big\|_{L_\sigma^\infty(\R)} \\
& + \Big\| \sqrt{1 - N} (V - V_c) \Big\|_{L_\sigma^\infty(\R)} + \Big\| \frac{(N_c - N) V_c}{\sqrt{1 - N} + \sqrt{1 - N_c}} \Big\|_{L_\sigma^\infty(\R)}.
\end{align*}
Since $\sigma \in (0, 2 \omega_c)$, the formulae in~\eqref{def:N-V-c} guarantee that the functions $N_c'$ and $V_c$ belong to $L_\sigma^\infty(\R)$. Combining with~\eqref{celte} and~\eqref{gaulois}, we are led to the estimate
\begin{equation}
\label{hallstatt}
\big\| \Psi' - S_c' \big\|_{L_\sigma^\infty(\R)} \leq B \Big( \big\| N - N_c \big\|_{W_\sigma^{1, \infty}(\R)} + \big\| V - V_c \big\|_{L_\sigma^\infty(\R)} \Big),
\end{equation}
for some positive number $B$, depending only on $c$ and $\sigma$.

As a direct consequence of this estimate, the derivative $\Psi'$ is square-integrable on $\R$. So is the function $1 - |\Psi|^2 = N$, and therefore, the function $\Psi$ belongs to the energy set $\boX(\R)$.

We finally turn to the second order derivative
\begin{equation}
\label{gergovie}
\Psi'' = \Big( - \frac{N''}{2 \sqrt{1 - N}} - \frac{(N')^2}{4 (1 - N)^\frac{3}{2}} -\sqrt{1 - N} \, V^2 - i \frac{N' \, V}{\sqrt{1 - N}} + i \sqrt{1 - N} \, V' \Big) \, e^{i \theta}.
\end{equation}
Since the functions $N_c''$ and $V_c'$ are also in $L_\sigma^\infty(\R)$, and the function $t \mapsto t^{- 3/2}$ is Lipschitz on $[c^2/4, + \infty)$, we can argue as for the proof of~\eqref{hallstatt} in order to get
$$
\big\| \Psi'' - S_c'' \big\|_{L_\sigma^\infty(\R)} \leq B \Big( \big\| N - N_c \big\|_{W_\sigma^{2, \infty}(\R)} + \big\| V - V_c \big\|_{W_\sigma^{1, \infty}(\R)} \Big),
$$
for some possibly further positive number $B$. Combining with~\eqref{galate} and~\eqref{hallstatt} is enough to conclude the proof of~\eqref{eq:diff-Psi-S-c}

Concerning the smoothness of the map $(N, V) \mapsto \Psi$, we first derive from~\eqref{eq:theta} that the dependence of the function $\theta$ on the function $V$ is of polynomial nature. As a result, the dependence of the function $\theta \in Z_\sigma^{2, \infty}(\R)$ on the function $V \in W_\sigma^{1, \infty}(\R)$ is smooth. Since the function $\theta \mapsto e^{i \theta}$ is smooth with bounded derivatives, the dependence of the function $e^{i \theta} \in Z_\sigma^{2, \infty}(\R)$ on the function $V \in W_\sigma^{1, \infty}(\R)$ is also smooth.

On the other hand, the function $t \mapsto \sqrt{t}$ is smooth on $[c^2/4,+ \infty)$, with bounded derivatives. As a consequence of~\eqref{celte}, the function $\sqrt{1 - N}$ depends smoothly in $Z_\sigma^{2, \infty}(\R)$ on the map $N \in W_\sigma^{2, \infty}(\R)$. By definition of the function $Z$, its dependence in $Z_\sigma^{2, \infty}(\R)$ on the functions $N \in W_\sigma^{2, \infty}(\R)$ and $V \in W_\sigma^{1, \infty}(\R)$ is also smooth.

For the proof of~\eqref{eq:Lipschitz-Psi} finally, we can argue as for the proof of~\eqref{galate} to write
$$
\big\| \Psi_1 - \Psi_2 \big\|_{L^\infty(\R)} \leq \frac{2}{|c|} \big\| N_1 - N_2 \big\|_{L_\sigma^\infty(\R)} + \frac{1}{\sigma} \, \big\| V_1 - V_2 \big\|_{L_\sigma^\infty(\R)}.
$$
Replacing the pairs $(N, V)$ and $(N_c, V_c)$ by the pairs $(N_1, V_1)$ and $(N_2, V_2)$ in the proof of~\eqref{hallstatt}, we are directly led to
\begin{align*}
\big\| \Psi_1' - \Psi_2' \big\|_{L_\sigma^\infty(\R)} \leq & \frac{1}{\sigma} \, \Big\| V_1 - V_2 \Big\|_{L_\sigma^\infty(\R)} \, \bigg( \Big\| \frac{N_1'}{2 \sqrt{1 - N_1}} \Big\|_{L_\sigma^\infty(\R)} + \Big\| \sqrt{1 - N_1} \, V_1 \Big\|_{L_\sigma^\infty(\R)} \bigg) \\
& + B \Big( \big\| N_1 - N_2 \big\|_{W_\sigma^{1, \infty}(\R)} + \big\| V_1 - V_2 \big\|_{L_\sigma^\infty(\R)} \Big).
\end{align*}
Moreover, we can infer from~\eqref{eq:cond-N-V} that
\begin{align*}
\Big\| \frac{N_1'}{2 \sqrt{1 - N_1}} \Big\|_{L_\sigma^\infty(\R)} + \Big\| \sqrt{1 - N_1} \, V_1 \Big\|_{L_\sigma^\infty(\R)} \leq & \frac{1}{|c|} \Big\| N_1' \Big\|_{L_\sigma^\infty(\R)} + \Big\| V_1 \Big\|_{L_\sigma^\infty(\R)} \\
\leq & \frac{1}{|c|} \Big\| N_c' \Big\|_{L_\sigma^\infty(\R)} + \Big\| V_c \Big\|_{L_\sigma^\infty(\R)} + \Big( 1 + \frac{1}{|c|} \Big) \beta.
\end{align*}
Since $\beta \leq c^2/4$, this is enough to show~\eqref{hallstatt} for the functions $\Psi_1$ and $\Psi_2$ instead of the functions $\Psi$ and $S_c$, and possibly for some further positive number $B$, depending only on $c$ and $\sigma$. In view of~\eqref{gergovie}, we can similarly combine~\eqref{eq:cond-N-V} and the inequality $\beta \leq c^2/4$ to check that
$$
\big\| \Psi_1'' - \Psi_2'' \big\|_{L_\sigma^\infty(\R)} \leq B \Big( \big\| N_1 - N_2 \big\|_{W_\sigma^{2, \infty}(\R)} + \big\| V_1 - V_2 \big\|_{W_\sigma^{1, \infty}(\R)} \Big).
$$
This concludes the proof of~\eqref{eq:Lipschitz-Psi} and of Lemma~\ref{lem:const-Psi-0}. \qed

\subsection{Proof of Lemma~\ref{lem:deriv-eq-Psi-0}}

In view of Lemma~\ref{lem:const-Psi-0}, the function $\Psi_0$ is of class $\boC^2$ on $\R$ . Moreover, its first and second order derivatives are given by the formulae in~\eqref{corent} and~\eqref{gergovie}, with $N = N_0$, $V = V_0$ and $\theta = \theta_0$. The main difficulty in the proof is then to establish that the function
$$
D_0 := \frac{1}{4} N_0^2 - \frac{1}{2} |\Psi_0'|^2,
$$
is equal to $- G_0$, where $G_0$ is given by~\eqref{def:G-0}. Observe here that this latter function is well-defined, bounded and of class $\boC^1$ on $\R$, with
\begin{equation}
\label{bibracte}
G_0' = \text{Re} \big( \Psi_0' \, \bar{F}_0 \big).
\end{equation}
This observation follows from the fact that the functions $\Psi_0'$ and $F_0$ are both continuous and square integrable on $\R$ by~\eqref{eq:diff-Psi-S-c} and by the assumptions on the function $F_0$. As a consequence, the function $D_0$ is of class $\boC^1$ on $\R$, and we can infer from~\eqref{corent} and~\eqref{gergovie} that
\begin{equation}
\label{alesia}
\begin{split}
D_0' = & \frac{1}{2} N_0 \, N_0' - \text{Re} \big( \Psi_0' \, \Psi_0'' \big) \\
= & \frac{1}{2} N_0 \, N_0' - \frac{N_0' \, N_0''}{4 (1 - N_0)} - \frac{(N_0')^3}{8 (1 - N_0)^2} + \frac{1}{2} N_0' \, V_0^2 - V_0 \, V_0' \, \big( 1 - N_0 \big).
\end{split}
\end{equation}

In order to simplify this identity, we first invoke~\eqref{eq:N-0}. Concerning the right-hand side of this equation, it follows again from~\eqref{eq:diff-Psi-S-c} and from our assumptions on the function $F_0$ that the function $\text{Re}( \Psi_0 \, \bar{F}_0)$ is continuous and square integrable on the line. As for the function $G_0$, we can check that the function $H_0$ is well-defined, bounded and of class $\boC^1$ on $\R$, with
\begin{equation}
\label{lutece}
H_0' = \text{Re} \big( i \Psi_0 \, \bar{F}_0 \big).
\end{equation}
Hence we are allowed to multiply~\eqref{eq:N-0} by the derivative $N_0'$ and integrate from $- \infty$ to an arbitrary real number $x$. Keeping in memory that the functions $N_0$ and $N_0'$ have vanishing limits at $\pm \infty$ due to their exponential decay, we are led to
$$
- \frac{1}{2} \big( N_0'(x) \big)^2 + \frac{2 - c^2}{2} N_0(x)^2 - N_0(x)^3 = \int_{- \infty}^x N'_0(t) \Big( 2 \text{Re} \big( \Psi_0(t) \, \bar{F}_0(t) \big) + 4 G_0(t) + 2 c H_0(t) \Big) \, dt.
$$
Integrating by part the last two terms in the integral above, we infer from~\eqref{bibracte} and~\eqref{lutece} that
\begin{align*}
\int_{- \infty}^x N'_0(t) \Big( 4 G_0(t) + 2 c H_0(t) \Big) \, dt = & 4 N_0(x) \, G_0(x) + 2 c N_0(x) \, H_0(x) \\
& - \int_{- \infty}^x N_0(t) \Big( 4 \text{Re} \big( \Psi_0'(t) \, \bar{F}_0(t) \big) + 2 c \text{Re} \big( i \Psi_0(t) \, \bar{F}_0(t) \big) \Big) \, dt.
\end{align*}
Going back to~\eqref{corent}, we additionally observe that
\begin{equation}
\label{avaricum}
\text{Re} \big( \Psi_0' \, \bar{F}_0 \big) = - \frac{N_0'}{2 (1 - N_0)} \, \text{Re} \big( \Psi_0 \, \bar{F}_0 \big) + V_0 \, \text{Re} \big( i \Psi_0 \, \bar{F}_0 \big),
\end{equation}
and obtain the identity
\begin{align*}
- \frac{1}{2} \big( N_0'(x) \big)^2 & +\frac{2 - c^2}{2} N_0(x)^2 - N_0(x)^3 = 4 N_0(x) \, G_0(x) + 2 c N_0(x) \, H_0(x) \\
& + \int_{- \infty}^x \Big( \frac{2 N_0'(t)}{1 - N_0(t)} \text{Re} \big( \Psi_0'(t) \, \bar{F}_0(t) \big) - \big( 4 N_0(t) \, V_0(t) + 2 c N_0(t) \big) \text{Re} \big( i \Psi_0(t) \, \bar{F}_0(t) \big) \Big) \, dt.
\end{align*}
Combining with~\eqref{eq:N-0} again, we are left with
\begin{equation}
\label{burdigala}
\begin{split}
& \frac{1}{2} N_0(x) \, N_0'(x) - \frac{N_0'(x) \, N_0''(x)}{4 (1 - N_0(x))} - \frac{(N_0'(x))^3}{8 (1 - N_0(x))^2} \\
= & \frac{N_0'(x)}{4 (1 - N_0(x))^2} \bigg( c^2 N_0(x) \Big( 1 - \frac{N_0(x)}{2} \Big) + 2 \big( 1 - N_0(x) \big) \, \text{Re} \big( \Psi_0(x) \, \bar{F}_0(x) \big) + 4 G_0(x) + 2 c H_0(x) \\
& + \int_{- \infty}^x \Big( \frac{2 N_0'(t)}{1 - N_0(t)} \text{Re} \big( \Psi_0'(t) \, \bar{F}_0(t) \big) - \big( 4 N_0(t) \, V_0(t) + 2 c N_0(t) \big) \text{Re} \big( i \Psi_0(t) \, \bar{F}_0(t) \big) \Big) \, dt \bigg).
\end{split}
\end{equation}
Using~\eqref{avaricum} again, we next check that
\begin{equation}
\label{vesontio}
\begin{split}
\int_{- \infty}^x \Big( & \frac{2 N_0'(t)}{1 - N_0(t)} \text{Re} \big( \Psi_0'(t) \, \bar{F}_0(t) \big) - \big( 4 N_0(t) \, V_0(t) + 2 c N_0(t) \big) \text{Re} \big( i \Psi_0(t) \, \bar{F}_0(t) \big) \Big) \, dt \\
+ & 4 G_0(x) + 2 c H_0(x) = \int_{- \infty}^x \Big( 4 \big( 1 - N_0(t) \big) V_0(t) + 2 c \big( 1 - N_0(t) \big) \Big) \, \text{Re} \big( i \Psi_0(t) \, \bar{F}_0(t) \big) \, dt.
\end{split}
\end{equation}
At this stage, we can differentiate~\eqref{eq:V-0} in order to obtain
\begin{equation}
\label{condate}
\text{Re} \big( i \Psi_0 \, \bar{F}_0 \big) = - \frac{c}{2} N_0' + \big( 1 - N_0 \big) \, V_0' - N_0' \, V_0.
\end{equation}
Inserting this identity in the previous integral gives
\begin{align*}
\int_{- \infty}^x \Big( 4 \big( 1 & - N_0(t) \big) V_0(t) + 2 c \big( 1 - N_0(t) \big) \Big) \, \text{Re} \big( i \Psi_0(t) \, \bar{F}_0(t) \big) \, dt \\
& = 2 \big( 1 - N_0(x) \big)^2 \, V_0(x)^2 + 2 c \big( 1 - N_0(x) \big)^2 \, V_0(x) - c^2 N_0(x) \Big( 1 - \frac{N_0(x)}{2} \Big).
\end{align*}
Gathering with~\eqref{burdigala} and~\eqref{vesontio}, we are led to
$$
\frac{1}{2} N_0 \, N_0' - \frac{N_0' \, N_0''}{4 (1 - N_0)} - \frac{(N_0')^3}{8 (1 - N_0)^2} = \frac{N_0'}{2 (1 - N_0)} \, \text{Re} \big( \Psi_0 \, \bar{F}_0 \big) + \frac{1}{2} N_0' \, V_0^2 + \frac{c}{2} N_0' \, V_0.
$$
As a consequence, we can simplify~\eqref{alesia} as
$$
D_0' = \frac{N_0'}{2 (1 - N_0)} \, \text{Re} \big( \Psi_0 \, \bar{F}_0 \big) + N_0' \, V_0^2 + \frac{c}{2} N_0' \, V_0 - V_0 \, V_0' \, \big( 1 - N_0 \big).
$$
Finally, we deduce from~\eqref{condate}, and then from~\eqref{avaricum}, that
$$
D_0' = \frac{N_0'}{2 (1 - N_0)} \, \text{Re} \big( \Psi_0 \, \bar{F}_0 \big) - V_0 \, \text{Re} \big( i \Psi_0 \, \bar{F}_0 \big) = - \text{Re} \big( \Psi_0' \, \bar{F}_0 \big).
$$
This is enough to conclude that
\begin{equation}
\label{uxellodunum}
\frac{1}{4} N_0^2 - \frac{1}{2} |\Psi_0'|^2 = - G_0.
\end{equation}

With this identity at hand, we can check that the function $\Psi_0$ is solution to the first equation in~\eqref{eq:sys-TW-c}. We indeed derive from~\eqref{corent} and~\eqref{gergovie} that
\begin{align*}
- i c \Psi_0' - \Psi_0'' - \Psi_0 \big( 1 - |\Psi_0|^2 \big) = \frac{e^{i \theta_0}}{\sqrt{1 - N_0}} \bigg( & c \big( 1 - N_0 \big) \, V_0 + \frac{N_0''}{2} + |\Psi_0'|^2 - N_0 \big( 1 - N_0) \\
& + i \Big( \frac{c}{2} N_0' - \big( 1 - N_0 \big) \, V_0' + N_0' \, V_0 \Big) \bigg).
\end{align*}
Using~\eqref{eq:V-0},~\eqref{uxellodunum}, and then~\eqref{eq:N-0}, we observe that
$$
c \big( 1 - N_0 \big) \, V_0 + \frac{N_0''}{2} + |\Psi_0'|^2 - N_0 \big( 1 - N_0) = \frac{c^2 N_0}{2} + c H_0 + \frac{N_0''}{2} + 2 G_0 - N_0 + \frac{3}{2} N_0^2 = - \text{Re} \big( \Psi_0 \, \bar{F}_0 \big).
$$
Invoking again~\eqref{condate}, and then the formula $\Psi_0 = \sqrt{1 - N_0} \, \exp(i \theta_0)$, we conclude that
$$
- i c \Psi_0' - \Psi_0'' - \Psi_0 \big( 1 - |\Psi_0|^2 \big) = - \frac{e^{i \theta_0}}{\sqrt{1 - N_0}} \Big( \text{Re} \big( \Psi_0 \, \bar{F}_0 \big) + i \text{Re} \big( i \Psi_0 \, \bar{F}_0 \big) \Big)= - F_0,
$$
which completes the proof of Lemma~\ref{lem:deriv-eq-Psi-0}. \qed

\section{Analysis in the higher Fourier sectors}
\label{sec:higher-fourier-sectors}

To recap the objective for the higher Fourier sectors, for any function $g \in L_{0, s}^2(\boD_\ell)$, and under the condition in~\eqref{eq:cond-unif-psi-0} for the functions $\psi_0$ and $N_0$, we look for a solution $w$ in $H_{0, s}^2(\boD_\ell) \cap \{ \chi_k \}^\perp$ to
\begin{equation}
\label{eq:high-eq}
\pi_k \big( \boT(w) - g \big) = 0.
\end{equation}
The notation $\pi_k$ refers to the orthogonal projection on the orthogonal complement $\{ \chi_k \}^\perp$ of the function $\chi_k$ in $L^2(\boD_\ell)$. Moreover we will show that the function $w$ satisfies the bound in~\eqref{eq:cont-H-2-w}, as well as the additional bound in~\eqref{eq:cont-w-weighted} for positive numbers $\tau < \sigma$ small enough, when the function $g$ belongs to $L_\sigma^\infty(\boD_\ell)$.

Recall here that, expanding both the functions $w$ and $g$ in Fourier modes as in~\eqref{eq:dec-Fourier}, the problem $\boT(w) = g$ is transformed into the collection of ordinary differential equations
\begin{equation}
\label{eq:mode-k-ode}
\boT_j \big( w_j \big) = - i c w_j' - w_j'' - \big( 1 - |\psi_0|^2 \big) \, w_j + 2 \text{Re} \big( w_j \, \bar{\psi}_0 \big)\psi_0 +\frac{\pi^2 j^2}{\ell^2} \, w_j = g_j,
\end{equation}
for each integer $j \geq 1$. Here the operator $\boT_j$ is a shift by a factor $\pi^2 j^2/\ell^2$ of the operator 
\begin{equation}
\label{eq:T-c-operator}
\boT_c \big( w \big) = - i c w' - w'' - \big( 1 - \big| \psi_0 \big|^2 \big) \, w + 2 \text{Re} \big( w \, \bar{\psi}_0\big) \psi_0.
\end{equation}
As discussed in Subsection~\ref{sub:high-sectors}, under the condition in~\eqref{eq:cond-unif-psi-0} for the function $\psi_0$, the operator $\boT_c$ can be seen as a perturbation of the operator $\boL_c$, and more precisely, setting $\varepsilon_0 := \psi_0 - S_c$ and $n_0 := N_0 - N_c$,
$$
\boT_c(w) = \boL_c(w) - w \, n_0 + 2 S_c \, \text{Re} \big( w \, \bar{\varepsilon}_0 \big) + 2 \varepsilon_0 \, \text{Re} \big( w \, \bar{S}_c \big) + 2 \varepsilon_0 \, \text{Re}\big( w \, \bar{\varepsilon}_0 \big).
$$
Thus, under the assumption that $n_0$ and $\varepsilon_0$ satisfy the uniform control in~\eqref{eq:cond-unif-psi-0}, we have the bound
\begin{equation}
\label{eq:T-c-L-c-difference-L-2-bound}
\begin{split}
\big\| \boT_c(w) - \boL_c(w) \big\|_{L^2(\R)} \leq & \Big( \big\|n_0 \big\|_{L^\infty(\R)} + 2 \big\|\varepsilon_0 \big\|_{L^\infty(\R)} \big( 2 + \sqrt{2} c + \big\| \varepsilon_0 \big\|_{L^\infty(\R)} \big) \Big) \, \big\| w \big\|_{L^2(\R)} \\
\leq & \gamma \, \big( 5 + 2 \sqrt{2} c + 2 \gamma\big) \big\| w \big\|_{L^2(\R)}.
\end{split}
\end{equation}
Due to this bound, the invertibility properties of the operator $\boT_j$ are closely related to the invertibility properties of the operator $\boL_c + \pi^2 j^2\ell^{-2} \, \boI$, where $\boI$ stands for the identity operator. In particular, the unique negative eigenvalue $-\lambda_c$ of $\boL_c$ (see Lemma~\ref{lem:neg-value}) becomes an obstruction to invertibility whenever $\ell$ is close to the critical width $\ell_{c,j}$ defined in~\eqref{def:ell-c}.

As a consequence, for a fixed integer $k \geq 1$, whenever $\ell$ is close to $\ell_{c, k}$, the invertibility of $\boT_j$ depends on whether $j > k$, $j = k$, or $j < k$, and thus our analysis will naturally consist of dealing with these three cases separately.

\subsection{Analysis of the operators $\boT_j$ for $j > k$}
\label{subsec:j-greater-than-k}

Let
$$
L_{> k}^2(\boD_\ell) := \big\{ w \in L^2(\boD_\ell) : w_j = 0, \forall 0 \leq j \leq k \big\},
$$
and define similarly $H_{> k}^s(\boD_\ell) := H^s(\boD_\ell) \cap L_{> k}^2(\boD_\ell)$ for $s \geq 1$. On the closed subspace $L_{> k}^2(\boD_\ell)$, we can deal with every Fourier mode at once instead of constructing a solution separately for each integer $j > k$. Moreover, on this subspace of $\{ \chi_k \}^\perp$, we can solve $\boT(w) = g$ without adding the orthogonal projection $\pi_k$. The construction is based on the following lemma.

\begin{lemma}
\label{lem:lax-milgram}
Consider a one-variable matrix-valued function $M \in L^\infty(\R, \boM_2(\R))$, and the corresponding bilinear form
$$
\boB \big( U, V \big) := \int_{\boD_\ell} \Big( \text{Re} \big( \nabla U \cdot \nabla \bar{V}\big) - \text{Re} \big( i c \partial_x U \, \bar{V} \big) + \text{Re} \big( M \, U \, \bar{V} \big) \Big),
$$
on $H^1(\boD_\ell)$, where the $2 \times 2$ matrix field $M$ acts on the complex number $U$ by the usual isomorphism between $\C$ and $\R^2$. Assume the existence of a positive number $\kappa$ such that for all $U \in H_{> k}^1(\boD_\ell)$,
\begin{equation}
\label{ineq:bilinear-form-coercivity}
\boB \big( U, U \big) \geq \kappa \big\| U \big\|_{H^1(\boD_\ell)}^2.
\end{equation}
Then for all $F \in L_{> k}^2(\boD_\ell)$, there exists a unique solution $U \in H_{> k}^2(\boD_\ell)$ to
$$
- i c \partial_x U - \Delta U + M \big( U \big) = F.
$$
Moreover, there exists a positive number $C_1$, depending only on $\kappa$ and the uniform norm of $M$, such that
\begin{equation}
\label{eq:cont-U-H-2}
\big\| U \big\|_{H^2(\boD_\ell)} \leq C_1 \big\| F \big\|_{L^2(\boD_\ell)}.
\end{equation}
If the function $F$ is also in $L_\sigma^\infty(\boD_\ell)$ for some positive number $\sigma$, then the solution $U$ belongs to $L_\tau^\infty(\boD_\ell)$ for any number $0 < \tau < \min \{ \sigma, \sqrt{\kappa} \} $, and there exists a positive number $C_2$, depending only on $c$, $\ell$, $\kappa - \tau^2$, $\sigma - \tau$, $\tau$, and the uniform norm of $M$ such that
\begin{equation}
\label{eq:cont-weighted-U-F}
\big\|U \big\|_{L_\tau^\infty(\boD_\ell)} \leq C_2 \big\| F \big\|_{L_\sigma^\infty(\boD_\ell)}.
\end{equation}
\end{lemma}

\begin{proof}
The proof can be directly adapted from~\cite[Lemma 11]{AftGrSa1}, and is therefore omitted.
\end{proof}

We apply Lemma~\ref{lem:lax-milgram} to the bilinear form associated to the operator $\boT$, namely
\begin{equation}
\label{def:T-c-bilinear-form}
\boB\big( w_1, w_2 \big) := \int_{\boD_\ell} \Big( \text{Re} \big( \nabla w_1 \cdot \nabla \bar{w}_2 \big) - \text{Re} \big( i c \partial_x w_1 \, \bar{w}_2 \big) - \big( 1 - |\psi_0|^2 \big) \, \text{Re} \big( w_1 \, \bar{w}_2 \big) + \text{Re} \big( M_0 \, w_1 \, \bar{w}_2 \big) \Big),
\end{equation}
for any functions $(w_1, w_2) \in H^1(\boD_\ell)^2$. Here we can calculate from the definition of the operator $\boT$ in~\eqref{def:boT} that the matrix $M_0$ is given by
\begin{equation}
\label{def:M-matrix}
 M_0 = \begin{pmatrix} - 1 + |\psi_0|^2 + 2 \text{Re}(\psi_0)^2 & 2 \text{Re}(\psi_0) \, \text{Im}(\psi_0) \\
 2 \text{Re}(\psi_0) \, \text{Im}(\psi_0) & - 1 + |\psi_0|^2 + 2 \text{Im}(\psi_0)^2 \end{pmatrix}.
\end{equation}
To fix the notation, we also define the continuous self-adjoint bilinear form associated to the natural extension of the operator $\boL_c$ to $\boD_\ell$ , that is
\begin{equation}
\label{def:L-c-bilinear-form}
\boB_c \big(w_1, w_2\big) := \int_{\boD_\ell} \big( \text{Re} \big( \partial_x w_1 \, \partial_x \bar{w}_2 \big) -\text{Re} \big( i c \partial_x w_1 \, \bar{w}_2 \big) - \big( 1 - |S_c|^2 \big) \, \text{Re} \big( w_1 \bar{w}_2\big) + \text{Re} \big( M_c \, w_1 \, \bar{w}_2\big) \Big),
\end{equation}
where this time the matrix $M_c$ is given by~\eqref{eq:M-c-matrix}. In view of the uniform bound for the functions $n_0$ and $\varepsilon_0$ in~\eqref{eq:cond-unif-psi-0}, we can compare the matrix $M_0$ to $M_c$, and conclude that $\boB$ is a continuous bilinear form, with norm depending only on $c$ and $\gamma$,
\begin{equation}
\label{ineq:L-c-bilinear-form-estimate}
\Big| \boB \big( w_1, w_2 \big) \Big| \leq 6 \big( 1 + c + \omega_c^2 + \gamma + \gamma^2 \big) \, \big\|w_1 \big\|_{H^1(\boD_\ell)} \big\| w_2 \big\|_{H^1(\boD_\ell)}.
\end{equation}
Moreover, because the function $\psi_0$ carries the same symmetries as the dark soliton $S_c$, $\boB$ is a self-adjoint bilinear form, just like $\boB_c$.

Now suppose further that the function $w$ is in $H_{> k}^1(\boD_\ell)$. Then the Parseval identity for the $y$ variable gives us
\begin{equation}
\label{eq:T-c-lower-bound-0}
\int_{\boD_\ell} \big| \partial_y w \big|^2 \geq \frac{\pi^2 \, (k + 1)^2}{\ell^2} \int_{\boD_\ell} \big| w \big|^2.
\end{equation}
Hence, comparing the bilinear forms $\boB$ and $\boB_c$, and using~\eqref{eq:T-c-L-c-difference-L-2-bound}, we obtain
$$
\boB \big( w, w \big) \geq \boB_c \big( w, w \big) + \Big(\frac{\pi^2 \, (k + 1)^2}{\ell^2} - \gamma \big( 5 + 2 \sqrt{2} c + 2 \gamma \big) \Big) \, \big\| w \big\|_{L^2(\boD_\ell)}^2.
$$
By Lemma~\ref{lem:neg-value} and definition~\eqref{def:ell-c}, we know that
$$
\boB_c \big(w, w \big) \geq - \lambda_c \big\| w \big\|_{L^2(\boD_\ell)}^2 = - \frac{\pi^2 \, k^2}{\ell_{c, k}^2} \big\| w \big\|_{L^2(\boD_\ell)}^2,
$$
and so we have
\begin{equation}
\label{eq:T-c-lower-bound-1}
\boB \big( w, w \big) \geq \Big( \frac{\pi^2 \, (k + 1)^2}{\ell^2} - \frac{\pi^2 \, k^2}{\ell_{c, k}^2} - \gamma \big( 5 + 2 \sqrt{2} c + 2 \gamma \big) \Big) \big\| w \big\|_{L^2(\boD_\ell)}^2.
\end{equation}
On the other hand, we can calculate directly from~\eqref{def:T-c-bilinear-form} that
\begin{equation}
\label{eq:T-c-lower-bound-2}
\boB \big( w, w \big) \geq 2 \omega_c^2 \, \big\| \nabla w \big\|_{L^2(\boD_\ell)}^2 - \Big( \frac{5}{2} + \gamma \Big) \big\| w \big\|_{L^2(\boD_\ell)}^2,
\end{equation}
once again using the uniform bound in~\eqref{eq:cond-unif-psi-0}. For any $\theta \in (0, 1)$, taking a convex combination of~\eqref{eq:T-c-lower-bound-1} and~\eqref{eq:T-c-lower-bound-2} gives us
\begin{equation}
\label{eq:T-c-lower-bound-3}
\begin{split}
\boB \big( w, w \big) \geq & \bigg( \big(1 - \theta \big) \Big( \frac{\pi^2 \, (k + 1)^2}{\ell^2} - \frac{\pi^2 \, k^2}{\ell_{c, k}^2} - \gamma \big( 5 + 2 \sqrt{2} c + 2 \gamma \big) \Big) - \theta \Big( \frac{5}{2} + \gamma \Big) \bigg) \, \big\|w \big\|_{L^2(\boD_\ell)}^2 \\
& + 2 \theta \, \omega_c^2 \big\| \nabla w \big\|_{L^2(\boD_\ell)}^2.
\end{split}
\end{equation}
Therefore, for $\ell_{c, k } - \ell$ and $\gamma$ small enough, we can find $\theta \in (0, 1)$ so that
$$
\boB \big( w, w \big) \geq\min \Big\{ \frac{\pi^2 \, (2 k + 1)}{2 \ell_{c, k}^2}, 2 \theta \, \omega_c^2 \Big\} \, \big\|w \big\|_{H^1(\boD_\ell)}^2.
$$
This bound means that we can apply Lemma~\ref{lem:lax-milgram} to any function $g\in L_{> k}^2(\boD_\ell)$, and obtain a unique solution $w$ to the equation $\boT(w) = g$, satisfying the bound in~\eqref{eq:cont-U-H-2}. If in addition the function $g$ is in $L_\sigma^\infty(\boD_\ell)$, Lemma~\ref{lem:lax-milgram} also implies the corresponding bound in $L_\tau^\infty(\boD_\ell)$ for the function $w$.

\subsection{Analysis of the operator $\boT_k$}
\label{subsec:j-equals-k}

For $j = k$, we instead define
$$
L_k^2(\boD_\ell) = \big\{ w \in L^2(\boD_\ell) : w_j = 0, \forall j \neq k \big\},
$$
and similarly $H_k^s(\boD_\ell) := H^s(\boD_\ell) \cap L_k^2(\boD_\ell)$ for $s \geq 1$. We then consider the bilinear forms $\boB$ and $\boB_c$ in~\eqref{def:T-c-bilinear-form} and~\eqref{def:L-c-bilinear-form} on the subspace $H_k^1(\boD_\ell) \cap \{ \chi_k \}^\perp$, which contains the functions in $H^1(\boD_\ell)$ of the form $w_k(x) \cos(\pi k y / \ell)$, with $w_k$ orthogonal to the eigenfunction $\chi_c$ in $L^2(\R)$. On this subspace, both $\boB$ and $\boB_c$ are self-adjoint continuous bilinear forms with the norm of $\boB$ once again controlled by $c$ and $\gamma$.

Due to Lemma~\ref{lem:neg-value}, the bilinear form $\boB_c$ is non-negative on this subspace. Using this property, as well as estimating the quadratic form $\boB(w, w)$ as in~\eqref{eq:T-c-lower-bound-0}--\eqref{eq:T-c-lower-bound-3}, we have
$$
\boB \big( w, w \big) \geq \Big( \big( 1 - \theta\big) \Big( \frac{\pi^2 \, k^2}{\ell^2} - \gamma\big( 5 + 2 \sqrt{2} c + 2 \gamma \big) \Big) - \theta \Big( \frac{5}{2} + \gamma \Big) \Big) \big\| w \big\|_{L^2(\boD_\ell)}^2 + 2 \theta \, \omega_c^2 \, \big\| \nabla w \big\|_{L^2(\boD_\ell)}^2,
$$
for any number $\theta \in (0, 1)$. We can rearrange this to
\begin{align*}
\boB \big( w, w \big) \geq & 2 \theta \, \omega_c^2 \, \big\| \nabla w \big\|_{L^2(\boD_\ell)}^2 + \Big( \big( 1 - \theta \big) \frac{\pi^2 \, k^2}{\ell_{c, k}^2} - \frac{5 \theta}{2} \Big) \, \big\| w \big\|_{L^2(\boD_\ell)}^2 \\
& - \Big( \big( 1 - \theta \big) \, \Big( \frac{\pi^2 \, k^2}{\ell_{c, k}^2} - \frac{\pi^2 \, k^2}{\ell^2} \Big) + \gamma \, \big( 5 + 2 \sqrt{2} c + 2 \gamma \big) + \theta \gamma \Big) \big\| w \big\|_{L^2(\boD_\ell)}^2.
\end{align*}
To obtain a sufficient lower bound, we impose
$$
\big( 1 - \theta \big) \, \frac{\pi^2 \, k^2}{\ell_{c, k}^2} - \frac{5 \theta}{2} = \big( 1 - \theta \big) \, \lambda_c -\frac{5 \theta}{2} > \frac{\lambda_c}{2}.
$$
So we can choose
$$
\theta = \frac{\lambda_c}{4 \lambda_c + 10},
$$
and we obtain, for $\ell_{c, k} - \ell$ and $\gamma$ small enough,
\begin{equation}
\label{ineq:j-equals-k-coercive}
\boB \big( w, w \big) \geq \Lambda_{c, k} \, \big\| w \big\|_{H^1(\boD_\ell)}^2,
\end{equation}
where we have defined for convenience,
\begin{equation}
\label{def:Lambda-c-k}
\Lambda_{c, k} := \min \Big\{ \frac{\pi^2 \, k^2}{4 \ell_{c, k}^2}, \frac{\lambda_c \, \omega_c^2}{2 \lambda_c + 5}\Big\}.
\end{equation}
Thus we can apply the Lax-Milgram theorem, and see that, given any function $g \in L_k^2(\boD_\ell)$, there exists a unique function $w \in H_k^1(\boD_\ell) \cap \{ \chi_k \}^\perp$ solving
\begin{equation}
\label{eq:j-equals-k-lax-milgram}
\boB \big( w, z \big) = \int_{\boD_\ell} \text{Re} \big( g \, \bar{z} \big),
\end{equation}
for any function $z \in H_k^1(\boD_\ell) \cap \{ \chi_k \}^\perp$. Note that if $z$ is in $H_k^1(\boD_\ell)$, then the projection $\pi_k(z)$ belongs to $H_k^1(\boD_\ell) \cap \{ \chi_k \}^\perp$, where $\pi_k$ refers, as above, to the orthogonal projection on the orthogonal complement of the function $\chi_k$. Substituting the function $\pi_k(z)$ into~\eqref{eq:j-equals-k-lax-milgram}, we see that an equivalent statement is the existence of a unique solution $w \in H_k^1(\boD_\ell) \cap\{ \chi_k \}^\perp $ to
\begin{equation}
\label{eq:j-equals-k-weak-solution}
- i c \partial_x w - \Delta w - \big(1 - |\psi_0|^2 \big) w + 2 \psi_0 \, \text{Re}\big(w \, \bar{\psi}_0 \big) -\frac{\chi_k}{\big\| \chi_k \big\|_{L^2(\boD_\ell)}^2} \bigg( \boB \big( w, \chi_k \big) - \int_{\boD_\ell} \text{Re} \big( g \, \bar{\chi}_k\big) \bigg) = g.
\end{equation}
By the definition of the bilinear form $\boB$ in~\eqref{def:T-c-bilinear-form}, we can see that this equation is equivalent to
$$
\pi_k \big( \boT(w) - g \big)=0. 
$$
From the construction of the solution, and subsequent standard elliptic theory applied to~\eqref{eq:j-equals-k-weak-solution}, we obtain that the solution $w$ is in $H^2(\boD_\ell)$ and satisfies
\begin{equation}
\label{ineq:j-equals-k-elliptic-regularity}
\big\| w \big\|_{H^2(\boD_\ell)} \leq C \big\| g \big\|_{L^2(\boD_\ell)},
\end{equation}
for a positive number $C$ depending only on $c$, $k$ and $\gamma$.

To obtain weighted uniform estimates on the solution $w$, we first impose the extra assumption that the function $g$ is in $L_\sigma^\infty(\boD_\ell)$ for $\sigma \in (0, \sigma_0)$, where $\sigma_0$ is a positive number to be chosen later. We then consider an even, bounded, Lipschitz function $f : \R \to \R$, and define the functions
$$
\tilde{w}(x,y) := e^{f(x)} \, w(x, y), \quad \text{ and } \quad \xi(x,y) := e^{2 f(x)} \, w(x, y),$$
as well as the coefficients
$$
\lambda_k := \frac{\langle \tilde{w}, \chi_k \rangle_{L^2(\boD_\ell)}}{\| \chi_k \|_{L^2(\boD_\ell)}^2}, \quad \text{ and } \quad \mu_k := \frac{\langle \xi, \chi_k \rangle_{L^2(\boD_\ell)}}{\| \chi_k \|_{L^2(\boD_\ell)}^2},
$$
so that $\pi_k(\tilde{w}) = \tilde{w} - \lambda_k \, \chi_k$ and $\pi_k(\xi) = \xi - \mu_k \, \chi_k$. Note that both the functions $\tilde{w}$ and $\xi$ are in $H_k^1(\boD_\ell)$ if $w$ is. From the definitions of $\lambda_k$ and $\mu_k$, we also have the bounds
$$
\big| \lambda_k \big|\leq \frac{\| w \big\|_{L^2(\boD_\ell)} \, \| e^f \, \chi_k \|_{L^2(\boD_\ell)}}{\|\chi_k \big\|_{L^2(\boD_\ell)}^2}, \quad \text{ and } \quad \big| \mu_k \big| \leq \frac{\| w \|_{L^2(\boD_\ell)} \, \| e^{2 f}\, \chi_k \|_{L^2(\boD_\ell)}}{\|\chi_k \big\|_{L^2(\boD_\ell)}^2}.
$$
Letting $z = \pi_k(\xi)$ in~\eqref{eq:j-equals-k-lax-milgram}, we next obtain
\begin{equation}
\label{eq:j-equals-k-decay-estimate-1}
\boB \big( w, \xi \big) = \mu_k \boB \big( w, \chi_k \big) + \int_{\boD_\ell} \text{Re} \big( g \, \bar{\xi} \big) -\mu_k \int_{\boD_\ell} \text{Re} \big( g \, \bar{\chi}_k \big).
\end{equation}
On the other hand, we can verify directly that
\begin{equation}
\label{eq:j-equals-k-decay-estimate-2}
\boB \big( w, \xi \big) = \boB \big( \tilde{w}, \tilde{w} \big) - \int_{\boD_\ell} \big( f' \big)^2 \, \big| \tilde{w} \big|^2,
\end{equation}
using the fact that the function $f$ is even, its derivative $f'$ is odd, and $w$ satisfies the symmetry assumptions in~\eqref{eq:sym-funct} to see that
$$
\int_{\boD_\ell} f' \, \text{Re} \big( \bar{\tilde{w}} \, \partial_x \tilde{w} - \tilde{w} \, \partial_x \bar{\tilde{w}} \big) = 0.
$$
Combining~\eqref{eq:j-equals-k-decay-estimate-1} and~\eqref{eq:j-equals-k-decay-estimate-2} gives
\begin{equation}
\label{eq:j-equals-k-decay-estimate-3}
\boB \big( \tilde{w}, \tilde{w} \big) = \mu_k \boB \big( w, \chi_k \big) + \int_{\boD_\ell}\big( f' \big)^2 \, \big| \tilde{w} \big|^2 + \int_{\boD_\ell} \text{Re} \big( g \, \bar{\xi} \big) - \mu_k \int_{\boD_\ell} \text{Re} \big( g \, \bar{\chi_k} \big).
\end{equation}

At this stage, we apply~\eqref{ineq:j-equals-k-coercive} to the projection $\pi_k(\tilde{w})$ in order to obtain
\begin{equation}
\label{eq:j-equals-k-decay-estimate-4}
\Lambda_{c, k} \big\| \pi_k(\tilde{w}) \big\|_{H^1(\boD_\ell)}^2 \leq \boB \big( \pi_k(\tilde{w}), \pi_k(\tilde{w}) \big) = \boB \big( \tilde{w}, \tilde{w} \big) - 2 \lambda_k \, \boB \big( \tilde{w}, \chi_k \big) +\lambda_k^2 \, \boB \big( \chi_k, \chi_k \big),
\end{equation}
with $\Lambda_{c, k}$ defined in~\eqref{def:Lambda-c-k}. Expanding the projection $\pi_k(\tilde{w}) = \tilde{w} - \lambda_k \, \chi_k$, rearranging, and using~\eqref{eq:j-equals-k-decay-estimate-3} and \eqref{eq:j-equals-k-decay-estimate-4}, we are led to
\begin{align*}
\Lambda_{c, k} \, \big\| \tilde{w} \big\|_{H^1(\boD_\ell)}^2 = & \Lambda_{c, k} \Big( \big\| \pi_k(\tilde{w}) \big\|_{H^1(\boD_\ell)}^2 + 2 \lambda_k \, \big\langle \tilde{w}, \chi_k \big\rangle_{H^1(\boD_\ell)} - \lambda_k^2 \, \big\|\chi_k \big\|_{H^1(\boD_\ell)} ^2 \Big) \\
\leq & \mu_k \, \boB \big(w, \chi_k \big) + \int_{\boD_\ell} \big( f' \big)^2 \, \big| \tilde{w} \big|^2 + \int_{\boD_\ell} \text{Re} \big( g \, \bar{\xi} \big) - \mu_k \int_{\boD_\ell} \text{Re} \big( g \, \bar{\chi}_k \big) \\
& - 2 \lambda_k \, \boB \big( \tilde{w}, \chi_k \big) + \lambda_k^2 \, \boB \big( \chi_k, \chi_k \big) + 2 \Lambda_{c, k} \, \lambda_k \, \big\langle \tilde{w}, \chi_k \big\rangle_{H^1(\boD_\ell)} - \Lambda_{c, k} \, \lambda_k^2 \, \big\| \chi_k \big\|_{H^1(\boD_\ell)}^2.
\end{align*}
Using~\eqref{ineq:L-c-bilinear-form-estimate} and~\eqref{ineq:j-equals-k-elliptic-regularity}, we therefore obtain
$$
\Big( \frac{\Lambda_{c, k}}{2} - \big\| f' \big\|_{L^\infty(\R)}^2 \Big) \, \big\| \tilde{w} \big\|_{H^1(\boD_\ell)}^2 \leq C \Big( \big\| e^f \, g \big\|_{L^2(\boD_\ell)}^2 + \big\| g \big\|_{L^2(\boD_\ell)}^2 \, \Big( \big\| e^f \, \chi_k \big\|_{L^2(\boD_\ell)}^2 + \big\| e^{2 f} \, \chi_k \big\|_{L^2(\boD_\ell)} \Big) \Big),
$$
for a further positive number $C$, depending only on $c$, $k$ and $\gamma$.

We now assume that $\sigma_0 \in (0, \omega_c/2)$, and we impose that
$$
f(x) = f_n(x) := \min \big\{ \tau \, |x|, n \big\}, \quad \forall x \in \R,
$$
for some integer $n \geq 1$ and some positive number $\tau \in( 0, \sigma)$. In particular, we have
$$
|e^{f(x)}|\leq e^{\tau \, |x|}, \quad \forall x \in \R.
$$
In view of~\eqref{def:chi-c}, we then observe that
$$
\big\| e^f \, \chi_k \big\|_{L^2(\boD_\ell)}^2 + \big\| e^{2 f} \, \chi_k \big\|_{L^2(\boD_\ell)} \leq C,
$$
for another number $C$, depending only on $c$, $k$ and $\tau$. Hence we have
\begin{align*}
\Big( \frac{\Lambda_{c, k}}{2} - \tau^2 \Big) \, \big\| \tilde{w} \big\|_{H^1(\boD_\ell)}^2 \leq & C \Big( \big\| e^f \, g \big\|_{L^2(\boD_\ell)}^2 + \big\| g \big\|_{L^2(\boD_\ell)}^2 \Big)\\
\leq & C \Big( \big\| e^{(\tau - \sigma) \, |\cdot|} \, e^{\sigma \, |\cdot|} \, g \big\|_{L^2(\boD_\ell)}^2 + \big\|e^{- \sigma\, |\cdot|} \, e^{\sigma \, |\cdot|} \, g \big\|_{L^2(\boD_\ell)}^2 \Big) \\
\leq & \frac{C \, \ell}{\sigma - \tau} \, \big\| g \big\|_{L_\sigma^\infty(\boD_\ell)}^2. 
\end{align*}
Decreasing $\sigma_0$ if necessary so that $\sigma_0^2 < \Lambda_{c, k}/4$, we are led to
$$
\big\| \tilde{w} \big\|_{H^1(\boD_\ell)}^2 \leq C \, \big\| g \big\|_{L_\sigma^\infty(\boD_\ell)}^2,
$$
where the positive number $C$ only depends, here as in the sequel, on $c$, $k$, $\gamma$, and $\sigma - \tau$. Thus we can let $n \to \infty$ on the left-hand side and obtain
\begin{equation}
\label{eq:j-equals-k-decay-estimate-5}
\big\| e^{\tau \, |\cdot|} \, w \big\|_{L^2(\boD_\ell)}^2 + \big\| \nabla(e^{\tau \, |\cdot|} \, w) \big\|_{L^2(\boD_\ell)}^2 \leq C \, \big\| g \big\|_{L_\sigma^\infty(\boD_\ell)}^2.
\end{equation}
Finally, since the function $w$ is in $L^2(\boD_\ell)$, we can write it as $w(x, y) = w_k(x) \, \cos{(k \pi y/\ell)}$, and explicitly calculate the left-hand side of~\eqref{eq:j-equals-k-decay-estimate-5} in terms of norms of $w_k$. This gives
\begin{equation}
\label{eq:j-equals-k-decay-estimate-6}
\begin{split}
\big\| e^{\tau \, |\cdot|} \, w \big\|_{L^2(\boD_\ell)}^2 + \big\| \nabla (e^{\tau \, |\cdot|} \, w) \big\|_{L^2(\boD_\ell)}^2 = & \Big( \frac{\ell}{2} + \frac{\pi^2 \, k^2}{2 \ell} \Big) \, \big\| e^{\tau \, |\cdot|} \, w_k \big\|_{L^2(\R)}^2 + \frac{\ell}{2} \big\| \partial_x (e^{\tau \, |\cdot|} \, w_k) \big\|_{L^2(\R)}^2 \\
\geq & \frac{C \, \ell}{2} \big\| w \big\|_{L_\tau^\infty({\boD_\ell})}^2,
\end{split}
\end{equation}
where the last inequality follows from the one-dimensional Sobolev embedding theorem. The desired bound then follows from combining~\eqref{eq:j-equals-k-decay-estimate-5} and~\eqref{eq:j-equals-k-decay-estimate-6}.

\subsection{Analysis of the operators $\boT_j$ for $j < k$}
\label{subsec:j-less-than-k}

For the case $j < k$, the candidate bilinear form $\boB$ cannot be used to construct a solution directly due to the negative eigenvalues of the operator $\boT_j$. Instead, for each integer $1\leq j < k$, and for any function $g_j \in L^2(\R)$, we wish to solve the equation $\boT_j(w_j) = g_j$. 

To do so, we decompose the functions $g_j$ and $w_j$ as
$$
g_j = \beta \, \chi_c + \pi_0(g_j), \quad \text{ and } \quad w_j = \mu \chi_c + z,
$$
with $(\beta, \mu) \in \R^2$, and the orthogonal projections on the orthogonal complement $\{ \chi_c \}^\perp$ being given by
$$
\pi_0(g_j) = g_j - \frac{\langle g_j, \chi_c \rangle_{L^2(\R)}}{\|\chi_c \|_{L^2(\R)}^2} \, \chi_c, \quad \text{ and } \quad z = \pi_0(w_j) = w_j - \frac{\langle w_j, \chi_c \rangle_{L^2(\R)}}{\| \chi_c \|_{L^2(\R)}^2} \, \chi_c.
$$
We next recall from~\eqref{eq:mode-k-ode} and~\eqref{eq:T-c-operator} that
$$
\boT_j = \Big( \boL_c + \frac{\pi^2 \, j^2}{\ell^2} \boI \Big) + \big( \boT_c - \boL_c \big).
$$
Accordingly, we also decompose
$$
\boT_c(\chi_c) - \boL_c(\chi_c) = \alpha \, \chi_c + \pi_0 \big( \boT_c(\chi_c) - \boL_c(\chi_c) \big),
$$
with $\alpha \in\R$. Plugging these decompositions into~\eqref{eq:mode-k-ode}, and recalling that $\boL_c(\chi_c) = - \lambda_c \chi_c$ gives us
$$
\boL_c(z) + \frac{\pi^2 j^2}{\ell^2} \, z + \mu \, \pi_0 \big( \boT_c(\chi_c) - \boL_c(\chi_c) \big) + \mu \Big( \frac{\pi^2 j^2}{\ell^2} + \alpha - \lambda_c \Big) \, \chi_c + \boT_c(z) - \boL_c(z) = \beta \, \chi_c + \pi_0(g_j).
$$
Projecting this equation both tangentially and orthogonally with respect to the function $\chi_c$ leads to the system
\begin{equation}
\label{eq:mode-k-system}
\begin{cases} \mu \, \Big( \frac{\pi^2 \, j^2}{\ell^2} - \lambda_c + \alpha \Big) = \beta - \frac{\langle \boT_c(z) - \boL_c(z), \chi_c \rangle_{L^2(\R)}}{\| \chi_c \|_{L^2(\R)}^2}, \\ \pi_0 \Big( \boT_c(z) + \frac{\pi^2 \, j^2}{\ell^2} z + \mu \, \big( \boT_c(\chi_c) - \boL_c(\chi_c) \big)-g_j \Big) = 0. \end{cases}
\end{equation}
At this stage, we directly infer from the definition of the number $\alpha$, and~\eqref{eq:T-c-L-c-difference-L-2-bound} that
$$
\big| \alpha \big| \leq \frac{|\langle \boT_c(\chi_c) - \boL_c(\chi_c), \chi_c \rangle_{L^2(\R)}|}{\| \chi_c \|_{L^2(\R)}^2} \leq \gamma \big( 5 + 2 \sqrt{2} c + 2 \gamma \big).
$$
Since $j < k$ and $\lambda_c = \pi^2 k^2/\ell_{c, k}^2$, we also note that, for $\ell - \ell_{c, k}$ and $\gamma$ small enough,
\begin{equation}
\label{eq:j-less-than-k-mu-lower-bound}
\begin{split}
- \frac{\pi^2 \, j^2}{\ell^2} + \lambda_c - \alpha \geq & - \frac{\pi^2 \, ( k - 1)^2}{\ell_{c, k}^2} + \frac{\pi^2 \, k^2}{\ell_{c, k}^2} + \Big( \frac{\pi^2 \, j^2}{\ell_{c, k}^2} - \frac{\pi^2 \, j^2}{\ell^2} \Big) - \gamma \big( 5 + 2 \sqrt{2} c + 2 \gamma \big) \\
\geq & \frac{\pi^2 \, k}{2\ell_{c, k}^2} = \frac{\lambda_c}{2k}.
\end{split}
\end{equation}
Thus, the unique solution $\mu$ to the first equation in~\eqref{eq:mode-k-system} is given by
\begin{align}
\label{eq:tang-mu-solution}
\mu = \frac{1}{\frac{\pi^2 \, j^2}{\ell^2} - \lambda_c + \alpha} \Big( \beta - \frac{\langle \boT_c(z) - \boL_c(z), \chi_c \rangle_{L^2(\R)}}{\| \chi_c \|_{L^2(\R)}^2} \Big).
\end{align}
As a consequence, the second equation in~\eqref{eq:mode-k-system} becomes
\begin{equation}
\label{eq:mode-k-system-orth-new}
\begin{split}
\pi_0 \Big( \boT_c(z) + \frac{\pi^2 \, j^2}{\ell^2} \, z - \frac{\langle \boT_c(z) - \boL_c(z), \chi_c \rangle_{L^2(\R)}}{\| \chi_c \|_{L^2(\R)}^2 \, \big( \frac{\pi^2 \, j^2}{\ell^2} - \lambda_c + \alpha \big)} & \, \big( \boT_c(\chi_c) - \boL_c(\chi_c)) \big) \\
= \pi_0 \Big( g_j & - \frac{\beta}{\frac{\pi^2 \, j^2}{\ell^2} - \lambda_c + \alpha} \big( \boT_c(\chi_c) - \boL_c(\chi_c) \big) \Big).
\end{split}
\end{equation}
To construct a solution $z$ to this equation, we first introduce the bilinear form $\tilde{\boB}$ given by
\begin{align*}
\tilde{\boB} \big( z_1, z_2 \big) := & \int_\R \Big( \text{Re} \big( z_1' \, \bar{z}_2' \big) - \text{Re} \big( i c z_1' \, \bar{z}_2 \big) + \Big( \frac{\pi^2 \, j^2}{\ell^2} - 1 + |\psi_0|^2 \Big) \, \text{Re} \big( z_1 \, \bar{z}_2 \big) + \text{Re} \big( M_0 \, z_1 \, \bar{z}_2 \big) \Big) \\
& - \frac{\langle \boT_c(\chi_c) - \boL_c(\chi_c), z_1 \rangle_{L^2(\R)} \, \langle \boT_c(\chi_c) - \boL_c(\chi_c), z_2 \rangle_{L^2(\R)}}{\| \chi_c \|_{L^2(\R)}^2 \big( \frac{\pi^2 \, j^2}{\ell^2} - \lambda_c + \alpha \big)},
\end{align*}
for any function $(z_1, z_2) \in (H^1(\R) \cap \{ \chi_c \}^\perp)^2$. Recall that the matrix $M_0$ in this expression was defined in~\eqref{def:M-matrix}. We note that the bilinear form $\tilde{B}$ is well-defined and continuous on $H^1(\R) \cap \{ \chi_c \}^\perp$. Using~\eqref{eq:T-c-L-c-difference-L-2-bound} and~\eqref{eq:j-less-than-k-mu-lower-bound}, we obtain
\begin{equation}
\label{eq:j-less-than-k-estimate-1}
\bigg| \frac{\langle \boT_c(\chi_c) - \boL_c(\chi_c), z \rangle_{L^2(\R)} \, \langle \boT_c(\chi_c) - \boL_c(\chi_c), z \rangle_{L^2(\R)}}{\| \chi_c \|_{L^2(\R)}^2 \big( \frac{\pi^2 \, j^2}{\ell^2} - \lambda_c + \alpha \big)} \bigg|\leq \frac{2 k \, \gamma^2 (5 + 2 \sqrt{2} c + 2 \gamma \big)^2}{\lambda_c} \, \big\| z \big\|_{L^2(\R)}^2.
\end{equation}
Moreover, the self-adjoint bilinear form
$$
\tilde{\boB}_c \big( z_1, z_2\big) := \int_\R \Big( \text{Re} \big( z_1' \, \bar{z}_2' \big) - \text{Re} \big( i c z_1' \, \bar{z}_2 \big) - \big( 1 - |S_c|^2 \big) \, \text{Re} \big( z_1 \, \bar{z}_2 \big) + \text{Re} \big( M_c \, z_1 \, \bar{z}_2 \big) \Big),
$$
corresponding to the operator $\boL_c$ is non-negative on $H^1(\R) \cap \{ \chi_c \}^\perp$. Therefore, upon comparing it to the bilinear form $\tilde{\boB}$, and using~\eqref{eq:j-less-than-k-estimate-1}, we are led to
$$
\tilde{\boB} \big( z, z \big) \geq \Big( \frac{\pi^2 \, j^2}{\ell_{c, k}^2} - \tilde{C} \Big) \, \big\| z \big\|_{L^2(\R)}^2 \geq \frac{\pi^2}{2\ell_{c, k}^2} \, \big\| z \big\|_{L^2(\R)}^2,
$$
for $\ell - \ell_{c, k}$ and $\gamma$ small enough, due to the fact that the number $\tilde{C}$ is defined as
$$
\tilde{C} := \frac{2 k \, \gamma^2 \, (5 + 2 \sqrt{2} c + 2 \gamma)^2}{\lambda_c} + \gamma \, \big( 5 + 2 \sqrt{2} c + 2 \gamma \big) + \Big( \frac{\pi^2 \, j^2}{\ell_{c, k}^2} - \frac{\pi^2 \, j^2}{\ell^2} \Big).
$$
We can also directly calculate from the definition of the bilinear form $\tilde{\boB}$ that, for $\ell - \ell_{c, k}$ and $\gamma$ small enough,
\begin{align*}
\tilde{\boB} \big( z, z \big) \geq & 2 \omega_c^2 \, \big\| z' \big\|_{L^2(\R)}^2 + \Big( \frac{\pi^2}{\ell^2} - \frac{5}{2} - \gamma - \frac{2 k \, \gamma^2 \, (5 + 2 \sqrt{2} c + 2 \gamma)^2}{\lambda_c} \Big) \, \big\| z \big\|_{L^2(\R)}^2 \\
\geq & 2\omega_c^2 \, \big\| z' \big\|_{L^2(\R)}^2 - \frac{5}{4} \big\| z \big\|_{L^2(\R)}^2.
\end{align*}
Similarly to the case $j = k$, taking a convex combination of the two lower bounds for the quadratic form $\tilde{\boB}(z, z)$ with $\theta = \pi^2/(4 \pi^2 + 10 \ell_{c, k}^2)$ gives, for $\ell - \ell_{c, k}$ and $\gamma$ small enough,
$$
\tilde{\boB} \big( z, z \big) \geq \tilde{\Lambda}_{c, k} \, \big\| z \big\|_{H^1(\R)}^2,
$$
where we have defined for convenience
$$
\tilde{\Lambda}_{c, k} := \min \Big\{ \frac{\pi^2 \omega_c^2}{2 \pi^2 + 5\ell_{c, k}^2}, \frac{\pi^2}{4 \ell_{c, k}^2}\Big\}.
$$
This bound means that we can apply the Lax-Milgram theorem to find a unique solution $z_j \in H^1(\R) \cap \{ \chi_c \}^\perp$ to~\eqref{eq:mode-k-system-orth-new}. From inequalities~\eqref{eq:T-c-L-c-difference-L-2-bound} and~\eqref{eq:j-less-than-k-mu-lower-bound}, and the right-hand side of~\eqref{eq:mode-k-system-orth-new}, we also have the estimate
$$
\big\| z \big\|_{H^1(\R)} \leq \frac{1}{\tilde{\Lambda}_{c, k}} \, \Big( \big\| g_j \big\|_{L^2(\R)} + \frac{2 k \, \gamma (5 + 2 \sqrt{2} c + 2 \gamma)}{\lambda_c} \, \big| \beta \big| \, \big\| \chi_c \big\|_{L^2(\R)} \Big),
$$
and we deduce from~\eqref{eq:tang-mu-solution}, and the definition of the number $\beta$, that
$$
\big| \mu \big| \leq \frac{2k}{\lambda_c} \, \Big( |\beta| + \frac{\gamma (5 + 2 \sqrt{2} c + 2 \gamma)}{\|\chi_c\|_{L^2(\R)}} \, \big\| z \big\|_{L^2(\R)} \Big), \quad \text{ and } \quad \big| \beta \big| \leq \frac{\| g_j \|_{L^2(\R)}}{\| \chi_c \|_{L^2(\R)}}.
$$
Using the above estimates for the $H^1$-norm of $z$, the size of the number $\beta$, and standard elliptic regularity, we conclude that 
$$
\big\| z \big\|_{H^2(\R)} \leq C \, \big\| g_j \big\|_{L^2(\R)}, \quad \text{ and } \quad \big| \mu \big| \leq C \, \big\| g_j \big\|_{L^2(\R)},
$$
for a positive number $C$, depending only on $c$, $k$ and $\gamma$. Thus, the unique solution $w_j = z + i \mu \, \chi_c$ to the equation $\boT_j(w_j) = g_j$ satisfies the estimate
\begin{equation}
\label{eq:H-2-3}
\big\| w_j \big\|_{H^2(\R)} \leq C \, \big\| g_j \big\|_{L^2(\R)}.
\end{equation}
The weighted uniform estimates are similar to the case $j = k$. More precisely, take $\sigma_0 \in (0, \min \{ \omega_c/2, \tilde{\Lambda}_{c, k}^{1/2}/2 \})$. If we further assume that the function $g_j$ is in $L_\sigma^\infty(\R)$ for a positive number $\sigma \in (0, \sigma_0)$, then, given any number $\tau \in (0, \sigma)$, we can find a positive number $C$, depending only on $c$, $k$, $\gamma$ and $\sigma - \tau$, such that
\begin{equation}
\label{eq:weighted-3}
\big\| w_j \big\|_{L_\tau^\infty(\R)} \leq C \, \big\| g_j \big\|_{L_\sigma^\infty(\R)}.
\end{equation}

\subsection{Proof of Proposition~\ref{prop:inv-boT}}
\label{sub:proof-prop-inv-boT}

Recall that solving the equation $\boT(w) = g$ reduces to solve all the equations $\boT_j(w) = g_j$ for $j \geq 1$. This is which we have just done in the previous analysis of the cases $j > k$, $j = k$ and $j < k$. Gathering these analysis and taking into account the necessity to solve these equations in the orthogonal complement $\{ \chi_k \}^\perp$, we conclude that, given a function $g$ is in $L^2(\boD_\ell)$, the equation $\pi_k(\boT(w) - g) = 0$ has a unique solution $w \in H_0^2(\boD_\ell) \cap \{ \chi_k \}^\perp$ when $\ell - \ell_{c, k}$ and $\gamma$ are small enough. By definition of the operator $\boT$, this solution satisfies the symmetry properties in~\eqref{eq:sym-funct} when the function $g$ satisfies these properties. The $H^2$-estimate of the function $w$ in~\eqref{eq:cont-H-2-w} then results from~\eqref{eq:cont-U-H-2},~\eqref{ineq:j-equals-k-elliptic-regularity} and~\eqref{eq:H-2-3}.

Concerning the uniform weighted estimate in~\eqref{eq:cont-w-weighted}, it first follows from~\eqref{eq:cont-weighted-U-F},~\eqref{eq:j-equals-k-decay-estimate-5},~\eqref{eq:j-equals-k-decay-estimate-6} and~\eqref{eq:weighted-3} that
$$
\big\| w \big\|_{L_\frac{\tau + \sigma}{2}^\infty(\boD_\ell)} \leq C \, \big\| g \big\|_{L_\sigma^\infty(\boD_\ell)},
$$
for some positive number $C$, depending only on $c$, $k$, $\sigma$ and $\tau$. In view of~\eqref{def:pi-k} and~\eqref{def:w}, we can check that
\begin{equation}
\label{eq:boT-projected}
\begin{split}
\boT(w) = g + \Big( & c \, \big\langle i w, \partial_x \chi_k \big\rangle_{L^2(\boD_\ell)} - \big\langle w, \Delta \chi_k \big\rangle_{L^2(\boD_\ell)} \\
& - \big\langle w (1 - |\psi_0|^2) - 2 \text{Re}(w \, \bar{\psi}_0) \, \psi_0 + g, \chi_k \big\rangle_{L^2(\boD_\ell)} \Big) \frac{\chi_k}{\| \chi_k \|_{L^2(\boD_\ell)}^2},
\end{split}
\end{equation}
after some integrations by parts. Setting
\begin{equation}
\label{def:tilde-w}
\tilde{w}(x, y) := e^\frac{i c \, x}{2} \, w(x, y),
\end{equation}
we note that
\begin{equation}
\label{eq:estim-w-tilde-w}
\big\| \tilde{w} \big\|_{L_\frac{\tau + \sigma}{2}^\infty(\boD_\ell)} = \big\| w \big\|_{L_\frac{\tau + \sigma}{2}^\infty(\boD_\ell)} \leq C \, \big\| g \big\|_{L_\sigma^\infty(\boD_\ell)},.
\end{equation}
Moreover, we compute
\begin{align*}
e^\frac{i c \, x}{2} \, \boT(w)(x, y) = & - \Delta \tilde{w}(x, y) - \frac{c^2}{4} \, \tilde{w}(x, y) - \tilde{w}(x, y) \, \big( 1 - |\psi_0(x)|^2 \big) \\
& - 2 \text{Re} \big( \tilde{w}(x, y) \, e^{- \frac{i c \, x}{2}} \, \bar{\psi}_0(x) \big) \, \psi_0(x) \, e^\frac{i c \, x}{2}.
\end{align*}
Since $\sigma_0 < \omega_c/2$, and since the function $\chi_c$ is in $L_{\omega_c}^\infty(\boD_\ell)$ by~\eqref{def:chi-c}, we deduce from~\eqref{eq:boT-projected} and~\eqref{eq:estim-w-tilde-w} that
\begin{equation}
\label{eq:estim-lap-tilde-w}
\big\| \Delta \tilde{w} \big\|_{L_\frac{\tau + \sigma}{2}^\infty(\boD_\ell)} \leq C \, \Big( \big\| \tilde{w} \big\|_{L_\sigma^\infty(\boD_\ell)} + \big\| g \big\|_{L_\sigma^\infty(\boD_\ell)} \Big) \leq C \, \big\| g \big\|_{L_\sigma^\infty(\boD_\ell)}.
\end{equation}
Letting $\langle x \rangle := (1 + x^2)^{1/2}$ for any $x \in \R$, we infer from~\eqref{eq:estim-w-tilde-w} and~\eqref{eq:estim-lap-tilde-w} that
\begin{align*}
\int_{\boD_\ell} \Big| \nabla (e^{\tau \, \langle x \rangle} \, \tilde{w}(x, y) \big) \Big|^2 \, dx \, dy = & \int_{\boD_\ell} \Big( - \text{Re} \big( \Delta \tilde{w}(x, y) \, \overline{\tilde{w}(x, y)} \big) + \frac{\tau^2 \, x^2}{1 + x^2} \, \big| \tilde{w}(x, y) \big|^2 \Big) \, e^{2 \tau \, \langle x \rangle} \\
\leq & C \, \big\| g \big\|_{L_\sigma^\infty(\boD_\ell)}^2.
\end{align*}
Combining with~\eqref{eq:estim-lap-tilde-w} gives 
$$
\Big\| \Delta \big( \tilde{w} \, e^{\tau \, \langle \cdot \rangle} \big) \Big\|_{L^2(\boD_\ell)} \leq C \, \big\| g \big\|_{L_\sigma^\infty(\boD_\ell)}.
$$
By standard elliptic estimates and then by the Sobolev embedding theorem, we are led to
$$
\big\| \tilde{w} \, e^{\tau \, \langle \cdot \rangle} \big\|_{W^{1, q}(\boD_\ell)} \leq C \, \big\| g \big\|_{L_\sigma^\infty(\boD_\ell)},
$$
for any real number $q \geq 2$. As a result of~\eqref{eq:estim-lap-tilde-w}, we obtain
$$
\Big\| \Delta \big( \tilde{w} \, e^{\tau \, \langle \cdot \rangle} \big) \Big\|_{L^q(\boD_\ell)} \leq C \, \big\| g \big\|_{L_\sigma^\infty(\boD_\ell)},
$$
so that, by standard elliptic estimates again, the function $\tilde{w} \, e^{\tau \, \langle \cdot \rangle}$ is in $W^{2, q}(\boD_\ell)$. Hence it follows from the Sobolev embedding theorem that this function is of class $\boC^1$ on $\boD_\ell$, with
$$
\big\| \tilde{w} \, e^{\tau \, \langle \cdot \rangle} \big\|_{W^{1, \infty}(\boD_\ell)} \leq C \, \big\| g \big\|_{L_\sigma^\infty(\boD_\ell)}.
$$
In view of~\eqref{def:tilde-w}, the function $w$ is therefore of class $\boC^1$ on $\boD_\ell$. It also belongs to $W^{1, \infty}(\boD_\ell)$, and it satisfies the estimate in~\eqref{eq:cont-w-weighted}. This concludes the proof of Proposition~\ref{prop:inv-boT}. \qed

\section{Implementation of the main fixed point argument}
\label{sec:fixed-point}

\subsection{Proof of Lemma~\ref{lem:nonlinear}}

The proof of the various statements in Lemma~\ref{lem:nonlinear} is almost direct. When the functions $\psi_0$ is in $Z_\sigma^{1, \infty}(\R)$, and the function $w$ belongs to $L_\sigma^\infty(\boD_\ell)$, we deduce from~\eqref{def:F-0} that the functions $F_0(\psi_0, w)$ and $F(\psi_0, w)$ are in $L_{2 \sigma}^\infty(\R)$, respectively in $L_{2 \sigma}^\infty(\boD_\ell)$, with
$$
\big\| F_0 \big( \psi_0, w \big) \big\|_{L_{2 \sigma}^\infty(\R)} + \big\| F \big( \psi_0, w \big) \big\|_{L_{2 \sigma}^\infty(\boD_\ell)} \leq 6 \big\| \psi_0 \big\|_{L^\infty(\R)} \, \big\| w \big\|_{L_\sigma^\infty(\boD_\ell)}^2 + 2 \big\| w \big\|_{L_\sigma^\infty(\boD_\ell)}^3.
$$
Similarly, the map $G_0$ is well-defined from $Z_\sigma^{1, \infty}(\R) \times L_\sigma^\infty(\boD_\ell)$ towards $L_{2 \sigma}^\infty(\boD_\ell)$ due to the inequality
$$
\big\| G_0 \big( \psi_0, w \big) \big\|_{L_{2 \sigma}^\infty(\R)} \leq \frac{1}{2 \sigma} \, \big\| \psi_0' \big\|_{L^\infty(\R)} \, \big\| F_0 \big( \psi_0, w \big) \big\|_{L_{2 \sigma}^\infty(\R)},
$$
which follows from~\eqref{def:G-0} and the inequality
\begin{equation}
\label{eq:control-L-sigma-inf-primitive}
\max \bigg\{ \sup_{x \leq 0} \bigg| e^{- \sigma \, x} \int_{- \infty}^x f(t) \, dt \bigg|, \sup_{x \geq 0} \bigg| e^{\sigma \, x} \int_x^{+ \infty} f(t) \, dt \bigg| \bigg\} \leq \frac{1}{\sigma} \, \big\| f \big\|_{L_\sigma^\infty(\R)}, \quad \forall f \in L_\sigma^\infty(\R).
\end{equation}
Using this inequality, we also check that
$$
\big\| H_0 \big( \psi_0, w \big) \big\|_{L_{2 \sigma}^\infty(\R)} \leq \frac{1}{2 \sigma} \, \big\| \psi_0 \big\|_{L^\infty(\R)} \, \big\| F_0 \big( \psi_0, w \big) \big\|_{L_{2 \sigma}^\infty(\R)}.
$$
Since
$$
\big\| H_0 \big( \psi_0, w \big)' \big\|_{L_{2 \sigma}^\infty(\R)} \leq \big\| \psi_0 \big\|_{L^\infty(\R)} \, \big\| F_0 \big( \psi_0, w \big) \big\|_{L_{2 \sigma}^\infty(\R)},
$$
we infer that the map $H_0$ is well-defined from $Z_\sigma^{1, \infty}(\R) \times L_\sigma^\infty(\boD_\ell)$ towards $W_{2 \sigma}^{1, \infty}(\boD_\ell)$, and then, the map $J_0$ is well-defined from $Z_\sigma^{1, \infty}(\R) \times L_\sigma^\infty(\boD_\ell)$ towards $L_{2 \sigma}^\infty(\boD_\ell)$.

Moreover, the dependence of all the functions $F_0(\psi_0, w)$, $F(\psi_0, w)$, $G_0(\psi_0, w)$, $H_0(\psi_0, w)$ and $J_0(\psi_0, w)$ with respect to the variables $\psi_0$ and $w$ is smooth due to the polynomial nature of these functions.

Additionally, when the functions $\psi_0$ and $w$ satisfy the symmetries in~\eqref{eq:sym-S-c}, respectively in~\eqref{eq:sym-funct}, the functions $F_0(\psi_0, w)$ and $F(\psi_0, w)$ satisfy the same symmetries. It is then sufficient to use the change of variables $s = - t$ to verify that the functions $G_0(\psi_0, w)$, $H_0(\psi_0, w)$ and $J_0(\psi_0, w)$ are even.

Note next that a function $\psi_0$ in $Z_\sigma^{1, \infty}(\R)$ is continuous. When the function $w$ is continuous, so are the functions $F_0(\psi_0, w)$ and $F(\psi_0, w)$. By~\eqref{def:H-0}, so is the function $H_0(\psi_0, w)$, and this function is additionally continuously differentiable. Due to the property that the integrand $\psi_0' \, F_0(\psi_0, w)$ in the definition of the function $G_0(\psi_0, w)$ is integrable, this latter function is also continuous, and again by definition, so is the function $J_0(\psi_0, w)$.

Finally, the estimates in Statement $(iii)$ result from the polynomial nature of the functions $F_0(\psi_0, w)$ and $F(\psi_0, w)$ with respect to the variables $\psi_0$ and $w$, the quadratic dependence of the functions $H_0(\psi_0, w)$ and $\text{Re}(\psi_0 \, \overline{F_0(\psi_0, w)})$ on the functions $\psi_0$ and $F_0(\psi_0, w)$, and the quadratic dependence of the function $G_0(\psi_0, w)$ on the functions $\psi_0'$ and $F_0(\psi_0, w)$, using~\eqref{eq:control-L-sigma-inf-primitive} for the estimates of the functions $G_0(\psi_0, w)$ and $H_0(\psi_0, w)$ in $L_{2 \sigma}^\infty(\R)$. This concludes the proof of Lemma~\ref{lem:nonlinear}. \qed

\subsection{Proof of Proposition~\ref{prop:fixed-point}}

As claimed in the introduction, the proof is based on the differentiable version of the fixed point theorem, which we directly apply to both the maps $\boI_0$ and $\boI_Z$ for sake of simplicity. For a fixed integer $k \geq 1$ and a fixed number $\sigma \in (0, \sigma_0/2)$, we consider the product space $\Gamma := Z_{\sigma, s}^{1, \infty}(\R) \times (L_{0, s}^2(\boD_\ell) \cap {L_\sigma^\infty}(\boD_\ell) \cap \{ \chi_k \}^\perp)$, which is a Banach space for the norm
$$
\big\| (\psi_0, z) \big\|_\Gamma := \big\| \psi_0 \big\|_{Z_\sigma^{1, \infty}(\R)} + \big\| z \|_{L_\sigma^\infty(\boD_\ell)}.
$$
Given any positive number $\epsilon$, we next denote by $\Omega_\epsilon$ the open subset
$$
\Omega_\epsilon := \Big\{ (\psi_0 , z) \in \Gamma : \| \psi_0 - S_c \|_{Z_\sigma^{1, \infty}(\R)} < \epsilon \text{ and } \| z \|_{L_\sigma^\infty(\boD_\ell)} < \epsilon \Big\},
$$
and by $\bar{\Omega}_\epsilon$ its closure in $\Gamma$. For $\epsilon$ and $\varrho \in (0, \epsilon)$ small enough, we claim that the map
$$
\boI \big( \psi_0, z, \lambda \big) := \Big( \boI_0 \big( \psi_0, z + \lambda \chi_k \big), \boI_Z \big( \psi_0, z + \lambda \chi_k \big) \Big),
$$
is well-defined and smooth on $\Omega_{2 \epsilon} \times (- \varrho, \varrho)$. Given any fixed number $\lambda \in (- \varrho, \varrho)$, the map $\boI(\cdot, \cdot, \lambda)$ is moreover $1/2$-Lipschitz on $\Omega_{2 \epsilon}$ and a contraction on $\bar{\Omega}_\epsilon$.

In order to check these properties, consider now two pairs of functions $(\psi_0, z)$ and $(\tilde{\psi}_0, \tilde{z})$ in $\Omega_{2 \epsilon}$, and two numbers $\lambda$ and $\tilde{\lambda}$ in $(- \varrho, \varrho)$. Setting $w = z + \lambda \, \chi_k$ and $\tilde{w} = \tilde{z} + \tilde{\lambda} \, \chi_k$, we deduce from Lemma~\ref{lem:nonlinear} that the functions $F$, $F_0$, $G_0$, $H_0$ and $J_0$ are well-defined in respectively, $L_{2 \sigma}^\infty(\boD_\ell)$, $L_{2 \sigma}^\infty(\R)$, $L_{2 \sigma}^\infty(\R)$, $W_{2 \sigma}^{1, \infty}(\R)$ and $L_{2 \sigma}^\infty(\R)$. Moreover, we deduce from Statement $(iii)$ in this lemma that
\begin{equation}
\label{eq:Lipschitz-F-0-F}
\begin{split}
\Big\| F_0 \big( \psi_0, w \big) - F_0 \big( \tilde{\psi}_0, \tilde{w} \big) \Big\|_{L_{2 \sigma}^\infty(\R)} + & \Big\| F \big( \psi_0, w \big) - F \big( \tilde{\psi}_0, \tilde{w} \big) \Big\|_{L_{2 \sigma}^\infty(\boD_\ell)} \\
\leq & C \, \epsilon \, \Big( \big\| \psi_0 - \tilde{\psi}_0 \big\|_{Z_\sigma^{1, \infty}(\R)} + \big\| w - \tilde{w} \big\|_{L_\sigma^\infty(\boD_\ell)} + \big| \lambda - \tilde{\lambda} \big|\Big).
\end{split}
\end{equation}
Here as in the sequel, the notation $C$ refers to some positive number, possibly changing from one line to another line, and depending only on $c$, $k$ and $\sigma$. Observing that 
$$
F \big( S_c, 0 \big) = 0, \quad \text{ and } \quad F_0 \big( S_c, 0 \big) = 0,
$$
we obtain for $\tilde{\psi}_0 = S_c$, $\tilde{z} = 0$ and $\tilde{\lambda} = 0$,
\begin{equation}
\label{eq:estim-F-0-F}
\Big\| F_0 \big( \psi_0, w \big) \Big\|_{L_{2 \sigma}^\infty(\R)} + \Big\| F \big( \psi_0, w \big) \Big\|_{L_{2 \sigma}^\infty(\boD_\ell)} \leq C \, \epsilon^2.
\end{equation}
Note that, in this inequality, we have used the assumption that $\varrho \in (0, \epsilon)$. Then, it follows again from Statement $(iii)$ in Lemma~\ref{lem:nonlinear} that
\begin{align*}
\Big\| G_0 \big( & \psi_0, w \big) - G_0 \big( \tilde{\psi}_0, \tilde{w} \big) \Big\|_{L_{2 \sigma}^\infty(\R)} + \Big\| H_0 \big( \psi_0, w \big) -H_0 \big( \tilde{\psi}_0, \tilde{w} \big) \Big\|_{W_{2 \sigma}^{1, \infty}(\R)} \\
& + \Big\| J_0 \big( \psi_0, w \big) - J_0 \big( \tilde{\psi}_0, \tilde{w} \big) \Big\|_{L_{2 \sigma}^\infty(\R)} \leq C \, \epsilon \, \Big( \big\| \psi_0 - \tilde{\psi}_0 \big\|_{Z_\sigma^{1, \infty}(\R)} + \big\| w - \tilde{w} \big\|_{L_\sigma^\infty(\boD_\ell)} + \big| \lambda - \tilde{\lambda} \big|\Big).
\end{align*}
Again we deduce from the choice $\tilde{\psi}_0 = S_c$, $\tilde{z} = 0$ and $\tilde{\lambda} = 0$, and the condition $\varrho \in (0, \epsilon)$ that
$$
\Big\| G_0 \big( \psi_0, w \big) \Big\|_{L_{2 \sigma}^\infty(\R)} + \Big\| H_0 \big( \psi_0, w \big) \Big\|_{W_{2 \sigma}^{1, \infty}(\R)} + \Big\| J_0 \big( \psi_0, w \big) \Big\|_{L_{2 \sigma}^\infty(\R)} \leq C \, \epsilon^2.
$$
Assuming that $C \, \epsilon^2$ is less than the number $\alpha$ in Proposition~\ref{prop:const-N-V-0}, we can invoke this proposition to define the pair $(N, V)$ corresponding to the functions $\psi_0$ and $z$, and the number $\lambda$, and check from~\eqref{eq:cont-N-N-c} and~\eqref{eq:cont-V-V-c} that they satisfy
$$
\big\| N - N_c \big\|_{W_{2 \sigma}^{2, \infty}(\R)} + \big\| V - V_c \big\|_{W_{2 \sigma}^{1, \infty}(\R)} \leq C \, \varepsilon^2.
$$
Letting similarly $(\tilde{N}, \tilde{V})$ the pair corresponding to $\tilde{\psi}_0$, $\tilde{z}$ and $\tilde{\lambda}$, we infer from~\eqref{eq:Lipschitz-N-V} that
$$
\big\| N - \tilde{N} \big\|_{W_{2 \sigma}^{2, \infty}(\R)} + \big\| V - \tilde{V} \big\|_{W_{2 \sigma}^{1, \infty}(\R)} \leq C \, \epsilon \, \Big( \big\| \psi_0 - \tilde{\psi}_0 \big\|_{Z_\sigma^{1, \infty}(\R)} + \big\| w - \tilde{w} \big\|_{L_\sigma^\infty(\boD_\ell)} + \big| \lambda - \tilde{\lambda} \big|\Big).
$$
Supposing next that $C \, \epsilon^2$ is less than the number $\beta$ in Lemma~\ref{lem:const-Psi-0}, we can invoke this proposition to construct the function $\Psi := \boI_0(\psi_0, z, \lambda)$ corresponding to the pair $(N, V)$. It then follows from~\eqref{eq:diff-Psi-S-c} that
\begin{equation}
\label{eq:boI-0-ball}
\Big\| \boI_0(\psi_0, z, \lambda) - S_c \Big\|_{Z_{2 \sigma}^{2, \infty}(\R)} \leq C \, \varepsilon^2,
\end{equation}
and from~\eqref{eq:Lipschitz-Psi} that
\begin{equation}
\label{eq:Lipschitz-boI-0}
\Big\| \boI_0 \big( \psi_0, z, \lambda \big) - \boI_0 \big( \tilde{\psi}_0,\tilde{z}, \tilde{\lambda} \big) \Big\|_{Z_{2 \sigma}^{2, \infty}(\R)} \leq C \, \epsilon \, \Big( \big\| \psi_0 - \tilde{\psi}_0 \big\|_{Z_\sigma^{1, \infty}(\R)} + \big\| w - \tilde{w} \big\|_{L_\sigma^\infty(\boD_\ell)} + \big| \lambda - \tilde{\lambda} \big|\Big).
\end{equation}

We argue similarly for the quantity $\boI_Z(\psi_0, z, \lambda)$. Let
$$
g := - F(\psi_0, z + \lambda \, \chi_k) + F_0(\psi_0, z + \lambda \, \chi_k) - \lambda \boT(\chi_k),
$$
and define accordingly the function $\tilde{g}$. In view of~\eqref{def:chi-c}, the function $\chi_k$, as well as its first and second order derivatives, are in $L_{\omega_c}^\infty(\boD_\ell)$. Under the condition $\| \psi_0 - S_c \|_{Z_\sigma^{1, \infty}(\R)} < \epsilon$, and since $2 \sigma < \sigma_0 < \omega_c/2$ by Proposition~\ref{prop:inv-boT}, the function $\boT(\chi_c)$ is in $L_{2 \sigma}^\infty(\boD_\ell)$, 
with
$$
\big\| \boT(\chi_c) \big\|_{L_{2 \sigma}^\infty(\boD_\ell)} \leq C.
$$
Hence we can derive first from~\eqref{eq:estim-F-0-F} that
$$
\big\| g \big\|_{L_{2 \sigma}^\infty(\boD_\ell)} \leq C \, \big( \epsilon^2 + \varrho \big),
$$
and second from~\eqref{eq:Lipschitz-F-0-F} that
\begin{equation}
\label{eq:Lipschitz-g}
\big\| g - \tilde{g} \big\|_{L_{2 \sigma}^\infty(\boD_\ell)} \leq C \, \Big( \epsilon \, \big\| \psi_0 - \tilde{\psi}_0 \big\|_{Z_\sigma^{1, \infty}(\R)} + \epsilon\, \big\| w - \tilde{w} \big\|_{L_\sigma^\infty(\boD_\ell)} + \big| \lambda - \tilde{\lambda} \big|\Big).
\end{equation}
In this latter expression, note that there is no $\epsilon$ factor multiplying the absolute value $|\lambda - \tilde{\lambda}|$. 

In order to invoke Proposition~\ref{prop:inv-boT}, we next recall that the width $\ell$ under consideration satisfies the condition in~\eqref{eq:cond-ell}. Moreover, we derive from the condition $\| \psi_0 - S_c \|_{Z_\sigma^{1, \infty}(\R)} < \epsilon$ that the function $N := 1 - |\psi_0|^2$ satisfies
$$
\big\| N - N_c \big\|_{L^\infty(\R)} \leq \big\| \psi_0 - S_c \big\|_{L^\infty(\R)} \Big( \big\| \psi_0 \big\|_{L^\infty(\R)} + \big\| S_c \big\|_{L^\infty(\R)} \Big) \leq C \, \epsilon.
$$
Decreasing if necessary the value of the number $\epsilon$, we are in position to apply Proposition~\ref{prop:inv-boT} to find a function $w := \boI_Z(\psi_0, z, \lambda)$ in $H_{0, s}^2(\boD_\ell) \cap \{ \chi_k \}^\perp$, as well as in $W_\sigma^{1, \infty}(\boD_\ell)$, such that
\begin{equation}
\label{eq:boI-Z-ball}
\big\| \boI_Z(\psi_0, z, \lambda) \big\|_{L_\sigma^\infty(\boD_\ell)} \leq C \, \big\| g \big\|_{L_{2 \sigma}^\infty(\boD_\ell)} \leq C \, \big( \epsilon^2 + \varrho \big).
\end{equation}
Moreover it follows from~\eqref{eq:Lipschitz-g} that
\begin{equation}
\label{eq:Lipschitz-boI-Z}
\Big\| \boI_Z \big( \psi_0, z, \lambda \big) - \boI_Z \big( \tilde{\psi_0}, \tilde{z}, \tilde{\lambda} \big) \Big\|_{W_\sigma^{1, \infty}(\boD_\ell)} \leq C \, \big\| g \big\|_{L_{2 \sigma}^\infty(\boD_\ell)} \leq C \, \epsilon \, \Big( \big\| \psi_0 - \tilde{\psi}_0 \big\|_{Z_\sigma^{1, \infty}(\R)} + \big\| w - \tilde{w} \big\|_{L_\sigma^\infty(\boD_\ell)} \Big),
\end{equation}
when $\tilde{\lambda} = \lambda$.

Combining~\eqref{eq:boI-0-ball} and~\eqref{eq:boI-Z-ball}, we conclude that the map $\boI$ is well-defined from $\Omega_{2 \epsilon} \times (- \varrho, \varrho)$ to $\Omega_\epsilon$ when $\epsilon$ and $\varrho$ are small enough. Note here that this map conserves the symmetries in~\eqref{eq:sym-S-c} and~\eqref{eq:sym-funct} by Propositions~\ref{prop:const-N-V-0} and~\ref{prop:inv-boT}, and Lemmas~\ref{lem:const-Psi-0} and~\ref{lem:nonlinear}. By the same results, the map $\boI$ is also smooth.

For $\lambda$ fixed in $(- \varrho, \varrho)$, and $\varepsilon$ small enough, we next deduce from~\eqref{eq:Lipschitz-boI-0} and~\eqref{eq:Lipschitz-boI-Z} that the map $\boI(\cdot, \cdot, \lambda)$ is $1/2$-Lipschitz on $\Omega_{2 \varepsilon}$, so that it is a contraction on $\bar{\Omega}_\varepsilon$. As a consequence of the differentiable version of the fixed point theorem, the map $\boI(\cdot, \cdot, \lambda)$ has a unique fixed point $(\Psi_0^\lambda, Z^\lambda) \in \bar{\Omega}_\epsilon$ for any number $\lambda \in (- \varrho, \varrho)$. Moreover, the map $\lambda \mapsto (\Psi_0^\lambda, Z^\lambda)$ is smooth from $(-\varrho, \varrho)$ towards $Z_\sigma^{1, \infty}(\R) \times L_\sigma^\infty(\boD_\ell)$.

Since the maps $\boI_0$ and $\boI_Z$ are valued into the spaces $Y_\sigma^{2, \infty}(\R)$, respectively $H_0^2(\boD_\ell) \cap \boC^1(\boD_\ell) \cap W_\sigma^{1, \infty}(\boD_\ell)$, the fixed point equation guarantees that the function $\Psi_0^\lambda$ is in $Y_\sigma^{2, \infty}(\R)$, while the function $Z^\lambda$ is of class $\boC^1$ on $\boD_\ell$ and belongs to $H_0^2(\boD_\ell) \cap W_\sigma^{1, \infty}(\boD_\ell)$. In particular, it follows from Proposition~\ref{prop:const-N-V-0} that the function $N_0^\lambda$ is in $W_\sigma^{2, \infty}(\R) \cap \boC^2(\R)$, while $V_0^\lambda$ belongs to $W_\sigma^{1, \infty}(\R) \cap \boC^1(\R)$. Hence by Lemma~\ref{lem:deriv-eq-Psi-0}, the function $\Psi_0^\lambda$ is a classical solution to~\eqref{eq:proj-syst-0}.

By the fixed point equation and~\eqref{def:w}, the function $Z^\lambda$ similarly solves the equation in~\eqref{eq:proj-syst-Z}. However we have to combine a standard bootstrap argument with a little refinement of our previous analysis in order to prove that it is a classical solution in $W_\sigma^{2, \infty}(\boD_\ell)$. In view of Proposition~\ref{prop:inv-boT} indeed, the map $\boI_Z$ is not only valued into the space $W_\sigma^{1, \infty}(\boD_\ell)$, but also into $W_{3 \sigma/2}^{1, \infty}(\boD_\ell)$. By~\eqref{eq:proj-syst-Z}, the function $\Delta Z^\lambda$ then belongs to $L_{3 \sigma/2}^\infty(\boD_\ell)$. Arguing as for the proof of~\eqref{eq:cont-w-weighted} in Subsection~\ref{sub:proof-prop-inv-boT}, we infer that the function $Z^\lambda \, e^{\sigma \, \langle \cdot \rangle}$ is in $W^{2, q}(\boD_\ell)$ for any real number $q \geq 2$. Differentiating~\eqref{eq:proj-syst-Z}, and integrating by parts the $L^2$-scalar products, we obtain
\begin{equation}
\label{eq:deriv-proj-syst-Z}
\begin{split}
- \Delta \nabla Z^\lambda = & i c \, \partial_x \nabla \big( Z^\lambda + \lambda \, \chi_k \big) + \lambda \, \Delta \nabla \chi_k + \nabla \Big( \big( Z^\lambda + \lambda \, \chi_k \big) \, \big( 1 - |\Psi_0^\lambda|^2 \big) \Big) \\
& - 2 \nabla \Big( \text{Re} \big( \Psi_0^\lambda \, (\bar{Z}^\lambda + \lambda \, \bar{\chi}_k) \big) \, \Psi_0^\lambda \Big) - \nabla \Big( F \big( \Psi_0^\lambda, Z^\lambda + \lambda \chi_k \big) \Big) + \nabla \Big( F_0 \big( \Psi_0^\lambda, Z^\lambda + \lambda \chi_k \big) \Big) \\
& - c \big\langle Z^\lambda + \lambda \, \chi_k , i \, \partial_x \chi_k \big\rangle_{L^2(\boD_\ell)} \, \frac{\nabla \chi_k}{\| \chi_k \|_{L^2(\boD_\ell)}^2} - \big\langle Z^\lambda + \lambda \, \chi_k, \Delta \chi_k \big\rangle_{L^2(\boD_\ell)} \, \frac{\nabla \chi_k}{\| \chi_k \|_{L^2(\boD_\ell)}^2} \\
&- \Big\langle \big( Z^\lambda+ \lambda \, \chi_k \big) \, \big( 1 - |\Psi_0^\lambda|^2 \big) - 2 \, \text{Re} \big( \Psi_0^\lambda \, (\bar{Z}^\lambda + \lambda \, \bar{\chi}_k) \big) \, \Psi_0^\lambda - F \big( \Psi_0^\lambda, Z^\lambda + \lambda \chi_k \big) \\
& \qquad + F_0 \big( \Psi_0^\lambda, Z^\lambda + \lambda \chi_k \big) , \chi_k \Big\rangle_{L^2(\boD_\ell)} \, \frac{\nabla \chi_k}{\| \chi_k \|_{L^2(\boD_\ell)}^2}.
\end{split}
\end{equation}
Hence we can check that the function $\Delta \nabla (Z^\lambda \, e^{\sigma \, \langle \cdot \rangle})$ is in $L^q(\boD_\ell)$, so that by standard elliptic theory, the function $Z^\lambda \, e^{\sigma \, \langle \cdot \rangle}$ is actually in $W^{3, q}(\boD_\ell)$. The Sobolev embedding theorem then guarantees that this function is of class $\boC^2$ on $\boD_\ell$, and belongs to $W^{2, \infty}(\boD_\ell)$. Hence the function $Z^\lambda$ is of class $\boC^2$ on $\boD_\ell$, and therefore a classical solution to~\eqref{eq:proj-syst-Z}. Moreover, it also belongs to $W_\sigma^{2, \infty}(\boD_\ell)$.

Conversely, any classical solutions $\Psi_0 \in Y_{\sigma, s}^{2, \infty}(\R)$ and $Z \in L_{0, s}^2(\boD_\ell) \cap W_{\sigma,s}^{2, \infty}(\boD_\ell) \cap \{ \chi_k \}^\perp$ to the system~\eqref{eq:proj-syst-0}--\eqref{eq:proj-syst-Z} for a given number $\lambda \in (- \varrho, \varrho)$ is a fixed point of the map $\boI$. When they satisfy the conditions in~\eqref{eq:cond-uniqueness}, they must be equal to the solutions $\Psi_0^\lambda$ and $Z^\lambda$.

Recall finally that the map $\lambda \mapsto (\Psi_0^\lambda, Z^\lambda)$ is smooth from $(-\varrho, \varrho)$ towards $Z_\sigma^{1, \infty}(\R) \times L_\sigma^\infty(\boD_\ell)$. By Proposition~\ref{prop:const-N-V-0}, the map $\lambda \mapsto (N_0^\lambda, V_0^\lambda)$ is then smooth with values into $W_\sigma^{2, \infty}(\R) \times W_\sigma^{1, \infty}(\R)$. Hence it follows from Lemma~\ref{lem:const-Psi-0} and the fixed point equation that the map $\lambda \mapsto \Psi_0^\lambda$ is smooth with values into $Z_\sigma^{2, \infty}(\R)$. Note also that, due to the continuous linear embedding of $W_{\sigma,s}^{2, \infty}(\R)$ into $L^2(\R)$, the map $\lambda \mapsto N_0^\lambda$ is smooth with values into $L^2(\R)$.

Concerning the smoothness of the map $\lambda \mapsto Z^\lambda$, we can repeat the arguments above for establishing that the function $Z_\lambda$ is in $W_\sigma^{2, \infty}(\boD_\ell)$. By Lemma~\ref{lem:nonlinear}, we first know that the map $\lambda \mapsto g^\lambda := - F(\Psi_0^\lambda, Z^\lambda + \lambda \, \chi_k) + F_0(\Psi_0^\lambda, Z^\lambda + \lambda \, \chi_k) - \lambda \boT(\chi_k)$ is smooth from $(- \varrho, \varrho)$ towards $L_{2 \sigma}^\infty(\boD_\ell)$. As a consequence of Proposition~\ref{prop:fixed-point} and of the fixed point equation, the map $\lambda \mapsto Z^\lambda$ is smooth with values into $W_{3 \sigma/2}^{1, \infty}(\boD_\ell)$. By~\eqref{eq:proj-syst-Z}, and since the map $\lambda \mapsto \Psi_0^\lambda$ is smooth with values into $Z_\sigma^{2, \infty}(\R)$, the map $\lambda \mapsto \Delta Z^\lambda$ is smooth with values into $L_{3 \sigma/2}^\infty(\boD_\ell)$. Hence the map $\lambda \mapsto Z^\lambda \, e^{\sigma \, \langle \cdot \rangle}$ is smooth with values into $W^{2, q}(\boD_\ell)$ for any real number $q \geq 1$. Note here the use of continuous linear embeddings, which are smooth by linear continuity. Going back to~\eqref{eq:deriv-proj-syst-Z}, we observe that the map $\lambda \mapsto \Delta \nabla (Z^\lambda \, e^{\sigma \, \langle \cdot \rangle})$ is smooth with values into $L^q(\boD_\ell)$. By standard elliptic theory, the map $\lambda \mapsto Z^\lambda \, e^{\sigma \, \langle \cdot \rangle}$ is smooth with values into $W^{3, q}(\boD_\ell)$, and by the Sobolev embedding theorem, into $W^{2, \infty}(\boD_\ell)$. As a conclusion, the map $\lambda \mapsto Z^\lambda$ is smooth with values into $W_\sigma^{2, \infty}(\boD_\ell)$, which completes the proof of Proposition~\ref{prop:fixed-point}. \qed

\section{Differentiability properties with respect to the parameter $\lambda$ and the width $\ell$}
\label{sec:differentiable}

This section is devoted to the proof of Lemma~\ref{lem:diff-J} concerning the differentiability properties of the function $J$. We split this proof into two steps, the first one dealing with Statement $(i)$ in Lemma~\ref{lem:diff-J}, the second one to the technicalities leading to Statement $(ii)$.

\subsection{Proof of Statement $(i)$ in Lemma~\ref{lem:diff-J}}

The proof of this statement is similar to the one of the same results in~\cite[Lemma 10]{AftGrSa1}, though the computations are more involved due to the more complicate expressions of the dark soliton $S_c$ and of the eigenfunction $\chi_c$.

By Proposition~\ref{prop:fixed-point}, and in particular the smoothness and integrability properties of the functions $\Psi_0^\lambda$ and $Z^\lambda$, the function $J$ is well-defined on $(\ell_{c, k} - \delta, \ell_{c, k} + \delta) \times (- \varrho, \varrho)$. Its dependence on the width $\ell$ is related to the fact that the construction of the functions $\Psi_0^\lambda$ and $Z^\lambda$ was achieved on the double strip $\boD_\ell$. By the change of transverse variables $z = \ell_{c, k} \, y/\ell$, we can achieve the same construction on the fixed double strip $\boD_{\ell_{c, k}}$. Denoting by $\tilde{\boI}$ the map corresponding to the map $\boI$ after this change of variables, we can deduce from the smoothness of this change of variables that the function $\tilde{\boI}$ depends smoothly on the parameters $\ell$ and $\lambda$. Applying the differentiable version of the fixed point argument as in the proof of Proposition~\ref{prop:fixed-point}, we can check that the unique fixed point of the map $\tilde{\boI}$ is given by the functions $\tilde{\Psi}_0^\lambda$ and $\tilde{Z}^\lambda$ corresponding to the functions $\Psi_0^\lambda$ and $Z^\lambda$ by the change of variables $z = \ell_{c, k} \, y/\ell$. Moreover, the maps $\tilde{\Psi}_0^\lambda$ and $\tilde{Z}^\lambda$ depend smoothly on the pair $(\ell, \lambda)$ with values into $Z_\sigma^{2, \infty}(\R)$, respectively into $W_{\sigma}^{2, \infty}(\boD_{\ell_{c, k}})$. The quantity $\tilde{J}$ corresponding to the function $J$ after the same change of variables is then smooth on $(\ell_{c, k} - \delta, \ell_{c, k} + \delta) \times (- \varrho, \varrho)$. In conclusion, it is sufficient to apply the reverse change of variables $y = \ell \, z/\ell_{c, k}$ to establish that the function $J$ is also smooth on this product of intervals.

We next recall from~\eqref{eq:J-0-ell} that
$$
J(\ell, 0) = 0, \quad \forall \ell \in (\ell_{c, k} - \delta, \ell_{c, k} + \delta).
$$
Hence we have
$$
J \big( \ell_{c, k}, 0 \big) = \partial_\ell J \big( \ell_{c, k}, 0 \big) = \partial_{\ell, \ell} J \big( \ell_{c, k}, 0 \big) = 0.
$$
For $\ell \in (\ell_{c, k} - \delta, \ell_{c, k} + \delta)$ and $\lambda \in (- \varrho, \varrho)$, we next derive from the definition of the function $J$ in~\eqref{def:J} and the smoothness of the maps $\lambda \mapsto \Psi_0^\lambda$ and $\lambda \mapsto Z^\lambda$, that
\begin{equation}
\label{def:dIlam}
\begin{split}
\partial_\lambda J(\ell, \lambda) := \Big\langle & - i c \partial_x \partial_\lambda W^\lambda - \Delta \partial_\lambda W^\lambda - \partial_\lambda W^\lambda \, \big( 1 - |\Psi_0^\lambda|^2 \big) + 2 \text{Re} \big( \partial_\lambda \Psi_0^\lambda \, \bar{\Psi}_0^\lambda \big) \, W^\lambda \\
& + 2 \, \text{Re} \big( \partial_\lambda \Psi_0^\lambda \, \bar{W}^\lambda \big) \, \Psi_0^\lambda + 2 \text{Re} \big( \bar{\Psi}_0^\lambda \, \partial_\lambda W^\lambda \big) \, \Psi_0^\lambda + 2 \text{Re} \big( \Psi_0^\lambda \, \bar{W}^\lambda \big) \, \partial_\lambda \Psi_0^\lambda \\
& + D_1 F \big( \Psi_0^\lambda, W^\lambda) \big( \partial_\lambda \Psi_0^\lambda \big) - D_1 F_0 \big( \Psi_0^\lambda, W^\lambda) \big( \partial_\lambda \Psi_0^\lambda \big) \\
& + D_2 F \big( \Psi_0^\lambda, W^\lambda \big) \big( \partial_\lambda W^\lambda \big) - D_2 F_0 \big( \Psi_0^\lambda, W^\lambda \big) \big( \partial_\lambda W^\lambda \big), \chi_k \Big\rangle_{L^2(\boD_\ell)},
\end{split}
\end{equation}
where we have set $W^\lambda := Z^\lambda + \lambda \chi_k$. Here the notations $D_1$ and $D_2$ stand for the differential with respect to the first variable $\Psi_0$, respectively the second variable $W$.

For $\ell = \ell_{c, k}$ and $\lambda = 0$, we recall from~\eqref{eq:Psi-W-lambda=0} that
\begin{equation}
\label{eq:Psi-W-*}
\Psi_0^* := {\Psi_0^\lambda}_{|(\ell_{c, k},0)} = S_c, \quad \text{ and } \quad W^* := {W^\lambda}_{|(\ell_{c, k},0)} = 0.
\end{equation}
Moreover, we check from~\eqref{def:F-0} that
\begin{equation}
\label{eq:D1-F-gen}
D_1 F \big( \Psi_0^\lambda, W^\lambda \big) \big( h_1 \big) = 2 \text{Re} \big( h_1 \, \bar{W}^\lambda \big) \, W^\lambda + \big| W^\lambda \big|^2 \, h_1,
\end{equation}
and
\begin{equation}
\label{eq:D2-F-gen}
D_2 F \big( \Psi_0^\lambda, W^\lambda \big) \big( h_2 \big) = 2 \text{Re} \big( h_2 \, \bar{\Psi}_0^\lambda \big) \, W^\lambda + 2 \text{Re} \big( W^\lambda \, \bar{\Psi}_0^\lambda \big) \, h_2 + 2 \text{Re} \big( h_2 \, \bar{W}^\lambda \big) \, \big( \Psi_0^\lambda + W^\lambda \big) + \big| W^\lambda \big|^2 \, h_2,
\end{equation}
so that, using~\eqref{def:F-0} again,
\begin{equation}
\label{eq:D1-F}
D_1 F \big( S_c, 0 \big) = D_1 F_0 \big( S_c, 0 \big) = D_2 F \big( S_c, 0 \big) = D_2 F_0 \big( S_c, 0 \big) = 0.
\end{equation}
Introducing the previous formulae in~\eqref{def:dIlam}, we are left with
$$
\partial_\lambda J(\ell_{c, k}, 0) := \big\langle - i c \partial_x \partial_\lambda W^* - \Delta \partial_\lambda W^* - \partial_\lambda W^* \, \big( 1 - |S_c|^2 \big) + 2 \text{Re} \big( S_c \, \partial_\lambda W^* \big) \, S_c, \chi_k \big\rangle_{L^2(\boD_{\ell_{c, k}})},
$$
where we have set as above
$$
\partial_\lambda W^* := {\partial_\lambda W^\lambda}_{|(\ell_{c, k},0)}.
$$
Denoting by $\boL_c^\boD$ the two-dimensional extension to the strips $\boD_\ell$ of the operator $\boL_c$, that is
$$
\boL_c^\boD \big( W \big) := - i c \partial_x W - \Delta W - W \big( 1 - |S_c|^2 \big) + 2 \text{Re} \big( W \, \bar{S}_c \big) \, S_c,
$$
we observe that this operator is well-defined on $H^2(\boD_\ell)$ and symmetric with respect to the $L^2$-scalar product. Moreover, by construction, the function $\chi_k$ is in the kernel of this operator, so that
\begin{equation}
\label{eq:first-der-J}
\partial_\lambda J(\ell_{c, k}, 0) := \big\langle \partial_\lambda W^*, \boL_c^\boD \big( \chi_k \big) \big\rangle_{L^2(\boD_{\ell_{c, k}})} = 0.
\end{equation}

Similarly we can differentiate~\eqref{def:dIlam} in order to compute
\begin{equation}
\label{eq:der-lamb-lamb-J}
\begin{split}
\partial_{\lambda, \lambda} J \big( \ell, \lambda \big) = & \Big\langle - i c \partial_x \partial_{\lambda, \lambda} W^\lambda - \Delta \partial_{\lambda, \lambda} W^\lambda - \partial_{\lambda, \lambda} W^\lambda \, \big(1 - |\Psi_0^\lambda|^2 \big) + 4 \text{Re} \big( \partial_\lambda \Psi_0^\lambda \, \bar{\Psi}_0^\lambda \big) \, \partial_\lambda W_\lambda \\
& + 2 \text{Re} \big( \partial_{\lambda, \lambda} \Psi_0^\lambda \, \bar{\Psi}_0^\lambda \big) \, W^\lambda + 2 |\partial_\lambda \Psi_0^\lambda|^2 \, W^\lambda + 2 \text{Re} \big( \partial_{\lambda, \lambda} \Psi_0^\lambda \, \bar{W}^\lambda \big) \, \Psi_0^\lambda \\
& + 4 \text{Re} \big( \partial_\lambda \bar{\Psi}_0^\lambda \, \partial_\lambda W^\lambda \big) \, \Psi_0^\lambda + 2 \text{Re} \big( \bar{\Psi}_0^\lambda \, \partial_{\lambda, \lambda} W^\lambda \big) \, \Psi_0^\lambda + 4 \text{Re} \big( \bar{\Psi}_0^\lambda \, \partial_\lambda W^\lambda \big) \, \partial_\lambda \Psi_0^\lambda \\
& + 4 \text{Re} \big( \partial_\lambda \Psi_0^\lambda \, \bar{W}^\lambda \big) \, \partial_\lambda \Psi_0^\lambda + 2 \text{Re} \big( \bar{\Psi}_0^\lambda \, W^\lambda \big) \, \partial_{\lambda, \lambda} \Psi_0^\lambda + D_1 F \big( \Psi_0^\lambda, W^\lambda \big) \big( \partial_{\lambda, \lambda} \Psi_0^\lambda \big) \\
& - D_1 F_0 \big( \Psi_0^\lambda, W^\lambda \big) \big( \partial_{\lambda, \lambda} \Psi_0^\lambda \big) + D_2 F \big( \Psi_0^\lambda, W^\lambda \big) \big( \partial_{\lambda, \lambda} W^\lambda \big) - D_2 F_0 \big( \Psi_0^\lambda, W^\lambda \big) \big( \partial_{\lambda, \lambda} W^\lambda \big) \\
& + D_{1, 1} F \big( \Psi_0^\lambda, W^\lambda \big) \big( \partial_\lambda \Psi_0^\lambda, \partial_\lambda \Psi_0^\lambda \big) - D_{1, 1} F_0 \big( \Psi_0^\lambda, W^\lambda \big) \big( \partial_\lambda \Psi_0^\lambda, \partial_\lambda \Psi_0^\lambda \big) \\
& + 2 D_{1, 2} F \big( \Psi_0^\lambda, W^\lambda \big) \big( \partial_\lambda \Psi_0^\lambda, \partial_\lambda W^\lambda \big) - 2 D_{1, 2} F_0 \big( \Psi_0^\lambda, W^\lambda \big) \big( \partial_\lambda \Psi_0^\lambda, \partial_\lambda W^\lambda \big) \\
& + D_{2, 2} F \big( \Psi_0^\lambda, W^\lambda \big) \big( \partial_\lambda W^\lambda, \partial_\lambda W^\lambda \big) - D_{2, 2} F_0 \big( \Psi_0^\lambda, W^\lambda \big) \big( \partial_\lambda W^\lambda, \partial_\lambda W^\lambda \big), \chi_k \Big\rangle_{L^2(\boD_\ell)}.
\end{split}
\end{equation}
For simplifying this expression, we now check that the first order derivatives $\partial_\lambda \Psi_0^\lambda$ and $\partial_\lambda W^\lambda$ satisfy
\begin{equation}
\label{eq:der-lambda-Psi-W}
\partial_\lambda \Psi_0^* := {\partial_\lambda \Psi_0^\lambda}_{|(\ell_{c, k}, 0)} = 0, \quad \text{ and } \quad 
\partial_\lambda W^* := {\partial_\lambda W^\lambda}_{|(\ell_{c, k}, 0)} = \chi_k,
\end{equation}
for $\ell = \ell_{c, k}$ and $\lambda = 0$. Indeed, differentiating~\eqref{eq:proj-syst-0}, and invoking~\eqref{eq:Psi-W-*} and~\eqref{eq:D1-F}, we are led to the equation
$$
\boL_c \big( \partial_\lambda \Psi_0^* \big) = 0.
$$
Recalling that the function $\partial_\lambda {\Psi_0^*}$ is in $Z_\sigma^{2, \infty}(\R)$, we deduce from Remark~\ref{rem:kernel} that
$$
\partial_\lambda \Psi_0^* = a \, S_c' + i \, b \, S_c,
$$
for some real numbers $a$ and $b$. Moreover, the function $\Psi_0^\lambda$ satisfies the symmetry condition in~\eqref{eq:sym-S-c}. Differentiating this condition with respect to $\lambda$ guarantees that the derivative $\partial_\lambda \Psi_0^*$ also satisfies this condition. As a consequence, the numbers $a$ and $b$ are necessarily equal to $0$ and the function $\partial_\lambda \Psi_0^*$ is identically equal to $0$.

Similarly, we can differentiate~\eqref{eq:proj-syst-Z} with respect to $\lambda$, and invoke~\eqref{eq:Psi-W-*} and~\eqref{eq:D1-F} in order to obtain
$$
\pi_k \Big( \boL_c^\boD \big( \partial_\lambda Z^* + \chi_k \big) \Big) = 0,
$$
for $\ell = \ell_{c, k}$ and $\lambda = 0$. Here we have set, as above, $\partial_\lambda Z^* := {\partial_\lambda W^\lambda}_{|(\ell_{c, k}, 0)}$. Since $\chi_k$ is by construction in the kernel of the operator $\boL_c^\boD$, we first infer from the self-adjointness of this operator and the expression for the projection $\pi_k$ in~\eqref{def:pi-k} that
$$
\boL_c^\boD \big( \partial_\lambda Z^* \big) = 0.
$$
On the other hand, it follows from Lemma~\ref{lem:neg-value} that the kernel of the operator $\boL_c^\boD$ in $W_{\sigma}^{2, \infty}(\boD_{\ell_{c, k}})$ is spanned by the function $\chi_k$. Since the derivative $\partial_\lambda Z^*$ is by construction orthogonal to this null direction, it is identically equal to $0$, so that
$$
\partial_\lambda W^* = \partial_\lambda Z^* + \chi_k = \chi_k.
$$

Note also from~\eqref{eq:D1-F-gen} and~\eqref{eq:D2-F-gen} that
$$
D_{1,1} F \big( \Psi_0^\lambda, W^\lambda \big) = 0,
$$
$$
D_{1, 2} F \big( \Psi_0^\lambda, W^\lambda \big) \big( h_1, h_2 \big) = 2 \text{Re} \big( h_1 \, \bar{h}_2 \big) \, W^\lambda + 2 \text{Re} \big( h_1 \, \bar{W}^\lambda \big) \, h_2 + 2 \text{Re} \big( W^\lambda \, \bar{h}_2 \big) \, h_1,
$$
and
\begin{equation}
\label{eq:D22-F-gen}
\begin{split}
D_{2, 2} F \big( \Psi_0^\lambda, W^\lambda \big) \big( h_2, l_2 \big) = & 2 \text{Re} \big( h_2 \, \bar{\Psi}_0^\lambda \big) \, l_2 + 2 \text{Re} \big( l_2 \, \bar{\Psi}_0^\lambda \big) \, h_2 + 2 \text{Re} \big( h_2 \, \bar{l}_2 \big) \, \big( \Psi_0^\lambda + W^\lambda \big) \\
& + 2 \text{Re} \big( h_2 \, \bar{W}^\lambda \big) \, l_2 + 2 \text{Re} \big( W^\lambda \, \bar{l}_2 \big) \, h_2.
\end{split}
\end{equation}
Hence it follows from~\eqref{eq:Psi-W-*} that
\begin{equation}
\label{eq:D11-F}
D_{1,1} F \big( S_c, 0 \big) = D_{1, 2} F \big( S_c, 0 \big) = 0,
\end{equation}
and
$$
D_{2, 2} F \big( S_c, 0 \big) \big( h_2, l_2 \big) = 2 \text{Re} \big( h_2 \, \bar{S}_c \big) \, l_2 + 2 \text{Re} \big( l_2 \, \bar{S}_c \big) \, h_2 + 2 \text{Re} \big( h_2 \, \bar{l}_2 \big) \, S_c,
$$
so that, by~\eqref{def:chi-k},
\begin{equation}
\label{eq:D22-F}
\begin{cases} D_{2, 2} F \big( S_c, 0 \big) \big( \chi_k, \chi_k \big) = 4 \text{Re} \big( \chi_k \, \bar{S}_c \big) \, \chi_k + 2 |\chi_k|^2 \, S_c, \\ D_{2, 2} F_0 \big( S_c, 0 \big) \big( \chi_k, \chi_k \big) = 2 \text{Re} \big( \chi_c \, \bar{S}_c \big) \, \chi_c +|\chi_c|^2 \, S_c. \end{cases}
\end{equation}
Inserting these formulae into~\eqref{eq:der-lamb-lamb-J}, and invoking~\eqref{eq:Psi-W-*},~\eqref{eq:D1-F} and~\eqref{eq:der-lambda-Psi-W}, we are led to
$$
\partial_{\lambda, \lambda} J \big( \ell_{c, k}, 0 \big) = \Big\langle \boL_c^\boD \big( \partial_{\lambda, \lambda} W^* \big) + 4 \text{Re} \big( \chi_k \bar{S}_c \big) \chi_k + \big( 2 |\chi_k|^2 - |\chi_c|^2 \big) S_c - 2 \text{Re} \big( \chi_c \bar{S}_c \big) \chi_c, \chi_k \Big\rangle_{L^2(\boD_{\ell_{c, k}})},
$$
for $\ell = \ell_{c, k}$ and $\lambda = 0$. Using the fact that the operator $\boL_c^\boD$ is symmetric with respect to the $L^2$- scalar product, and that the function $\chi_k$ is in its kernel, we obtain
$$
\big\langle \boL_c^\boD \big( \partial_{\lambda, \lambda} W^* \big), \chi_k \big\rangle_{L^2(\boD_{\ell_{c, k}})} = \big\langle \partial_{\lambda, \lambda} W^*, \boL_c^\boD \big( \chi_k \big) \big\rangle_{L^2(\boD_{\ell_{c, k}})} = 0.
$$
The remaining terms in the expression of the derivative $\partial_{\lambda, \lambda} J \big( \ell_{c, k}, 0)$ also vanish due to the fact that they belong to orthogonal Fourier sectors. Hence we can conclude that
$$
\partial_{\lambda, \lambda} J \big( \ell_{c, k}, 0 \big) = 0.
$$

We next deal with the mixed derivative $\partial_{\ell, \lambda} J(\ell_{c, k}, 0)$. In order to compute it, we go back to the formula for the first order derivative $\partial_\lambda J(\ell_{c, k}, 0)$ in~\eqref{def:dIlam}, and we make the change of variables $y = \ell \, z/ \ell_{c ,k}$, so that the $L^2$-scalar product in this formula is now taken on a strip $\boD_{\ell_{c, k}}$ independent of the parameter $\ell$. This gives
\begin{align*}
\partial_\lambda J \big (\ell, \lambda) := \frac{\ell}{\ell_{c, k}} \big\langle & - i c \partial_x \partial_\lambda \tilde{W}^\lambda - \partial_{x, x} \partial_\lambda \tilde{W}^\lambda - \frac {\ell_{c, k}^2}{\ell^2} \partial_{z, z} \partial_\lambda \tilde{W}^\lambda - \partial_\lambda \tilde{W}_k^\lambda \big( 1 - |\Psi_0^\lambda|^2 \big) \\
& + 2 \text{Re} \big( \bar{\Psi}_0^\lambda \, \partial_\lambda \tilde{W}_k^\lambda \big) \, \Psi_0^\lambda + 2 \text{Re} \big( \partial_\lambda \bar{\Psi}_0^\lambda \, \tilde{W}_k^\lambda \big) \, \Psi_0^\lambda + 2 \text{Re} \big( \bar{\Psi}_0^\lambda \, \tilde{W}_k^\lambda \big) \, \partial_\lambda \Psi_0^\lambda \\
& + 2 \text{Re} \big( \partial_\lambda \Psi_0^\lambda \, \bar{\Psi}_0^\lambda \big) \, \tilde{W}_k^\lambda - D_1 F \big( \Psi_0^\lambda, \tilde{W}_k^\lambda \big) \, \big ( \partial_\lambda \Psi_0^\lambda \big) + D_1 F_0 \big( \Psi_0^\lambda, \tilde{W}_k^\lambda \big) \, \big ( \partial_\lambda \Psi_0^\lambda \big) \\
& - D_2 F \big( \Psi_0^\lambda, \tilde{W}_k^\lambda \big) \, \big( \partial_\lambda \tilde{W}_k^\lambda \big) + D_2 F_0 \big( \Psi_0^\lambda, \tilde{W}_k^\lambda \big) \, \big( \partial_\lambda \tilde{W}_k^\lambda \big), \tilde{\chi}_k \big\rangle_{L^2(\boD_{\ell_{c, k}})},
\end{align*}
where we have set
$$
\tilde{W}^\lambda \big( x, z \big) := W^\lambda \Big( x, \frac{\ell \, z}{\ell_{c, k}} \Big), \quad \text{ and } \quad \tilde{\chi}_k \big( x, z \big) := \chi_k \Big( x, \frac{\ell \, z}{\ell_{c, k}} \Big) = \chi_c(x) \, \cos \Big( \frac{\pi k \, z}{\ell_{c, k}} \Big).
$$
Differentiating the derivative $\partial_\lambda J \big (\ell, \lambda)$ with respect to $\ell$, letting $\ell = \ell_{c, k}$ and $\lambda = 0$, and invoking~\eqref{eq:Psi-W-*},~\eqref{eq:D1-F},~\eqref{eq:der-lambda-Psi-W},~\eqref{eq:D11-F} and~\eqref{eq:D22-F}, we are led to
\begin{equation}
\begin{split}
\label{dlamIlam}
\partial_{\ell, \lambda} J \big( \ell_{c, k}, 0 \big) = & \frac {1}{\ell_{c, k}} \partial_\lambda J \big( \ell_{c, k}, 0 \big) + \frac {2}{\ell_{c, k}} \big\langle \partial_{z, z} \tilde{\chi}_k, \tilde{\chi}_k \big\rangle_{L^2(\boD_{\ell_{c, k}})} + \big\langle \boL_c^\boD \big( \partial_{\ell, \lambda} \tilde{W}^* \big), \tilde{\chi}_k \big\rangle_{L^2(\boD_{\ell_{c, k}})} \\
& + 2 \big\langle \text{Re} \big( \bar{S}_c \, \partial_\ell \Psi_0^* \big) \, \tilde{\chi}_k + \text{Re} \big( \partial_\ell \bar{\Psi}_0^* \, \tilde{\chi}_k \big) \, S_c + \text{Re} \big( \bar{S}_c \, \tilde{\chi}_k \big) \, \partial_\ell \Psi_0^*, \tilde{\chi}_k \big\rangle_{L^2(\boD_{\ell_{c, k}})} \\
& + \big\langle 4 \text{Re} \big( \tilde{\chi}_k \, \bar{S}_c \big) \, \tilde{\chi}_k + \big( 2 |\tilde{\chi}_k|^2 - |\chi_c|^2 \big) \, S_c - 2 \text{Re} \big( \chi_c \, \bar{S}_c \big) \, \chi_c, \tilde{\chi}_k \big\rangle_{L^2(\boD_{\ell_{c, k}})},
\end{split}
\end{equation}
where we have set, as before, $\partial_\ell \Psi_0^* := \partial_\ell {\Psi_0^\lambda}_{|(\ell_{c, k}, 0)}$ and $\partial_{\ell, \lambda} \tilde{W}^* := \partial_{\ell, \lambda} {\tilde{W}^\lambda}_{|(\ell_{c, k}, 0)}$.

At this stage, we can check from differentiating~\eqref{eq:proj-syst-0}, and invoking~\eqref{eq:Psi-W-*} and~\eqref{eq:D1-F} that the function $\partial_\ell \Psi_0^*$ is in the kernel of the operator $\boL_c$. Since this function is in $Z_\sigma^{2, \infty}(\R)$ and satisfies the symmetry condition in~\eqref{eq:sym-S-c}, it is identically equal to $0$. Hence the second line in the right-hand side of~\eqref{dlamIlam} vanishes. So does the third line since it contains orthogonal Fourier modes. The first term in this right hand-side also vanishes due to~\eqref{eq:first-der-J}, and so does the third one due to the fact that the operator $\boL_c^\boD$ is symmetric with respect to the $L^2$-scalar product, and that its kernel contains the function $\tilde{\chi}_k$. In conclusion we are left with
$$
\partial_{\ell, \lambda} J \big( \ell_{c, k}, 0 \big) = - \frac {2}{\ell_{c, k}} \int_{\boD_{\ell_{c, k}}} \big| \partial_z \tilde{\chi}_k \big|^2 = - \frac{2 \pi^2 k^2}{\ell_{c, k}^2} \int_{\R} \big| \chi_c \big|^2 < 0.
$$
More precisely, we can compute from~\eqref{def:ell-c} and~\eqref{def:chi-c} that
$$
\partial_{\ell, \lambda} J \big( \ell_{c, k}, 0 \big) = - \frac {4 \lambda_c \, (\alpha_c^2 + 3)}{3 \omega_c}.
$$
This completes the proof of Statement $(i)$.

Note here that we can argue as above for the derivative $\partial_\lambda Z^*$ to check that the derivative $\partial_\ell \tilde{Z}^* := {\partial_\ell \tilde{Z}^\lambda}_{|(\ell_{c, k}, 0)}$ identically vanishes, so that from the previous proof, we have the two identities
\begin{equation}
\label{eq:der-ell-Psi-W}
\partial_\ell \Psi_0^* = 0, \quad \text{ and } \quad \partial_\ell \tilde{Z}^* = 0.
\end{equation}

\subsection{Proof of Statement $(ii)$ in Lemma~\ref{lem:diff-J}}

We now address the computation of the third order derivative $\partial_{\lambda, \lambda,\lambda} J(\ell_{c, k}, 0)$. We split the proof in four steps.

\setcounter{step}{0}
\begin{step}
\label{I1}
Reduction to an integral expression of the derivative $\partial_{\lambda, \lambda,\lambda} J(\ell_{c, k}, 0)$.
\end{step}

As before, we can differentiate~\eqref{eq:der-lamb-lamb-J} with respect to $\lambda$ in order to obtain for $\ell = \ell_{c, k}$ and $\lambda = 0$,
\begin{equation}
\label{iddd}
\begin{split}
\partial_{\lambda, \lambda,\lambda} J(\ell_{c, k}, 0) = & \big\langle \boL_c^\boD \big( \partial_{\lambda, \lambda, \lambda} W^* \big) + 6 \text{Re} \big( \partial_{\lambda, \lambda} \Psi_0^* \, \bar{S}_c \big) \, \chi_k + 6 \text{Re} \big( \partial_{\lambda, \lambda} \Psi_0^* \, \bar{\chi}_k \big) \, S_c + 6 \text{Re} \big( \chi_k \, \bar{S}_c \big) \, \partial_{\lambda, \lambda} \Psi_0^* \\
& + 3 D_{2, 2} F \big( S_c, 0 \big) \, \big( \chi_k, \partial_{\lambda,\lambda} W^* \big) - 3 D_{2, 2} F_0 \big( S_c, 0 \big) \, \big( \chi_k, \partial_{\lambda,\lambda} W^* \big)\\
& + D_{2, 2, 2} F \big( S_c, 0 \big) \, \big( \chi_k, \chi_k, \chi_k \big) - D_{2, 2, 2} F_0 \big( S_c, 0 \big) \, \big( \chi_k, \chi_k, \chi_k \big), \chi_k \big\rangle_{L^2(\boD_{\ell_{c, k}})}.
\end{split}
\end{equation}
Here we have used~\eqref{eq:Psi-W-*},~\eqref{eq:D1-F},~\eqref{eq:der-lambda-Psi-W} and~\eqref{eq:D11-F} in order to simplify the previous formula, and we have set, as before,
$$
\partial_{\lambda, \lambda} \Psi_0^* := \partial_{\lambda, \lambda} {\Psi_0^\lambda}_{|(\ell_{c, k}, 0)}, \quad \partial_{\lambda, \lambda} W^* := {\partial_{\lambda, \lambda} W^\lambda}_{|(\ell_{c, k}, 0)}, \quad \text{ and } \quad \partial_{\lambda, \lambda,\lambda} W^* := {\partial_{\lambda, \lambda, \lambda} W^\lambda}_{|(\ell_{c, k}, 0)}.
$$
We next check from~\eqref{eq:D22-F-gen} that
$$
D_{2, 2, 2} F \big( \Psi_0^\lambda, W^\lambda \big) \big( h_2, l_2, m_2 \big) = 2 \text{Re} \big( h_2 \, \bar{l}_2 \big) \, m_2 + 2 \text{Re} \big( h_2 \, \bar{m}_2 \big) \, l_2 + 2 \text{Re} \big( l_2 \, \bar{m}_2 \big) \, h_2,
$$
so that
$$
D_{2, 2, 2} F \big( S_c, 0 \big) \big( \chi_k, \chi_k, \chi_k \big) = 6 \big| \chi_k \big|^2 \, \chi_k,.
$$
By~\eqref{eq:D22-F-gen} again, we also have
$$
D_{2, 2} F \big( S_c, 0 \big) \big( \chi_k, \partial_{\lambda, \lambda} W^* \big) = 2 \text{Re} \big( \chi_k \, \bar{S}_c \big) \, \partial_{\lambda, \lambda} W^* + 2 \text{Re} \big( \partial_{\lambda, \lambda} W^* \, \bar{S}_c \big) \, \chi_k + 2 \text{Re} \big( \bar{\chi}_k \, \partial_{\lambda, \lambda} W^* \big) \, S_c.
$$
Observing that
$$
\big\langle \boL_c^\boD \big( \partial_{\lambda, \lambda, \lambda} W^* \big), \chi_k \big\rangle_{L^2(\boD_{\ell_{c, k}})} = \big\langle \partial_{\lambda, \lambda, \lambda} W^*, \boL_c^\boD \big( \chi_k \big) \big\rangle_{L^2(\boD_{\ell_{c, k}})} = 0,
$$
and that
$$
\big\langle 3 D_{2, 2} F_0 \big( S_c, 0 \big) \, \big( \chi_k, \partial_{\lambda,\lambda} W^* \big) + D_{2, 2, 2} F_0 \big( S_c, 0 \big) \, \big( \chi_k, \chi_k, \chi_k \big), \chi_k \big\rangle_{L^2(\boD_{\ell_{c, k}})} = 0,
$$
by orthogonality of the Fourier modes in this scalar product, we can simplify~\eqref{iddd} as
\begin{equation}
\label{iddd2}
\begin{split}
\partial_{\lambda, \lambda,\lambda} J(\ell_{c, k}, 0) = 6 \int_{\boD_{\ell_{c, k}}} \Big( & \text{Re} \big( \partial_{\lambda, \lambda} \Psi_0^* \, \bar{S}_c \big) \, \big| \chi_k \big|^2 + 2 \text{Re} \big( \partial_{\lambda, \lambda} \Psi_0^* \, \bar{\chi}_k \big) \, \text{Re} \big( S_c \, \bar{\chi}_k \big) \\
& + \text{Re} \big( \partial_{\lambda, \lambda} W^* \, \bar{S}_c \big) \, \big| \chi_k \big|^2 + 2 \text{Re} \big( \partial_{\lambda, \lambda} W^* \, \bar{\chi}_k \big) \, \text{Re} \big( S_c \, \bar{\chi}_k \big) + \big| \chi_k \big|^4 \Big).
\end{split}
\end{equation}

\begin{step}
\label{I2}
Explicit computation of the function $\partial_{\lambda, \lambda} \Psi_0^*$.
\end{step}

Differentiating~\eqref{eq:proj-syst-0} twice with respect to the parameter $\lambda$, and using~\eqref{eq:Psi-W-*},~\eqref{eq:D1-F},~\eqref{eq:der-lambda-Psi-W},~\eqref{eq:D11-F} and~\eqref{eq:D22-F}, we check that the function $\partial_{\lambda, \lambda} \Psi_0^*$ is solution to the ordinary differential equation
$$
\boL_c \big( \partial_{\lambda, \lambda} \Psi_0^* \big) = - \Phi_c := - \Big( 2 \text{Re} \big( \chi_c \, \bar{S}_c \big) \, \chi_c + \big| \chi_c \big|^2 \, S_c \big).
$$
In order to solve this equation, we first derive from~\eqref{def:S_c} and~\eqref{def:chi-c} that
\begin{equation}
\label{def:Phi-c}
\Phi_c(x) = A_1 \, \frac{\sinh(\omega_c \, x)}{\cosh(\omega_c \, x)^3} + A_2 \, \frac{\sinh(\omega_c \, x)}{\cosh(\omega_c \, x)^5} + i \Big( \frac{B_1}{\cosh(\omega_c \, x)^2} + \frac{B_2}{\cosh(\omega_c \, x)^4} \Big),
\end{equation}
with
\begin{equation}
\label{def:A1-2-B1-2}
\begin{cases} A_1 := \sqrt{2} \big( 3 \omega_c \, \alpha_c^2 + \omega_c - c \, \alpha_c \big), & A_ 2 := - 3 \sqrt{2} \omega_c \, \alpha_c^2, \\
B_1:= - \frac{c}{\sqrt{2}} \big( \alpha_c^2 + 1 \big) + 2 \sqrt{2} \omega_c \, \alpha_c - \sqrt{2} c, & B_2 := \frac{c}{\sqrt{2}} \alpha_c^2 - 2 \sqrt{2} \omega_c \, \alpha_c. \end{cases}
\end{equation}
We next rely on the matrix decomposition of the operator $\boL_c$ in~\eqref{eq:dec-matrix-boL-c}. Identifying the function $\partial_{\lambda, \lambda} \Psi_0^* := U_1 + i U_2$ with the pair $U := (U_1, U_2)$, and arguing similarly for the function $\Phi_c$, we are led to the matrix equation
$$
\big( - \partial_x + B_c(x) + c \, J \big) \big( \partial_x U(x) + B_c(x) \, U(x) \big) = - \Phi_c(x).
$$
Note here that this equation is only available for $x \neq 0$ due to the singularity of the matrix $B_c$ at $x = 0$.

In order to solve this equation, we first compute all the solutions $V = (V_1, V_2)$ of the matrix equation
\begin{equation}
\label{eq:ODE-V}
- \partial_x V(x) + B_c(x) \, V(x) + c \, J \, V(x) = - \Phi_c(x),
\end{equation}
which is equivalent to the system
$$
\begin{cases} V_1'(x) - 2 \omega_c \, \tanh(\omega_c \, x) \, V_1(x) = A_1 \, \frac{\sinh(\omega_c \, x)}{\cosh(\omega_c \, x)^3} + A_2 \, \frac{\sinh(\omega_c \, x)}{\cosh(\omega_c \, x)^5}, \\ V_2'(x) + c \, V_1(x) + \frac{\omega_c}{\sinh(\omega_c \, x) \, \cosh(\omega_c \,x)} \, V_2(x) = \frac{B_1}{\cosh(\omega_c \, x)^2} + \frac{B_2}{\cosh(\omega_c \, x)^4}. \end{cases}
$$
For $\pm x > 0$, we check that all the solutions of this system write as
$$
V_1(x) = C_1^\pm \, \cosh(\omega_c \, x)^2 - \frac{A_1}{4 \omega_c \, \cosh(\omega_c \, x)^2} -\frac{A_2}{6 \omega_c \, \cosh(\omega_c \, x)^4},
$$
and
\begin{align*}
V_2(x) = & C_2^\pm \, \frac{\cosh(\omega_c \, x)}{\sinh(\omega_c \, x)} - \frac{c \, C_1^\pm \, \cosh(\omega_c \, x)^3}{2 \omega_c \, \sinh(\omega_c \, x)} - \Big( \frac{A_1 \, c}{4 \omega_c} + B_1 \Big) \, \frac{1}{2 \omega_c \, \sinh(\omega_c \, x) \, \cosh(\omega_c \, x)} \\
& - \Big( \frac{A_2 \, c}{6 \omega_c} + B_2 \Big) \, \frac{1}{4 \omega_c \, \sinh(\omega_c \, x) \, \cosh(\omega_c \, x)^3},
\end{align*}
for some real numbers $C_1^\pm$ and $C_2^\pm$.

Once~\eqref{eq:ODE-V} is solved, the pair $U$ must solve the equation
$$
\partial_x U(x) + B_c(x) \, U(x) = V(x),
$$
that is
\begin{equation}
\label{eq:ODE-U}
\begin{cases} U_1'(x) + 2 \omega_c \, \tanh(\omega_c \, x) \, U_1(x) - c\, U_2(x) = V_1(x), \\ U_2'(x) - \frac{\omega_c}{\sinh(\omega_c \, x) \, \cosh(\omega_c \,x)} \, U_2(x) = V_2(x). \end{cases}
\end{equation}
For $\pm x > 0$, we again compute all the solutions of the second equation in this system, which are given for further real numbers $D_2^\pm$ by
\begin{align*}
U_2(x) = & M_1 + \frac{ M_2}{\cosh(\omega_c \, x)^2} + D_2^\pm \tanh(\omega_c \, x) + C_2^\pm \Big( x \, \tanh(\omega_c \, x) - \frac{1}{\omega_c} \Big) \\
& - \frac{c \, C_1^\pm}{2 \omega_c} \Big( \frac{3 x}{2} \, \tanh(\omega_c \, x) + \frac{3}{2 \omega_c} \sinh(\omega_c \, x)^2 - \frac{1}{\omega_c} \cosh(\omega_c \, x)^2 \Big).
\end{align*}
Here we have set
\begin{equation}
\label{eq:a-b-c}
M_1 := \frac{1}{2 \omega_c^2} \Big( \frac{A_1 \, c}{4 \omega_c} + \frac{A_2 \, c}{6 \omega_c} + B_1 + B_2 \Big), \quad \text{ and } \quad M_2 := - \frac{1}{4 \omega_c^2} \Big( \frac{A_2 \, c}{6 \omega_c} + B_2 \Big).
\end{equation}

At this stage, we recall that the function $\partial_{\lambda, \lambda} \Psi_0^*$ satisfies the symmetry in~\eqref{eq:sym-S-c} and belongs to the space $Z_\sigma^{2, \infty}(\R)$, so that the function $U_2$ is bounded, even and of class $\boC^1$ on $\R$. This is enough to check that
$$
C_1^\pm = C_2^\pm = D_2^\pm = 0.
$$
In this case, all the solutions of the first equation in~\eqref{eq:ODE-U} write as
\begin{align*}
U_1(x) = & \frac{D_1^\pm}{\cosh(\omega_c \, x)^2} + \frac{L_1 \, x}{\cosh(\omega_c \, x)^2} + \frac{L_2 \, \sinh(\omega_c \, x)}{\cosh(\omega_c \, x)} + \frac{L_3 \, \sinh(\omega_c \, x)}{\cosh(\omega_c \, x)^3}, 
\end{align*}
for further real numbers $D_1^\pm$. Here we have set
\begin{equation}
\label{eq:d-e-f-c}
L_1 := \frac{c}{4 \omega_c^2} \Big( \frac{A_1 \, c}{4 \omega_c}+ B_1\Big) - \frac{A_1}{4 \omega_c}, \quad L_2 := \frac{c \, M_1}{2 \omega_c}, \quad \text{ and } \quad L_3 := - \frac{A_2}{6 \omega_c^2}.
\end{equation}
We finally benefit from the fact that the function $U_1$ is bounded, odd and of class $\boC^1$ on $\R$ to check that the numbers $D_1^\pm$ are equal to zero, and to conclude that
\begin{equation}
\label{eq:der-lamb-lamb-Psi_*}
\partial_{\lambda, \lambda} \Psi_0^*(x) = \frac{L_1 \, x}{\cosh(\omega_c \, x)^2} + \frac{L_2 \, \sinh(\omega_c \, x)}{\cosh(\omega_c \, x)} + \frac{L_3 \, \sinh(\omega_c \, x)}{\cosh(\omega_c \, x)^3} + i \Big( M_1 + \frac{ M_2}{\cosh(\omega_c \, x)^2} \Big), \quad \forall x \in \R.
\end{equation}

\begin{step}
\label{I3}
Control of the function $\partial_{\lambda, \lambda} W^*$.
\end{step}

Differentiating twice~\eqref{eq:proj-syst-Z} with respect to the parameter $\lambda$, and using again~\eqref{eq:Psi-W-*},~\eqref{eq:D1-F},~\eqref{eq:der-lambda-Psi-W}, \eqref{eq:D11-F} and~\eqref{eq:D22-F}, we check that the function $\partial_{\lambda, \lambda} W^*$ is solution to the equation
$$
\pi_k \Big( \boL_c^\boD \big( \partial_{\lambda,\lambda} W^* \big) + 4 \text{Re} \big( \chi_k \, \bar{S}_c \big) \, \chi_k + \big( 2 |\chi_k|^2 - |\chi_c|^2 \big) \, S_c - 2 \text{Re} \big( \chi_c \, \bar{S}_c \big) \, \chi_c \Big) = 0.
$$
Combining~\eqref{def:pi-k} with the fact that the function $\chi_k$ is in the kernel of the operator $\boL_c^\boD$ and that this operator is symmetric with respect to the $L^2$-scalar product, we have
$$
\pi_k \Big( \boL_c^\boD \big( \partial_{\lambda,\lambda} W^* \big) \Big) = \boL_c^\boD \big( \partial_{\lambda,\lambda} W^* \big).
$$
Hence we can derive from~\eqref{def:chi-k} and~\eqref{def:Phi-c} the equation
$$
\boL_c^\boD \big( \partial_{\lambda,\lambda} W^* \big) \big (x, y \big) = - \Phi_c(x) \, \cos \Big( \frac{2 \pi k y}{\ell_{c, k}} \Big).
$$
Note here that by construction, the function $\partial_{\lambda,\lambda} W^* = \partial_{\lambda,\lambda} Z^*$ is in $\{ \chi_k \}^\perp$, so that by Proposition~\ref{prop:inv-boT}, the function $\partial_{\lambda,\lambda} W^*$ is the unique solution of this equation in $H_s^2(\boD_\ell) \cap \{ \chi_k \}^\perp$. Using as above the natural decomposition of the operator $\boL_c^\boD$ in the Fourier sectors with respect to the variable $y$, this solution is of the form
\begin{equation}
\label{eq:lamb-lamb-W-*}
\partial_{\lambda,\lambda} W^*(x, y) = w(x) \, \cos \Big( \frac{2 \pi k y}{\ell_{c, k}} \Big),
\end{equation}
where $w$ is the unique solution in $H_{0, s}^2(\R)$ to the equation
\begin{equation}
\label{eq:w}
\boL_c \big( w \big) + 4 \lambda_c w = - \Phi_c.
\end{equation}
Note here that we have used the fact that $4 \pi^2 k^2/\ell_{c, k}^2 = 4 \lambda_c$ due to~\eqref{def:ell-c}.

In view of Lemmas~\ref{lem:unique-eigen} and~\ref{lem:neg-value} below, the quadratic form $\boQ_c$ corresponding to the operator $\boL_c + 4 \lambda_c$ satisfies
$$
\boQ_c \big( \psi \big) := \int_\R \Big( \big| \psi' \big|^2 -\text{Re} \big( i c \psi' \, \bar{\psi} \big) + \big( 4 \lambda_c - 1 + |S_c|^2 \big) \, \big| \psi \big|^2 + 2 \text{Re} \big( \psi \, \bar{S}_c \big)^2 \Big) \geq 3 \lambda_c \int_\R \big| \psi \big|^2,
$$
for any function $\psi \in H^1(\R)$. Combining this bound from below with the inequality
$$
\boQ_c \big( \psi \big) \geq \Big( 1 - \frac{c^2}{2} \Big) \int_\R \big| \psi' \big|^2 - \frac{3}{2} \int_\R \big| \psi \big|^2,
$$
is enough to check that the symmetric bilinear form associated to the quadratic form $\boQ_c$ is coercive on $H^1(\R)$. Since this bilinear form is continuous on this space, we infer from the Lax-Milgram theorem the existence of a unique function $w \in H^1(\R)$ solving~\eqref{eq:w}. By standard elliptic theory, this solution is actually in $H^2(\R)$ and, by uniqueness, it satisfies the symmetry property in~\eqref{eq:sym-S-c}. Hence we have constructed the unique function $w$ such that the function $\partial_{\lambda, \lambda} W^*$ writes as in~\eqref{eq:lamb-lamb-W-*}.

Note however that we are not able to compute explicitly the value of the function $w$. Thus, we need to estimate it precisely in order to control the terms depending on the function $\partial_{\lambda, \lambda} W^*$ in~\eqref{iddd2}. With this goal in mind, we now decompose the function $w$ into an explicit function, denoted by $w_2^0$ in the sequel, plus a remainder term, which we are able to bound suitably. This decomposition essentially follows from expanding the function $w$ in the limit $\omega_c \to 0$.

At a technical level, we first apply the change of variables $t = \omega_c \,x$ by setting
$$
v(t) := w \Big( \frac{t}{\omega_c} \Big), \quad \forall t \in \R,
$$
and rewrite~\eqref{eq:w} as the system
\begin{equation}
\label{eq:sys-v}
\begin{cases}
- \omega_c^2 \, \boL_- \boL_+(v_1) + 4 \lambda_c \, v_1 + c \, \omega_c \, \boL_-(v_2) = - \Phi_1, \\
- \omega_c^{2} \, \boL_+ \boL_-(v_2) + \big( 2 + 4 \lambda_c - 8 \omega_c^2 \big) \, v_2 - c \, \omega_c \, \boL_+(v_1) = - \Phi_2,
\end{cases}
\end{equation}
where we have set $v := v_1 + i \, v_2$, as well as
\begin{equation}
\label{def:Phi-1-2}
\Phi_1(t) + i \, \Phi_2(t) : = \Phi_c \Big( \frac{t}{\omega_c} \Big), \quad \forall t \in \R.
\end{equation}
The differential operators in~\eqref{eq:sys-v} are defined according to the formula
$$
\boL_\pm(v)(t) := v'(t) \pm 2 \tanh(t) \, v(t), \quad \forall t \in \R.
$$
They satisfy the identities
$$
\boL_- \boL_+(v)(t) = v''(t) + \frac{2}{\cosh(t)^2} v(t) - 4 \tanh(t)^2 \, v(t),
$$
and
$$
\boL_+ \boL_-(v)(t) = v''(t) + \frac{2}{\cosh(t)^2} v(t) - 4 v(t),
$$
which provide~\eqref{eq:sys-v} from~\eqref{eq:w}.

By the second equation in~\eqref{eq:sys-v}, we can express the function $\check{v}_1 := \boL_+(v_1)$ in terms of the functions $v_2$ and $\Phi_2$ as
\begin{equation}
\label{eq:check-v-1}
\check{v}_1 = \frac{1}{c \, \omega_c} \Big( \omega_c^2 \, \boH(v_2) + \big( 2 + 4 \lambda_c - 8 \omega_c^2 \big) \, v_2 + \Phi_2 \Big),
\end{equation}
where we have set $\boH := - \boL_+ \boL_-$. It is then natural to apply the operator $\boL_+$ to the first equation in~\eqref{eq:sys-v} in order to write it in terms of the function $\check{v}_1$. This leads to
$$
\omega_c^2 \, \boH \big( \check{v}_1 \big) + 4 \lambda_c \, \check{v}_1 - c \, \omega_c \, \boH \big( v_2 \big) = - \check{\Phi}_1,
$$
where we can check from~\eqref{def:Phi-c} and~\eqref{def:Phi-1-2} that
$$
\check{\Phi}_1(t) := \boL_+(\Phi_1)(t) = \frac{A_1 - 2 A_2}{\cosh(t)^4} + \frac{3 A_2}{\cosh(t)^6}.
$$
In view of~\eqref{eq:check-v-1}, we conclude that the function $v_2$ satisfies the fourth-order ordinary differential equation
\begin{equation}
\label{eq:v-2}
\omega_c^4 \, \boH^2 \big( v_2 \big) + \omega_c ^2 \, \big( 8 \lambda_c - 4 \omega_c^2 \big) \, \boH \big( v_2 \big) + 4 \lambda_c \big( 2 + 4 \lambda_c - 8 \omega_c^2 \big) \, v_2 = - \omega_c^2 \,\boH \big( \Phi_2 \big)(t) - 4 \lambda_c \, \Phi_2(t) - c \, \omega_c \, \check{\Phi}_1(t).
\end{equation}

At this stage, we can check that
\begin{align*}
\omega_c^2 \,\boH \big( \Phi_2 \big)(t) & + 4 \lambda_c \, \Phi_2(t) + c \, \omega_c \, \check{\Phi}_1(t) = \frac{1}{\cosh(t)^6} \Big( 3 c \, \omega_c \, A_2 + 18\omega_c^2 \, B_2 \Big) \\
& + \frac{1}{\cosh(t)^4} \Big( c \, \omega_c \, \big( A_1 - 2 A_2 \big) + 4 \omega_c^2 \, \big( B_1 - 3 B_2 \big) + 4 \lambda_c \, B_2 \Big) + \frac{4 \lambda_c \, B_1}{\cosh(t)^2}.
\end{align*}
Going back to~\eqref{def:A1-2-B1-2}, we can expand the numbers $A_1$, $A_2$, $B_1$ and $B_2$ in this formula as
\begin{align*}
& A_1 = \frac{4 \sqrt{2}}{\omega_c} \Big( 1 - 3 \omega_c^2 + \boO \big( \omega_c^4 \big) \Big), \quad A_2 = - \frac{6 \sqrt{2}}{\omega_c} \Big( 1 - 3 \omega_c^2 + \boO \big( \omega_c^4 \big) \Big), \\
& B_1 = - \frac{2}{\omega_c^2} \Big( 1 - \frac{9}{2} \omega_c^2 + \boO \big( \omega_c^4 \big) \Big), \quad B_2 = \frac{2}{\omega_c^2} \Big( 1 - 6 \omega_c^2 + \boO \big( \omega_c^4 \big) \Big),
\end{align*}
as $\omega_c \to 0$, while
$$
c = \sqrt{2} \Big( 1 - \omega_c^2 + \boO \big( \omega_c^4 \big) \Big), \quad \text{ and } \quad \lambda_c = \frac{3 \omega_c^4}{2} \Big( 1 + \omega_c^2 + \boO \big( \omega_c^4 \big) \Big).
$$
As a consequence of these asymptotics, we obtain
\begin{equation}
\label{eq:dev-Phi-1-2}
\omega_c^2 \,\boH \big( \Phi_2 \big)(t) + 4 \lambda_c \, \Phi_2(t) + c \, \omega_c \, \check{\Phi}_1(t) = - \omega_c^2 \Big( \frac{72}{\cosh(t)^6} - \frac{64}{\cosh(t)^4} + \frac{12}{\cosh(t)^2} \Big) + \boO \big( \omega_c^4 \big), \quad \forall t \in \R,
\end{equation}
and we now benefit from this first order expansion in order to find the main order term in the function $v_2$.

In view of~\eqref{eq:v-2}, we set
\begin{equation}
\label{def:v-2-0}
v_2^0(t) := \frac{\alpha_c}{\sqrt{2} \omega_c \, \cosh(t)^2}, \quad \forall t\in \R,
\end{equation}
and denote by $w_2^0(x) := v_2^0(\omega_c \, x)$ the corresponding function in the variable $x$. We then compute
$$
\boH^2 \big( v \big)(t) = v^{(4)}(t) + \Big( \frac{4}{\cosh(t)^2} - 8 \Big) \, v''(t) - \frac{8 \sinh(t)}{\cosh(t)^3} \, v'(t) + 8 \Big( 2 - \frac{1}{\cosh(t)^2} - \frac{1}{\cosh(t)^4} \Big) \, v(t),
$$
so that
\begin{equation}
\label{eq:comp-v-2-0}
\begin{split}
\omega_c^4 \, \boH^2 \big( v_2^0 \big)(t) + \omega_c ^2 \, \big( 8 \lambda_c - & 4 \omega_c^2 \big) \, \boH \big( v_2^0 \big)(t) + 4 \lambda_c \big( 2 + 4 \lambda_c - 8 \omega_c^2 \big) \, v_2^0(t) \\
= & \frac{\sqrt{2} \alpha_c \, \omega_c^3}{2} \Big( \frac{72}{\cosh(t)^6} - \frac{64}{\cosh(t)^4} + \frac{12}{\cosh(t)^2} \Big) + \frac{16 \sqrt{2} \alpha_c \, \lambda_c \, \omega_c}{\cosh(t)^4}\\
& + \frac{2 \sqrt{2} \alpha_c}{\omega_c \, \cosh(t)^2} \Big( 2 \lambda_c - 3 \omega_c^4 + 4 \lambda_c^2 - 8 \lambda_c \, \omega_c^2 \Big).
\end{split}
\end{equation}
Since
$$
\alpha_c \sim \frac{\sqrt{2}}{\omega_c},
$$
as $\omega_c \to 0$, the first term in the right-hand side of~\eqref{eq:comp-v-2-0} matches with the one in~\eqref{eq:dev-Phi-1-2}, and it moreover appears as the main order term in the right-hand side of~\eqref{eq:comp-v-2-0}. In view of~\eqref{eq:v-2}, the function $v_2^0$ can therefore be seen as the main component of the function $v_2$ in the limit $\omega_c \to 0$.

Note that the choice of the factor $\alpha_c/(\sqrt{2} \omega_c)$ in the definition of the function $v_2^0$ is somewhat arbitrary in the sense that we could choose any factor of same order as $\omega_c \to 0$. This choice results from the formula
$$
3 c \, \omega_c \, A_2 + 18 \, B_2 \, \omega_c^2 = - 36 \sqrt{2} \omega_c^3 \, \alpha_c,
$$
which guarantees that
\begin{equation}
\label{eq:v-2-v-2-0}
\omega_c^4 \, \boH^2 \big( v_2 - v_2^0 \big) + \omega_c ^2 \, \big( 8 \lambda_c - 4 \omega_c^2 \big) \, \boH \big( v_2 - v_2^0 \big) + 4 \lambda_c \big( 2 + 4 \lambda_c - 8 \omega_c^2 \big) \, \big( v_2 - v_2^0 \big) = r_1(t).
\end{equation}
Here we have set
\begin{equation}
\label{def:r}
r_1(t) : = \frac{C_1}{\cosh(t)^2} + \frac{C_2}{\cosh(t)^4},
\end{equation}
with
$$
C_1 := - 4 \lambda_c \, B_1 - \frac{2 \sqrt{2} \alpha_c \, \lambda_c}{\omega_c} \big( 2 + 4 \lambda_c - 8 \omega_c^2 \big),
$$
and
$$
C_2 := 16 \sqrt{2} \alpha_c \, \omega_c \big( 2 \omega_c^2 - \lambda_c \big) - c \, \omega_c \big( A_1- 2 A_2 \big) - 4 \omega_c^2 \big( B_1 - 3 B_2 \big) - 4 \lambda_c \, B_2.
$$
The main advantage of our choice for the function $v_2^0$ lies in the fact that~\eqref{eq:v-2-v-2-0} does not contain any term depending on the function $1/\cosh^6$, which simplifies the computations in the sequel.

In order to control correctly the third order derivative $\partial_{\lambda, \lambda,\lambda} J(\ell_{c, k}, 0)$, we now estimate the difference $v_2 - v_2^0$. Recall here that the function $v_2$ is in $H^2(\R)$. So is the difference $v_2 - v_2^0$, and as a consequence, we derive from~\eqref{eq:v-2-v-2-0} and the self-adjointness of the operator $\boH$ that
\begin{equation}
\label{eq:cont-v-2-v-2-0}
\begin{split}
\int_\R r_1 \, \big( v_2 - v_2^0 \big) = & \int_\R \big( \omega_c^2 \, \boH \big( v_2 - v_2^0 \big) + \big( 4 \lambda_c - 2 \omega_c^2 \big) \, \big( v_2 - v_2^0 \big) \Big)^2 \\
& + \Big( 4 \lambda_c \big( 2 + 4 \lambda_c - 8 \omega_c^2 \big) - \big( 4 \lambda_c - 2 \omega_c^2 \big)^2 \Big) \int_\R \big( v_2 - v_2^0 \big)^2.
\end{split}
\end{equation}
By definition of the operator $\boH = - \boL_+ \boL_-$, we then observe that
\begin{align*}
\int_\R \boH(w) \, w = & \int_\R \Big( w'(t)^2 - \frac{2}{\cosh(t)^2} \, w(t)^2 + 4 w(t)^2 \Big) \, dt \\
= & \int_\R \Big( \big( w'(t) + \tanh(t) \, w(t) \big)^2 + 3 w(t)^2 \Big) \,dt \geq 3 \int_\R w^2, 
\end{align*}
for any function $w \in H^1(\R)$. We infer from this inequality that
$$
\int_\R \Big( \omega_c^2 \, \boH \big( v_2 - v_2^0 \big) + \big( 4 \lambda_c - 2 \omega_c^2 \big) \, \big( v_2 - v_2^0 \big) \Big) \, \big( v_2 - v_2^0 \big) \geq \big( 4 \lambda_c + \omega_c^2 \big) \, \int_\R \big( v_2 - v_2^0 \big)^2, 
$$
so that, by the Cauchy-Schwarz inequality,
$$
\int_\R \big( \omega_c^2 \, \boH \big( v_2 - v_2^0 \big) + \big( 4 \lambda_c - 2 \omega_c^2 \big) \, \big( v_2 - v_2^0 \big) \Big)^2 \geq \big( 4 \lambda_c + \omega_c^2 \big)^2 \, \int_\R \big( v_2 - v_2^0 \big)^2.
$$
Inserting this inequality in~\eqref{eq:cont-v-2-v-2-0}, observing that
\begin{equation}
\label{eq:lambda-c}
\lambda_c^2 + 2 \big( 1 - \omega_c^2 \big) \, \lambda_c - 3 \omega_c^4 = 0,
\end{equation}
and invoking again the Cauchy-Schwarz inequality, we obtain the bound on the difference $v_2 - v_2^0$ given by
\begin{equation}
\label{eq:cont-diff-v-2}
\int_\R \big( v_2 - v_2^0 \big)^2 \leq \frac{1}{(9 \omega_c^4 + 12 \lambda_c^2)^2} \int_\R r_1^2,
\end{equation}
and we are now in position to estimate the value of the derivative $\partial_{\lambda, \lambda,\lambda} J(\ell_{c, k}, 0)$ in~\eqref{iddd2}.

\begin{step}
\label{I4}
End of the proof.
\end{step}

In view of~\eqref{def:chi-k} and~\eqref{eq:lamb-lamb-W-*}, the derivative $\partial_{\lambda, \lambda,\lambda} J(\ell_{c, k}, 0)$ is given by
$$
\partial_{\lambda, \lambda,\lambda} J(\ell_{c, k}, 0) := \nu_c \, \ell_{c, k},
$$
with
\begin{equation}
\label{def:nu-c}
\nu_c := 6 \int_\R \text{Re} \big( \partial_{\lambda, \lambda} \Psi_0^* \, \bar{\Phi}_c \big) + 3 \int_\R \text{Re} \big( w \, \bar{\Phi}_c \big) + \frac{9}{2} \int_\R \big| \chi_c \big|^4.
\end{equation}
In particular, we derive from the formulae in~\eqref{def:Phi-c},~\eqref{eq:der-lamb-lamb-Psi_*} and~\eqref{def:chi-c}, and from the fact that $w$ is the unique solution in $H_{0, s}^2(\R)$ to~\eqref{eq:w} that the number $\nu_c$ only depends on the speed $c$. 

Going to~\eqref{def:chi-c}, we next compute explicitly the integral
\begin{equation}
\label{eq:int-chi-c-4}
\int_\R \big| \chi_c \big|^4 = \int_\R \bigg( \frac{\alpha_c^2 + 1}{\cosh(\omega_c \, x)^2} - \frac{\alpha_c^2}{\cosh(\omega_c \, x)^2} \bigg)^2 \, dx = \frac{1}{\omega_c} \Big( \frac{4}{35} \, \alpha_c^4 + \frac{8}{15} \, \alpha_c^2 + \frac{4}{3} \Big).
\end{equation}
Similarly, we derive from~\eqref{eq:der-lamb-lamb-Psi_*} that
\begin{align*}
\int_\R \text{Re} \big( \partial_{\lambda, \lambda} \Psi_0^* \, \bar{\Phi}_c \big) = \frac{1}{\omega_c} \bigg( & A_1 \, \Big( \frac{L_1}{3 \omega_c} + \frac{2}{3} L_2 + \frac{4}{15} L_3 \Big) + A_2 \, \Big( \frac{8 L_1}{45 \omega_c} + \frac{4}{15} L_2 + \frac{16}{105} L_3 \Big) \\
& + B_1 \, \Big( 2 M_1 + \frac{4}{3} M_2 \Big) + B_2 \, \Big( \frac{4}{3} M_1 + \frac{16}{15} M_2 \Big) \bigg).
\end{align*}
In view of~\eqref{eq:a-b-c} and~\eqref{eq:d-e-f-c}, we can simplify this expression as
\begin{align*}
\int_\R \text{Re} \big( \partial_{\lambda, \lambda} \Psi_0^* \, \bar{\Phi}_c \big) = \frac{1}{\omega_c} \bigg( & \frac{A_1^2}{8 \omega_c^4} \, \Big( 1 - \frac{8 \omega_c^2}{3} \Big) + \frac{A_1 \, A_2}{9 \omega_c^4} \, \Big( 1 - \frac{14 \omega_c^2}{5} \Big) + \frac{A_2^2}{45 \omega_c^4} \, \Big( 1 - \frac{22 \omega_c^2}{7} \Big) + \frac{B_1^2}{\omega_c^2} \\
& + \frac{4 B_1 \, B_2}{3 \omega_c^2} + \frac{2 B_2^2}{ 5 \omega_c^2} + \frac{c \, A_1 \, B_1}{2 \omega_c^4} + \frac{c \, A_1 \, B_2}{\omega_c^3} + \frac{2 c \, A_2 \, B_1}{9 \omega_c^3} + \frac{2 c \,A_2 \, B_2}{15 \omega_c^3} \bigg),
\end{align*}
and it then follows from the explicit formulae for the quantities $A_1$, $A_2$, $B_1$ and $B_2$ in~\eqref{def:A1-2-B1-2} that
\begin{align*}
\int_\R \text{Re} \big( \partial_{\lambda, \lambda} \Psi_0^* \, \bar{\Phi}_c \big) = & \alpha_c^4 \, \Big( \frac{1}{4 \omega_c^3} - \frac{6}{7 \omega_c} \Big) + c \, \alpha_c^3 \Big( - \frac{1}{2 \omega_c^4} + \frac{32}{15 \omega_c^2} \Big) \\
& + \alpha_c^2 \, \Big( \frac{1}{2 \omega_c^5} - \frac{37}{6 \omega_c^3} + \frac{52}{5 \omega_c} \Big) + c \, \alpha_c \, \Big( \frac{5}{2 \omega_c^4} - \frac{8}{\omega_c^2} \Big) + \frac{25}{4 \omega_c^3} - \frac{38}{3 \omega_c}.
\end{align*}
Combining with~\eqref{eq:int-chi-c-4}, we obtain
\begin{equation}
\label{eq:explicit-int}
\begin{split}
6 \int_\R \text{Re} \big( \partial_{\lambda, \lambda} \Psi_0^* \, \bar{\Phi}_c \big) + \frac{9}{2} \int_\R \big| \chi_c \big|^4 = & \alpha_c^4 \, \Big( \frac{3}{2 \omega_c^3} - \frac{162}{35 \omega_c} \Big) + c \, \alpha_c^3 \Big( - \frac{3}{\omega_c^4} + \frac{64}{5 \omega_c^2} \Big) \\
& + \alpha_c^2 \, \Big( \frac{3}{\omega_c^5} - \frac{37}{\omega_c^3} + \frac{324}{5 \omega_c} \Big) + c \, \alpha_c \, \Big( \frac{15}{\omega_c^4} - \frac{48}{\omega_c^2} \Big) + \frac{75}{2 \omega_c^3} - \frac{70}{\omega_c}.
\end{split}
\end{equation}

We next turn to the third integral in the right-hand side of~\eqref{def:nu-c}, which we rewrite as
$$
3 \int_\R \text{Re} \big( w \, \bar{\Phi}_c \big) = \frac{3}{\omega_c} \int_\R \big( v_1 \, \Phi_1 + v_2 \, \Phi_2 \big),
$$
by the change of variables $t = \omega_c \, x$. In order to write this integral with respect to the function $v_2$ only, we introduce the function
\begin{equation}
\label{def:tilde-Phi-1}
\tilde{\Phi}_1(t) := \frac{A_1}{4 \cosh(t)^2} + \frac{A_2}{6 \cosh(t)^4},
\end{equation}
and observe that
$$
\int_\R \check{v}_1 \, \tilde{\Phi}_1 = \int_\R \Big( v_1'(t) + 2 \tanh(t) \, v_1(t) \Big) \, \Big( \frac{A_1}{4 \cosh(t)^2} + \frac{A_2}{6 \cosh(t)^4} \Big) \, dt = \int_\R v_1 \, \Phi_1,
$$
by integrating by parts. We next use the expression for the function $\check{v}_1$ in~\eqref{eq:check-v-1} and the self-adjointness of the operator $\boH$ so as to obtain
$$
3 \int_\R \text{Re} \big( w \, \bar{\Phi}_c \big) = \frac{3}{c \, \omega_c^2} \int_\R \Big( \tilde{\Phi}_1 \, \Phi_2 + v_2^0 \, r_2 + \big( v_2 - v_2^0 \big) \, r_2 \Big),
$$
with
\begin{equation}
\label{def:r-2}
r_2 := \omega_c^2 \, \boH \big( \tilde{\Phi}_1 \big) + \big( 2 + 4 \lambda_c - 8 \omega_c^2 \big) \, \tilde{\Phi}_1 + c \, \omega_c \, \Phi_2.
\end{equation}
Applying the Cauchy-Schwarz inequality and using~\eqref{eq:cont-diff-v-2}, we conclude that
\begin{equation}
\label{eq:int-below}
3 \int_\R \text{Re} \big( w \, \bar{\Phi}_c \big) \geq \frac{3}{c \, \omega_c^2} \int_\R \Big( \tilde{\Phi}_1 \, \Phi_2 + v_2^0 \, r_2 \Big) - \frac{1}{c \, \omega_c^2 (3 \omega_c^4 + 4 \lambda_c^2)} \, \big\| r_1 \big\|_{L^2(\R)} \, \big\| r_2 \big\|_{L^2(\R)}.
\end{equation}
Again we can compute explicitly the first integral in the right-hand side of this inequality. We indeed deduce from~\eqref{def:Phi-c},~\eqref{def:Phi-1-2} and~\eqref{def:tilde-Phi-1} that
$$
\frac{3}{c \, \omega_c^2} \int_\R \tilde{\Phi}_1 \, \Phi_2 = \frac{1}{c \, \omega_c^2} \Big( A_1 \, B_1 + \frac{4}{5} A_1 \, B_2 + \frac{8}{15} A_2 \, B_1 + \frac{16}{35} A_2 \, B_2 \Big), 
$$
so that, by~\eqref{def:A1-2-B1-2},
\begin{equation}
\label{eq:extra-int-1}
\frac{3}{c \, \omega_c^2} \int_\R \tilde{\Phi}_1 \, \Phi_2 = - \frac{13}{35 \, \omega_c} \alpha_c^4 + \alpha_c^3 \, \Big( \frac{2}{5 c \, \omega_c^2} + \frac{24}{35 c} \Big) - \frac{26}{5 \omega_c} \alpha_c^2 + \alpha_c \, \Big( \frac{6}{c \, \omega_c^2} - \frac{56}{5 \, c} \Big) - \frac{3}{\omega_c}.
\end{equation}
Concerning the integral depending on the function $r_2$, we first deduce from~\eqref{def:r-2} that
$$
r_2(t) = \frac{D_1}{\cosh(t)^2} + \frac{D_2}{\cosh(t)^4} + \frac{3 \omega_c^2 \, A_2}{\cosh(t)^6}, \quad \forall t \in \R,
$$
with
$$
D_1 := c \, \omega_c \, B_1 + A_1 \, \Big( \frac{1}{2} + \lambda_c - 2 \omega_c^2 \Big), \quad \text{ and } \quad D_2 := c \, \omega_c \, B_2 + \omega_c^2 \big( A_1 - 2 A_2 \big) + \frac{A_2}{3} \Big( 1 + 2 \lambda_c - 4\omega_c^2 \Big).
$$
In view of~\eqref{def:v-2-0}, we infer that
$$
\frac{3}{c \, \omega_c^2} \int_\R v_2^0 \, r_2 = \frac{\alpha_c}{\sqrt{2} c \, \omega_c^3} \Big( \frac{2 A_1}{5} \big( 5 + 10 \lambda_c - 12 \omega_c^2 \big) + \frac{16 A_2}{15} \Big( 1 + 2 \lambda_c - \frac{16}{7} \omega_c^2 \Big) + 4 c \, \omega_c \, B_1 + \frac{16}{5} c \, \omega_c \, B_2 \Big),
$$
so that, by~\eqref{def:A1-2-B1-2},
\begin{equation}
\label{eq:extra-int-2}
\frac{3}{c \, \omega_c^2} \int_\R v_2^0 \, r_2 = \frac{28}{5 \omega_c} \, \alpha_c^4 + \alpha_c^3 \, \Big( - \frac{86}{5 c \, \omega_c^2} + \frac{1348}{35 c} \Big) + \alpha_c^2 \Big( \frac{6}{\omega_c^3} - \frac{48}{5 \omega_c} \Big) + \alpha_c \, \Big( - \frac{18}{c \, \omega_c^2} + \frac{196}{5 \, c} \Big).
\end{equation}
Collecting~\eqref{def:nu-c},~\eqref{eq:explicit-int},~\eqref{eq:extra-int-1} and~\eqref{eq:extra-int-2}, we are led to
\begin{equation}
\label{eq:nu-c-low-1}
\nu_c \geq \nu_c^1 - \frac{1}{c \, \omega_c^2 (3 \omega_c^4 + 4 \lambda_c^2)} \, \big\| r_1 \big\|_{L^2(\R)} \, \big\| r_2 \big\|_{L^2(\R)},
\end{equation}
with
\begin{equation}
\label{def:nu-c-1}
\begin{split}
\nu_c^1 := & \alpha_c^4 \, \Big( \frac{3}{2 \omega_c^3} + \frac{3}{5 \omega_c} \Big) + \alpha_c^3 \, \Big( - \frac{6}{c \, \omega_c^4} + \frac{104}{5 c \, \omega_c^2} - \frac{12}{c} \Big) + \alpha_c^2 \, \Big( \frac{3}{\omega_c^5} - \frac{31}{\omega_c^3} + \frac{50}{\omega_c} \Big) \\
& + \alpha_c \, \Big( \frac{30}{c \, \omega_c^4} - \frac{168}{c \, \omega_c^2} + \frac{220}{c} \Big) + \frac{75}{2 \omega_c^3} - \frac{73}{\omega_c}.
\end{split}
\end{equation}

Recall at this stage that the number $\alpha_c$ is given by
$$
\alpha_c = \frac{1}{c \omega_c} \Big( 1 - 4 \omega_c^2 + \sqrt{1 - 2 \omega_c^2 + 4 \omega_c^4} \Big),
$$
so that it is not so easy to control it simply with respect to the number $\omega_c$. This is the reason why we now express the number $\nu_c^1$ in terms of the numbers $\lambda_c$ and $\omega_c$. Note first that this is allowed by~\eqref{def:lambda-c}, which leads to the identity
\begin{equation}
\label{eq:alpha-on-c}
\frac{\alpha_c}{c} = \frac{3 \omega_c \, ( 2 - 4 \omega_c^2)}{c^2 \, ( \sqrt{1 - 2 \omega_c^2 + 4 \omega_c^4} - 1 + 4 \omega_c^2)} = \frac{3 \omega_c}{\lambda_c + 3 \omega_c^2}.
\end{equation}
In view of~\eqref{eq:lambda-c}, we also have
\begin{equation}
\label{eq:c-carre}
c^2 \, \lambda_c = - \lambda_c^2 - 2 \omega_c^2 \, \lambda_c + 3 \omega_c^4 = \big( - \lambda_c + \omega_c^2 \big) \, \big( \lambda_c + 3 \omega_c^2 \big),
\end{equation}
so that
\begin{equation}
\label{eq:alpha-2}
\alpha_c^2 = \frac{9 c^2 \, \omega_c^2}{(\lambda_c + 3 \omega_c^2)^2} = \frac{9 \omega_c^2 \, (\omega_c^2 - \lambda_c)}{\lambda_c \, (\lambda_c + 3 \omega_c^2)}.
\end{equation}
As a further consequence of~\eqref{eq:c-carre}, we obtain
\begin{equation}
\label{ineq:key}
0 < \lambda_c < \omega^2, 
\end{equation}
so that we can now simply bound the number $\lambda_c$ with respect to the number $\omega_c$.

Thus, we combine~\eqref{eq:alpha-on-c} and~\eqref{eq:alpha-2} to rewrite~\eqref{def:nu-c-1} as 
\begin{align*}
\nu_c^1 = & \frac{1}{\lambda_c^2 \, \omega_c^3 \, (\lambda_c + 3 \omega_c^2)^2} \bigg( \lambda_c^4 \, \Big( - 73 \omega_c^2 + \frac{75}{2} \Big) + \lambda_c^3 \Big( - 228 \omega_c^4 + 63 \Big) \\
& + \lambda_c^2 \, \Big( \frac{3978}{5} \omega_c^6 - \frac{5283}{5} \omega_c^4 + 378 \omega_c^2 \Big) + \lambda_c \Big( \frac{4644}{5} \omega_c^8 - \frac{2592}{5} \omega_c^6 - 81 \omega_c^4 \Big) + \frac{243}{5} \omega_c^{10} + \frac{243}{2} \omega_c^8 \bigg).
\end{align*}
In view of~\eqref{eq:lambda-c}, we have
$$
\frac{243}{2} \omega_c^8 = \frac{81}{2} \omega_c^4 \, \lambda_c^2 + 81 \omega_c^4 \, \lambda_c - 81 \omega_c^6 \, \lambda_c, \quad \text{ and } \quad \frac{243}{5} \omega_c^{10} = \frac{81}{5} \omega_c^6 \, \lambda_c^2 + \frac{162}{5} \omega_c^6 \, \lambda_c - \frac{162}{5} \omega_c^8 \, \lambda_c,
$$
so that
\begin{align*}
\nu_c^1 = \frac{1}{\lambda_c \, \omega_c^3 \, (\lambda_c + 3 \omega_c^2)^2} \bigg( & \lambda_c^3 \, \Big( - 73 \omega_c^2 + \frac{75}{2} \Big) + \lambda_c^2 \Big( - 228 \omega_c^4 + 63 \Big) \\
& + \lambda_c \, \Big( \frac{4059}{5} \omega_c^6 - \frac{10161}{10} \omega_c^4 + 378 \omega_c^2 \Big) + \frac{4482}{5} \omega_c^8 - 567 \omega_c^6 \bigg).
\end{align*}
Similarly, it follows from the identities
$$
567 \omega_c^6 = 189 \omega_c^2 \, \lambda_c^2 + 378 \omega_c^2 \, \lambda_c - 378 \omega_c^4 \, \lambda_c, \quad \text{ and } \quad 63 \lambda_c^2 = - \frac{63}{2} \lambda_c^3 + 63 \omega_c^2 \, \lambda_c^2 + \frac{189}{2} \omega_c^4 \, \lambda_c,
$$
that
\begin{align*}
\nu_c^1 = \frac{1}{\lambda_c \, \omega_c^3 \, (\lambda_c + 3 \omega_c^2)^2} \bigg( & \lambda_c^3 \, \Big( - 73 \omega_c^2 + 6 \Big) + \lambda_c^2 \Big( - 228 \omega_c^4 - 126 \omega_c^2 \Big) \\
& + \lambda_c \, \Big( \frac{4059}{5} \omega_c^6 - \frac{2718}{5} \omega_c^4 \Big) + \frac{4482}{5} \omega_c^8 \bigg).
\end{align*}
Making a repetitive use of~\eqref{eq:lambda-c} as above, we can drop the terms depending on $\lambda_c^3$, $\lambda_c^2 \, \omega_c^2$ and $\lambda_c \, \omega_c^4$ in the previous expression and reduce it to
$$
\nu_c^1 = \frac{1}{\lambda_c \, \omega_c^3 \, (\lambda_c + 3 \omega_c^2)^2} \Big( - 3 \lambda_c^4 - 4 \lambda_c^3 \, \omega_c^2 - \frac{366}{5} \lambda_c^2 \, \omega_c^4 + \frac{396}{5} \lambda_c \, \omega_c^6 + 81 \omega_c^8 \Big).
$$
We then infer from~\eqref{ineq:key} that
$$
\frac{396}{5} \lambda_c \, \omega_c^6 \geq 3 \lambda_c^4 + 3 \lambda_c^3 \, \omega_c^2 + \frac{366}{5} \lambda_c^2 \, \omega_c^4, \quad \text{ and } \quad \omega_c^8 \geq \lambda_c^3 \, \omega_c^2,
$$
and we conclude that
\begin{equation}
\label{eq:nu-c-1}
\nu_c^1 \geq \frac{80 \omega_c^5}{\lambda_c \, (\lambda_c + 3 \omega_c^2)^2}.
\end{equation}

We next turn to the computation of the $L^2$-norm of the function $r_1$. Going back to~\eqref{def:r}, we can combine~\eqref{def:A1-2-B1-2} with~\eqref{eq:alpha-on-c} and~\eqref{eq:alpha-2} to check that
$$
C_1 = \frac{12 \sqrt{2} c \, \lambda_c \, (\omega_c^2 - \lambda_c)}{\lambda_c + 3 \omega_c^2},
$$
and
$$
C_2 = - \frac{4 \sqrt{2} c \, \lambda_c \, \omega_c^2}{\lambda_c + 3 \omega_c^2}.
$$
In view of~\eqref{eq:c-carre}, we can then compute
$$
\big\| r_1 \big\|_{L^2(\R)}^2 = \frac{4}{3} C_1^2 + \frac{32}{15} C_1 \, C_2 + \frac{32}{35} C_2^2 = \frac{128 \lambda_c \, (\omega_c^2 - \lambda_c)}{35 (\lambda_c + 3 \omega_c^2)} \Big( 57 \omega_c^4 - 154 \lambda_c \, \omega_c^2 + 105 \lambda_c^2 \Big).
$$
Using the inequality $105 \lambda_c^2 \leq 154 \lambda_c \, \omega_c^2$, which follows from~\eqref{ineq:key}, and then~\eqref{eq:c-carre}, we are led to
\begin{equation}
\label{eq:estim-r-1}
\big\| r_1 \big\|_{L^2(\R)}^2 \leq \frac{7296 \lambda_c \, \omega_c^4 \, (\omega_c^2 - \lambda_c)}{35 (\lambda_c + 3 \omega_c^2)} = \frac{7296 c^2 \, \lambda_c^2 \, \omega_c^4}{35 (\lambda_c + 3 \omega_c^2)^2}.
\end{equation}

We argue similarly for the function $r_2$. We first check that
$$
D_1 = \frac{9 \sqrt{2} \omega_c \, (\lambda_c - \omega_c^2)^2 \, (\lambda_c - 3 \omega_c^2)}{2 \lambda_c\, (\lambda_c + 3 \omega_c^2)}, \quad D_2 = \frac{4 \sqrt{2} (7 \lambda_c^2 \, \omega_c^3 - 24 \, \lambda_c \, \omega_c^5 + 18 \, \omega_c^7)}{\lambda_c \, (\lambda_c +3 \omega_c^2)},
$$
and
$$
\omega_c^2 \, A_2 = \frac{27 \sqrt{2} \omega_c^5 \, (\lambda_c - \omega_c^2)}{\lambda_c \, (\lambda_c + 3 \omega_c^2)}.
$$
We next compute
\begin{align*}
\big\| r_2 \big\|_{L^2(\R)}^2 = & \frac{4}{3} D_1^2 + \frac{32}{15} D_1 \, D_2 + \frac{32}{35} \big( D_2^2 + 6 \omega_c^2 \, A_2 \, D_1 \big) + \frac{512}{105} \omega_c^2 \, A_2 \, D_2 + \frac{512}{77} \omega_c^4 \, A_2^2 \\
= & \frac{\omega_c^2}{\lambda_c^2 \, (\lambda_c + 3 \omega_c^2)^2} \Big( 54 \lambda_c^6 - \frac{12}{5} \lambda_c^5 \, \omega_c^2 + \frac{2390}{7} \lambda_c^4 \, \omega_c^4 - \frac{6936}{35} \lambda_c^3 \, \omega_c^6 + \frac{39978}{385} \lambda_c^2 \, \omega_c^8 \\
& - \frac{45252}{55} \lambda_c \, \omega_c^{10} + \frac{42606}{77} \omega_c^{12} \Big).
\end{align*}
As before, we can apply~\eqref{ineq:key} to obtain
$$
54 \lambda_c^6 + \frac{2390}{7} \lambda_c^4 \, \omega_c^4 + \frac{39978}{385} \lambda_c^2 \, \omega_c^8 \leq \frac{45252}{55} \lambda_c \, \omega_c^{10},
$$
so that
$$
\big\| r_2 \big\|_{L^2(\R)}^2 \leq \frac{42606 \omega_c^{14}}{77 \lambda_c^2 \, (\lambda_c + 3 \omega_c^2)^2}.
$$
Combining with~\eqref{eq:estim-r-1}, we have
$$
\frac{1}{c \, \omega_c^2 (3 \omega_c^4 + 4 \lambda_c^2)} \, \big\| r_1 \big\|_{L^2(\R)} \, \big\| r_2 \big\|_{L^2(\R)} \leq \frac{144}{7} \sqrt{\frac{14991}{55}} \frac{\omega_c^7}{(4 \lambda_c^2 + 3 \omega_c^4) \, (\lambda_c + 3 \omega_c^2)^2}.
$$
Using the Young inequality
$$
4 \sqrt{3} \lambda_c \, \omega_c^2 \leq 4 \lambda_c^2 + 3 \omega_c^4,
$$
we conclude that
$$
\frac{1}{c \, \omega_c^2 (3 \omega_c^4 + 4 \lambda_c^2)} \, \big\| r_1 \big\|_{L^2(\R)} \, \big\| r_2 \big\|_{L^2(\R)} \leq \frac{36}{7} \sqrt{\frac{4997}{55}} \frac{\omega_c^5}{\lambda_c \, (\lambda_c + 3 \omega_c^2)^2},
$$
so that by~\eqref{eq:nu-c-low-1} and~\eqref{eq:nu-c-1},
$$
\nu_c \geq 4 \Big( 20 - \frac{9}{7} \sqrt{\frac{4997}{55}} \Big) \frac{\omega_c^5}{\lambda_c \, (\lambda_c + 3 \omega_c^2)^2}.
$$
Since
$$
\frac{9}{7} \sqrt{\frac{4997}{55}} \leq \frac{90}{7} < 20,
$$
this is sufficient to establish that the number $\nu_c$ is positive and to complete the proof of Lemma~\ref{lem:diff-J}. \qed

\appendix
\section{Spectral properties of the linearized operator $\boL_c$}
\label{sec:spectral}

In this appendix, we gather spectral properties of the linearized operator $\boL_c$, which are useful for our construction of solitonic travelling waves. Recall first that this operator is given by
$$
\boL_c(U) = - i c U' - U'' - U \big( 1 - |S_c|^2 \big) + 2 \text{Re} \big( U \, \bar{S}_c \big) S_c,
$$
in view of its definition in~\eqref{eq:L-c}. As a consequence, it is naturally well-defined from $H^2(\R, \C)$ to $L^2(\R, \C)$, and we can study it as an unbounded operator on $L^2(\R, \C)$ with dense domain.

Note that such an analysis is actually restrictive. There indeed exist perturbations $S_c + U$ of the dark soliton $S_c$ with finite energy such that the functions $U$ do not even tend to $0$ at infinity, typically the functions $U = (e^{i \theta} - 1) \, S_c$ for $\theta$ small enough. We refer to~\cite{GravSme1} for a more general spectral analysis of the operator $\boL_c$ in the specific case $c = 0$.

This restriction is however well suited to our main motivation, since we analyze the spectral properties of the operator $\boL_c$ in order to understand the non-zero Fourier modes (with respect to the transverse variable $y$) of the two-dimensional linearized operator around the function $S_c$. Due to the Poincar\'e-Wirtinger inequality, the Fourier coefficients of the functions $U$ in these modes are in $L^2(\R, \C)$, so that it is natural to analyze the operator $\boL_c$ as an unbounded operator on this space.

We first establish that the operator $\boL_c$ is self-adjoint on $L^2(\R, \C)$ and that it has a unique negative eigenvalue.

\begin{lemma}
\label{lem:unique-eigen}
Let $c \in (- \sqrt{2}, \sqrt{2})$, with $c \neq 0$. The operator $\boL_c$ is self-adjoint on $L^2(\R, \C)$, with domain $H^2(\R, \C)$, and its essential spectrum is equal to $[0, + \infty)$. Moreover it owns at most one negative eigenvalue (of multiplicity one).
\end{lemma}

\begin{proof}
We first claim that we can restrict our analysis to the case $c \in (0, \sqrt{2})$. Indeed we infer from the identity $S_{- c} = \bar{S}_c$ that the operator $\boL_{- c}$ writes as
$$
\boL_{- c}(U) = i c U' - U''- U \big( 1 - |S_c|^2 \big) + 2 \text{Re} \big( U \, S_c \big) \bar{S}_c = \overline{\boL_c(\bar{U})}.
$$
As a consequence, the statements in Lemma~\ref{lem:unique-eigen} will hold for $c \in (-\sqrt{2}, 0)$, when they will have been proven for $c \in (0, \sqrt{2})$. In the sequel of this proof, we therefore assume that $c \in (0, \sqrt{2})$.

In order to establish the self-adjointness of the operator $\boL_c$ on $L^2(\R, \C)$, we recall that the domain of its adjoint $\boL_c^*$ is defined by
$$
\boD(\boL_c^*) := \Big\{ u \in L^2(\R, \C) : \exists C \geq 0 \text{ s.t. } \big| \langle u, \boL_c(v) \rangle_{L^2(\R)} \big| \leq C \, \| v \|_{L^2(\R)}, \, \forall v \in H^2(\R, \C) \Big\}.
$$
Integrating by parts is enough to check that $H^2(\R, \C)$ is a subspace of $\boD(\boL_c^*)$. Conversely, when $u$ is in $\boD(\boL_c^*)$, we derive from the boundedness of the dark soliton $S_c$ that
\begin{equation}
\label{eq:dom-L-c}
\bigg| \int_\R \text{Re} \big( u \, (- \bar{v}'' + i c \bar{v}') \big) \bigg| \leq C \, \| v \|_{L^2(\R)}, \quad \forall v \in H^2(\R, \C).
\end{equation}
Here as in the sequel, the notation $C$ refers to some non-negative number, possibly changing from line to line, and possibly depending on the speed $c$ and on the $L^2$-norm of the function $u$. Given a smooth compactly supported function $w \in \boC_c^\infty(\R, \C)$, we can check that the function $v$ given by
$$
v(x) = e^{- \frac{i c x}{2}} \, w(x), \quad \forall x \in \R,
$$
belongs to $H^2(\R, \C)$. Moreover, it satisfies
$$
v''(x) + i c v'(x) = e^\frac{- i c x}{2} w''(x) +\frac{c^2}{4} v(x).
$$
Setting $\tilde{u}(x) = e^{i c x/2} \, u(x)$, we infer from~\eqref{eq:dom-L-c} that
$$
\bigg| - \int_\R \text{Re} \big( \tilde{u}(x) \, \bar{w}''(x) \big) \, dx \bigg| \leq C \, \| w \|_{L^2(\R)}.
$$
Hence it follows from the Riesz theorem that the second-order derivative $\tilde{u}''$ (in the distribution sense) actually belongs to $L^2(\R, \C)$. This is enough to guarantee that the function $\tilde{u}$ is in $H^2(\R, \C)$, so as the function $u$. We conclude that the domain of the adjoint $\boL_c^*$ is equal to $H^2(\R, \C)$. Integrating by parts is then sufficient to check that $\boL_c$ is a symmetric operator, and as a consequence, a self-adjoint operator on $L^2(\R, \C)$.

This property ensures that the spectrum of the operator $\boL_c$ is real. We now check that this operator has at most one negative eigenvalue. This claim follows from the minimizing nature of the dark soliton $S_c$ (see e.g.~\cite[Theorem 2]{BetGrSa2}). This function is known to be a minimizer of the energy $E$ under the constraint that the momentum $p$ is fixed to the value
\begin{equation}
\label{eq:momentum-S-c}
\gop(c) := p(S_c) = \frac{\pi}{2} - \arctan \Big( \frac{c}{\sqrt{2 - c^2}} \Big) - \frac{c}{2} \, \sqrt{2 - c^2}.
\end{equation}
Given any function $u \in H_\text{loc}^1(\R)$ such that $E(u) < 2 \sqrt{2}/3$, the momentum $p$ in this claim is defined by the expression
$$
p(u) := \frac{1}{2} \int_\R \big( 1 - \rho^2 \big) \, \varphi',
$$
where we have set $u := \rho e^{i \varphi}$. This quantity is well-defined when $E(u) < 2 \sqrt{2}/3$, since under this condition, the function $u$ cannot vanish on $\R$ (see e.g.~\cite[Lemma 1]{BetGrSa2}). In particular the momentum $p(S_c)$ is well-defined due to the property that
\begin{equation}
\label{eq:energy-S-c}
E(S_c) = \frac{(2 - c^2)^\frac{3}{2}}{3} < \frac{2 \sqrt{2}}{3},
\end{equation}
by~\cite[Proposition 1]{BetGrSa2}.

Consider then a function $v \in \boC_c^\infty(\R, \C)$ such that
\begin{equation}
\label{cond:dP-S-c}
\int_\R \text{Re} \big( i S_c' \, \bar{v} \big) = 0,
\end{equation}
and set $v_t := S_c + t v$. By continuity of the energy $E$ on the affine space $S_c + H^1(\R)$, the energy $E(v_t)$ is strictly less than $2 \sqrt{2}/3$ for $t$ small enough. As a consequence, the momentum $p(v_t)$ is well-defined by the expression
$$
p(v_t) = \frac{1}{2} \int_\R \big( 1 - \rho_t^2 \big) \, \varphi_t',
$$
where we have set $v_t = \rho_t e^{i \varphi_t}$. In view of~\eqref{def:S_c}, the dark soliton $S_c := \rho_c e^{i \varphi_c}$, as well as any of its phase function $\varphi_c$, have finite limits at infinity. Since the function $v$ has vanishing limit at infinity, we can choose the phase functions $\varphi_t$ and $\varphi_c$ so that they have the same limit for all $t$. Observing in addition that $- \rho_t^2 \, \varphi_t' = \text{Re}(i v_t' \, \bar{v}_t)$ and $- \rho_c^2 \, \varphi_c' = \text{Re}(S_c' \, \bar{S}_c)$, we can integrate by parts and invoke~\eqref{cond:dP-S-c} in order to compute
\begin{align*}
p(v_t) = &\frac{1}{2} \Big( \lim_{x \to + \infty} \varphi_c(x) - \lim_{x \to - \infty} \varphi_c(x) \Big) + \frac{1}{2} \int_\R \text{Re} \Big( i S_c' \, \bar{S}_c + 2 i t S_c' \, \bar{v} + i t^2 v' \bar{v} \Big) \\
= & p(S_c) + \frac{t^2}{2} \int_\R \text{Re} \big( i v' \, \bar{v} \big).
\end{align*}
Recall here that the momentum $p(S_c)$ is equal to the quantity $\gop(c)$ in~\eqref{eq:momentum-S-c}. The function $\gop$ is smooth on $(0, \sqrt{2})$, and its derivative is equal to
$$
\gop'(c) = - \sqrt{2 - c^2}.
$$
Therefore, the function $\gop$ is decreasing on $(0, \sqrt{2})$, and, given any number $t$ small enough, we can find a number $\goc(t)$, depending smoothly on $t$, such that
$$
\gop \big( \goc(t) \big) = p(S_c) + \frac{t^2}{2} \int_\R \text{Re} \big( i v' \, \bar{v} \big) = p(v_t).
$$
Differentiating this identity, we can also check that
\begin{equation}
\label{eq:c-val}
\goc(0) = c, \quad \goc'(0) = 0, \quad \text{ and } \quad \goc''(0) = - \frac{1}{\sqrt{2 - c^2}} \int_\R \text{Re} \big( i v' \, \bar{v} \big).
\end{equation}

Since $p(v_t) = \gop(\goc(t)) = p(S_{\goc(t)})$, we deduce from the minimizing nature of the dark solitons that
$$
E(v_t) \geq E(S_{\goc(t)}),
$$
for any $t$ small enough. As a consequence, the function $t \mapsto E(v_t) - E(S_{\goc(t)})$ achieves a local minimum equal to $0$ at $t = 0$. In view of~\eqref{eq:energy-S-c}, the function $t \mapsto E(S_{\goc(t)})$ is smooth, and we deduce from~\eqref{eq:energy-S-c} and~\eqref{eq:c-val} that
$$
\frac{d^2}{dt^2} \big( E(S_{\goc(t)}) \big)_{|t = 0} = -\frac{2 \, (1 - \goc(0)^2) \, \goc'(0)^{2}}{\sqrt{2 - \goc(0)^2}} - \goc(0) \, \goc''(0) \, \sqrt{2 - \goc(0)^2} = c \int_\R \text{Re} \big( i v' \, \bar{v} \big).
$$
On the other hand, we observe that
\begin{align*}
E(v_t) = & E(S_c) + t \int_\R \text{Re} \Big( v' \, \bar{S}_c' - \big( 1 - |S_c|^2 \big) \, v \, \bar{S}_c \Big) \\
& + \frac{t^2}{2} \int_\R \Big( |v'|^2 - \big( 1 - |S_c|^2 \big) \, |v|^2 + 2 \text{Re} \big( v \, \bar{S}_c \big)^2 \Big) + \boO(t^3),
\end{align*}
as $t \to 0$. Hence it results from the minimality of the function $t \mapsto E(v_t) - E(S_{\goc(t)})$ at $t = 0$ that
$$
\int_\R \Big( |v'|^2 - c \text{Re} \big( i v' \, \bar{v} \big) - \big( 1 - |S_c|^2 \big) \, |v|^2 + 2 \text{Re} \big( v \, \bar{S}_c \big)^2 \Big) \geq 0.
$$
Integrating by parts leads to
\begin{equation}
\label{eq:positive-L-c}
\langle \boL_c(v), v \rangle_{L^2(\R)} \geq 0.
\end{equation}

Note that this inequality remains for any function $v \in H^2(\R, \C)$, which satisfies the condition in~\eqref{cond:dP-S-c}. Consider indeed a sequence of functions $v_n \in \boC_c^\infty(\R, \C)$ with limit $v$ in $H^2(\R, \C)$. Given a function $\chi_c \in \boC_c^\infty(\R, \C)$ such that $\langle i S_c', \chi_c \rangle_{L^2(\R)} = 1$, the smooth, compactly supported functions
$$
w_n := v_n - \frac{\langle i S_c', v_n \rangle_{L^2(\R)}}{\langle i S_c', \chi_c \rangle_{L^2(\R)}} \chi_c,
$$
satisfy the condition in~\eqref{cond:dP-S-c}, so that
$$
\langle \boL_c(w_n), w_n \rangle_{L^2(\R)} \geq 0.
$$
Since $w_n \to v$ in $H^2(\R, \C)$ by condition~\eqref{cond:dP-S-c}, taking the limit $n \to \infty$ in the previous inequality provides~\eqref{eq:positive-L-c} for the function $v$.

Now, assume for the sake of a contradiction that the operator $\boL_c$ has two negative eigenvalues, or one negative eigenvalue with multiplicity larger than two. Then, we can find negative numbers $\mu_1$ and $\mu_2$, and two orthonormal functions $\chi_1$ and $\chi_2$ in $H^2(\R, \C)$ such that $\boL_c(\chi_j) = \mu_j \, \chi_j$ for $j = 1, 2$. Moreover, we can find numbers $a$ and $b$ (non simultaneously vanishing) such that the function $v = a \chi_1 + b \chi_2$ satisfies the condition in~\eqref{cond:dP-S-c}. This gives
$$
0 \leq \langle \boL_c(v), v \rangle_{L^2(\R)} = \mu_1 \, a^2 + \mu_2 \, b^2 < 0,
$$
which is absurd. In conclusion, the operator $\boL_c$ has at most one negative eigenvalue (with multiplicity one).

We now turn to the essential spectrum of the operator $\boL_c$, which we determine by using the Weyl criterion. Consider first a real number $\lambda$ in the essential spectrum of $\boL_c$. There exist functions $u_n \in H^2(\R, \C)$, with unit norm $\| u_n \|_{L^2(\R)} = 1$, such that
$$
u_n \rightharpoonup 0 \text{ in } L^2(\R), \quad \text{ and } \quad \boL_c(u_n) - \lambda u_n \to 0 \text{ in } L^2(\R),
$$
as $n \to \infty$. Consider next the functions $v_n \in H^2(\R, \C)$ defined by
$$
v_n = u_n - \frac{\langle i S_c', u_n \rangle_{L^2(\R)}}{\| i S_c' \|_{L^2(\R)}^2} \, i S_c'.
$$
On the one hand, these functions satisfy the condition in~\eqref{cond:dP-S-c}, so that
$$
\lambda \| v_n \|_{L^2(\R)}^2 + \langle \boL_c(v_n) - \lambda v_n, v_n \rangle_{L^2(\R)} = \langle \boL_c(v_n), v_n \rangle_{L^2(\R)} \geq 0.
$$
On the other hand, we can check that
$$
\| v_n \|_{L^2(\R)} \to 1, \quad v_n \rightharpoonup 0 \text{ in } L^2(\R), \quad \text{ and } \quad \boL_c(v_n) - \lambda v_n \to 0 \text{ in } L^2(\R).
$$
In the limit $n \to \infty$, we obtain
$$
\lambda \geq 0,
$$
so that the essential spectrum of $\boL_c$ is in $[0, + \infty)$.

In order to prove the reverse inclusion, we first study the linearized operator at infinity $\boL_c^\infty$ given by
$$
\boL_c^\infty(U) := - i c U' - U'' + 2 \text{Re} \Big( U \, \Big( \sqrt{2} \omega_c + \frac{i c}{\sqrt{2}} \Big) \Big) \, \Big( \sqrt{2} \omega_c - \frac{i c}{\sqrt{2}} \Big).
$$
This operator is obtained by taking the limit $x \to + \infty$ of the dark soliton $S_c$. The operator derived from taking the limit $x \to - \infty$ is not exactly the same. This difference slightly complicates the computation of the essential spectrum of the operator $\boL_c$, since we cannot directly use the well-known relation between the essential spectrum of $\boL_c$ and the spectrum of $\boL_c^\infty$.

Given a real number $k$, we seek eigenfunctions $U$ of the operator with constant coefficients $\boL_c^\infty$ under the form
$$
U(x) = \alpha \, e^{i k x} + \bar{\beta} \, e^{- i kx}, \quad \forall x \in \R,
$$
for complex coefficients $\alpha$ and $\beta$. Inserting this ansatz into the definition of the operator $\boL_c^\infty(U)$, we obtain
\begin{align*}
\boL_c^\infty(U) = & \Big( \big( k^2 + c \, k + 1 \big) \, \alpha + \Big( 2 \omega_c^2 - \frac{c^2}{2} - 2 i \, c \, \omega_c \Big) \, \beta \Big) e^{i k x} \\
& + \Big( \big( k^2 - c \, k + 1 \big) \, \bar{\beta} + \Big( 2 \omega_c^2 - \frac{c^2}{2} - 2 i \, c \, \omega_c \Big) \bar{\alpha} \Big) e^{- i k x}.
\end{align*}
The fact that $U$ is an eigenfunction of the operator $\boL_c^\infty$ for a real eigenvalue $\lambda$ then amounts to the fact that $\lambda$ is a real eigenvalue of the complex matrix
$$
M_c^\infty(k) := \begin{pmatrix} c \, k + k^2 + 1 & 2 \omega_c^2 - \frac{c^2}{2} - 2 i \, c \, \omega_c \\ 2 \omega_c^2 - \frac{c^2}{2} + 2 i \, c \, \omega_c & - c \, k + k^2 + 1 \end{pmatrix},
$$
with eigenfunction $(\alpha, \beta) \in \C^2$. The characteristic polynomial of this matrix writes as
$$
P(X) = X^2 - \big( 2 k^2 + 2 \big) \, X + k^2 \, \big( k^2 + 4 \omega_c^2 \big).
$$
Since the discriminant of this polynomial is equal to
$$
\Delta = 4 \big( 1 + c^2 \, k^2 \big) > 0,
$$
it has two real eigenvalues given by
$$
\lambda_\pm(k) = k^2 + 1 \pm \sqrt{ 1 + c^2 \, k^2},
$$
which are also eigenvalues of the operator $\boL_c^\infty$ for any real number $k$.

At this stage, we observe that the functions $\lambda_\pm$ depend continuously on $k$, and tend to $+ \infty$ when $|k| \to + \infty$. Moreover they are non-negative, and $\lambda_-$ goes to $0$ as $|k| \to 0$. As a consequence of the intermediate value theorem, we conclude that the spectrum of the operator $\boL_c^\infty$ contains at least the interval $[0, + \infty)$.

Going back to the essential spectrum of the operator $\boL_c$, we consider a positive number $k$, and a corresponding eigenfunction $(\alpha(k), \beta(k))$ associated to the eigenvalue $\lambda_-(k)$ of the matrix $M_c^\infty(k)$. For $n \geq 1$, we next set
$$
U_k(x) := \alpha(k)\, e^{i k x} + \bar{\beta}(k) \, e^{- i kx}, \quad \text{ and } \quad V_n(x) = A_n \, \chi_n(x) \, U_k(x), \quad \forall x \in \R.
$$
Here, the function $\chi_n$ is given by
$$
\chi_n(x) = \frac{1}{\sqrt{n}} \, \chi \Big( \frac{x - n^2}{n} \Big), \quad \forall x \in \R,
$$
where $\chi$ denotes a smooth cut-off function equal to $1$ on $[- 1, 1]$, and to $0$ outside $(- 2, 2)$. In particular, the normalizing constant $A_n$ is chosen so that $\| V_n \|_{L^2(\R)} = 1$ is uniformly bounded with respect to $n$. By construction we check that $V_n \rightharpoonup 0$ in $L^2(\R)$, and we also have
\begin{align*}
\boL_c(V_n) - \lambda_{-}(k) V_n = A_n \, \chi_n \, \big( \boL_c^\infty(U_k) & - \lambda_{-}(k) \, U_k \big) + A_n \, \chi_n \, \big( \boL_c(U_k) - \boL_c^\infty(U_k) \big) \\
- & i \, c \, A_n \, \chi_n' \, U_k - A_n \, \chi_n'' \, U_k - 2 A_n \, \chi_n' \, U_k' \quad \to \, 0 \quad \text{ in } L^2(\R),
\end{align*}
as $n \to \infty$, by definition of the eigenfunction $(\alpha(k), \beta(k))$, of the operator $\boL_c^\infty$, and of the functions $\chi_n$. As a consequence of the Weyl criterion, we conclude that $\lambda_-(k)$ belongs to the essential spectrum of the operator $\boL_c$, so that this essential spectrum is equal to $[0, + \infty)$.
\end{proof}

We next compute the exact value of the unique negative eigenvalue $- \lambda_c$ and of the corresponding eigenfunction $\chi_c$ of the operator $\boL_c$.

\begin{lemma}
\label{lem:neg-value}
Let $c \in (- \sqrt{2}, \sqrt{2})$, with $c \neq 0$. The negative eigenvalue $- \lambda_c$ of the operator $\boL_c$ is given by
\begin{equation}
\label{eq:neg-value}
\lambda_c = \sqrt{1 - 2 \omega_c^2 + 4 \omega_c^4} - 1 + \omega_c^2.
\end{equation}
Moreover the corresponding eigenspace is spanned by the smooth function $\chi_c$ given by
\begin{align}
\chi_c(x) := \alpha_c \frac{\sinh(\omega_c \, x)}{\cosh(\omega_c \, x)^2} + \frac{i}{\cosh(\omega_c \, x)},\label{def:chi-c}
\end{align}
where we have set
\begin{equation}
\label{def:alpha-c}
\alpha_c := \frac{1}{c \omega_c} \Big( 1 - 4 \omega_c^2 + \sqrt{1 - 2 \omega_c^2 + 4 \omega_c^4} \Big).
\end{equation}
\end{lemma}

\begin{remark}
\label{rem:asympt-eigen}
Since $\omega_0 = 1/\sqrt{2}$, we recover the negative eigenvalue $- 1/2$ of the operator $\boL_0$ by taking the limit $|c| \to 0$ in the expression of $\lambda_c$. Observe also that $- \lambda_c$ is of order $\omega_c^4 $ in the transonic regime $|c| \to \sqrt{2}$, so that it tends to $0$ in this regime. 
\end{remark}

\begin{proof}
The proof relies on finding a good ansatz for a negative eigenfunction of the operator $\boL_c$. Once such an eigenfunction is constructed, the corresponding eigenvalue is necessarily equal to $- \lambda_c$ due to the property that this value is the unique negative eigenvalue by Lemma~\ref{lem:unique-eigen}.

With this argument in mind, we first rescale a possible negative eigenfunction $\chi$ by setting
$$
V(x) := \chi \Big( \frac{x}{\omega_c} \Big), \quad \forall x \in \R.
$$
If $\boL_c(\chi) = - \mu \chi$ for a positive number $\mu$, then the function $V = V_1 + i V_2$ solves the ordinary differential system
$$
\begin{cases} - c \omega_c V_2'(x) + \omega_c^2 V_1''(x) + \Big( \frac{6 \omega_c^2}{\cosh(x)^2} - 4 \omega_c^2 \Big) V_1(x) + 2 c \omega_c \tanh(x) V_2(x) = \mu V_1(x), \\
c \omega_c V_1'(x) + \omega_c^2 V_2''(x) + \Big( \frac{2 \omega_c^2}{\cosh(x)^2} - c^2 \Big) V_2(x) + 2 c \omega_c \tanh(x) V_1(x) = \mu V_2(x). \end{cases}
$$
We search for a solution of this system under the specific form
$$
V_1(x) = \alpha \frac{\sinh(x)}{\cosh(x)^2}, \quad \text{ and } \quad V_2(x) = \frac{\beta}{\cosh(x)}, \quad \forall x \in \R.
$$
Such a function $V$ solves the previous system if and only if
$$
\Big( 3 \beta c \omega_c - \alpha \big( 3 \omega_c^2 + \mu \big) \Big) \frac{\sinh(x)}{\cosh(x)^2} = 0,
$$
and
$$
\Big( \alpha c \omega_c + \beta \big( \omega_c^2 - c^2 - \mu \big) \Big) \frac{1}{\cosh(x)} = 0.
$$
Hence we are left with solving the real-valued system
$$
\begin{cases} 3 \beta c \omega_c - \alpha \big( 3 \omega_c^2 + \mu \big) = 0, \\ \alpha c \omega_c + \beta \big( \omega_c^2 - c^2 - \mu \big) = 0. 
\end{cases}
$$
In this direction, we can assume, by linearity of the eigenspace corresponding to the eigenvalue $- \mu$, that $\beta = 1$. Under this assumption, we have
$$
\mu = \omega_c^2 - c^2 + \alpha c \omega_c,
$$
and
$$
\alpha^2 c \omega_c + \alpha \big( 4 \omega_c^2 - c^2 \big) - 3 c \omega_c = 0. 
$$
Since $c \neq 0$, this equation has two solutions
$$
\alpha^\pm = \frac{1}{2 c \omega_c} \Big( c^2 - 4 \omega_c^2 \pm \sqrt{(4 \omega_c^2 - c^2)^2 + 12 c^2 \omega_c^2} \Big). 
$$
In case $\alpha = \alpha^-$, the value of the eigenvalue $- \mu$ is given by
$$
- \mu = \omega_c^2 + \frac{1}{2} c^2 + \frac{1}{2} \sqrt{(4 \omega_c^2 - c^2)^2 + 12 c^2 \omega_c^2} > 0,
$$
which is not possible since $- \mu$ is supposed to be negative. As a consequence, we have
\begin{align*}
\alpha = \alpha^+ = & \frac{1}{2 c \omega_c} \Big( c^2 - 4 \omega_c^2 + \sqrt{(4 \omega_c^2 - c^2)^2 + 12 c^2 \omega_c^2} \Big) \\
= & \frac{1}{c \omega_c} \Big( 1 - 4 \omega_c^2 + \sqrt{4 \omega_c^4 - 2 \omega_c^2 + 1} \Big) := \alpha_c,
\end{align*}
by using the formula $c^2 = 2 - 4 \omega_c^2$. Hence we are led to
$$
\mu = \omega_c^2 - 1 + \sqrt{4 \omega_c^4 - 2 \omega_c^2 + 1} := \lambda_c.
$$
Note here that
$$
\lambda_c = \omega_c^2 - 1 + \sqrt{(1 - \omega_c^2)^2 + 3 \omega_c^4} > 0,
$$
so that we have found the unique negative eigenvalue $- \lambda_c$ of the operator $\boL_c$, as well as its square integrable eigenfunction $\chi_c(x) = V_1(\omega_c \, x) + i V_2(\omega_c \, x)$.

Concerning Remark~\ref{rem:asympt-eigen}, we observe finally that
$$
\lambda_c \sim \frac{3 \omega_c^4}{2} \to 0, \quad \text{ and } \quad |\alpha_c| \sim \frac{\sqrt{2}}{\omega_c} \to + \infty, \quad \text{ as } |c| \to \sqrt{2},
$$
while
$$
\lambda_c \to \frac{1}{2} := \lambda_0, \quad \text{ and } \quad \alpha_c \to 0, \quad \text{ as } |c| \to 0.
$$
In particular, we have for all $x \in \R$,
$$
\chi_c(x) \to \chi_0(x) := \frac{1}{\cosh \big( \frac{x}{\sqrt{2}} \big)}, \quad \text{ as } |c| \to 0.
$$
\end{proof}

\begin{remark}
\label{rem: posi-eigen}
It follows from the proof of Lemma~\ref{lem:neg-value} that the operator $\boL_c$ also has an explicit positive eigenvalue
$$
\mu_c := 1 - \omega_c^2 + \sqrt{(1 - \omega_c^2)^2 + 3 \omega_c^4},
$$
with explicit square integrable eigenfunction $e_c$ given by
$$
e_c(x) := \frac{1}{c \omega_c} \Big( 1 - 4 \omega_c^2 - \sqrt{1 - 2 \omega_c^2 + 4 \omega_c^4} \Big) \frac{\sinh(\omega_c \, x)}{\cosh(\omega_c \, x)^2} + \frac{i}{\cosh(\omega_c \, x)}, \quad \forall x \in \R.
$$
Observe in particular that
$$
\mu_c \to \frac{3}{2}, \quad \text{ as } |c| \to 0, \quad \text{ and } \quad \mu_c \to 2, \quad \text{ as } |c| \to \sqrt{2}.
$$
\end{remark}

We finally describe the kernel of the operator $\boL_c$, which is naturally defined as the space of functions $V \in H^2(\R, \C)$ such that $\boL_c V = 0$. Due to the invariance by translation, we know that the derivative $S_c'$ belongs to this kernel. We now check that it actually spans it.

\begin{lemma}
\label{lem:ker-boL-c}
Let $c \in (- \sqrt{2}, \sqrt{2})$, with $c \neq 0$. The kernel of the operator $\boL_c$ is spanned by the function $S_c'$.
\end{lemma}

\begin{remark}
In view of the parity properties of the travelling wave $S_c$, the operator $\boL_c$ has therefore a trivial kernel when restricted to $H_s^2(\R)$. 
\end{remark}

\begin{proof}
We consider an element $V \in H^2(\R)$ of the kernel of the operator $\boL_c$, and split it into real and imaginary parts as $V_1 + i V_2$. Splitting also the dark soliton $S_c$ into real and imaginary parts
$$
S_c(x) = \sqrt{2} \omega_c \tanh \big( \omega_c \, x \big) - \frac{i c}{\sqrt{2}} = R_c(x) + i \, I_c(x),
$$
we obtain the following system for the null direction $V$:
 $$
 \begin{cases} - V_1'' + c \, V_2' - V_1 \big( 1 - R_c^2 - I_c^2 \big) + 2 \big( V_1 R_c + V_2 I_c \big) \, R_c = 0, \\ - V_2'' - c \, V_1' - V_2 \big( 1 - R_c^2 - I_c^2 \big) + 2 \big( V_1 R_c + V_2 I_c \big) \, I_c = 0. \end{cases}
$$
Introducing the vector $V := (V_1, V_2)^t$ and abusing notation slightly, we can write this system as
$$
\boL_c V := - V'' + c \, J \, V' + M_c \, V = 0,
$$
where 
\begin{equation}
\label{eq:M-c-matrix}
J := \begin{pmatrix} 0 & 1 \\ - 1 & 0 \end{pmatrix} \quad \text{ and } \quad M_c := \begin{pmatrix} 3 R_c^2 + I_c^2 - 1 & 2 R_c I_c \\ 2 R_c I_c & 3 I_c^2 + R_c^2 - 1 \end{pmatrix}.
\end{equation}
We then look for a decomposition of the operator $\boL_c$ as
$$
\boL_c = \tilde{\boA}_c^* \, \boA_c,
$$
where the operators $\tilde{\boA}_c$ and $\boA_c$ are given by the ansatz
$$
\boA_c = \partial_x + B_c(x), \quad \text{ and } \quad \tilde{\boA}_c = \partial_x + \tilde{B}_c(x).
$$
Plugging these expressions into the decomposition of the operator $\boL_c$ and comparing coefficients, we check that this decomposition does exist when we can solve the system
$$
\begin{cases}
\tilde{B}_c(x) = B_c(x)^{t} - c \, J, \\ - B_c'(x) + B_c(x)^2 + c \, J \, B_c(x) = M_c(x).
\end{cases}
$$
Since both the vectors $V_+ := (R_c', I_c')^t$ and $V _- := (I_c, - R_c)^t$ solve pointwise the equation $\boL_c \, V = 0$, it is natural to impose that the matrix
$$
\Pi_c = \begin{pmatrix} I_c & R_c' \\ - R_c & I_c' \end{pmatrix}
$$
satisfies the condition
$$
\boA_c \Pi_c = \partial_x \Pi_c + B_c \, \Pi_c = 0.
$$
Note here that the determinant of the matrix $\Pi_c$ is equal to
$$
\text{det} \big( \Pi_c(x) \big) = R_c(x) \, R_c'(x) + I_c(x) \, I_c'x) = 2 \omega_c^3 \tanh \big( \omega_c \, x \big) \Big( 1 - \tanh \big( \omega_c \, x \big)^2 \Big), \quad \forall x \in \R, 
$$
so that this matrix is invertible everywhere apart from $x = 0$. In particular, we obtain
$$
B_c(x) := - \partial_x \Pi_c(x) \, \Pi_c(x)^{-1} = \begin{pmatrix} 2 \omega_c \tanh(\omega_c \, x) & - c \\ 0 & - \frac{2 \omega_c}{\sinh(2 \omega_c \, x)} \end{pmatrix}, \quad \forall x \neq 0.
$$
With this definition at hand, we deduce from the identity $\boL_c \, \Pi_c = 0$ that
$$
- B_c'(x) + B_c(x)^2 + c \, J \, B_c(x) = \Pi_c''(x) \, \Pi_c(x)^{- 1} - c \, J \Pi_c'(x) \, \Pi_c(x)^{-1} = M_c(x),
$$
which is sufficient to obtain the decomposition
\begin{equation}
\label{eq:dec-matrix-boL-c}
\boL_c = \big( - \partial_x + B_c(x) + c \, J \big) \big( \partial_x + B_c(x) \big),
\end{equation}
everywhere apart from $x = 0$.

Thus, on the two intervals $I_- := (- \infty, 0)$ and $I_+ := (0, \infty)$, the vector $\boA_c \, V = \partial_x V + B_c(x) \, V$ is in the kernel of the operator $\tilde{\boA}_c^* = - \partial_x + B_c(x) + c \, J$. Note here that, by the Sobolev embedding theorem, the vector $\boA_c \, V$ is continuously differentiable on the two intervals $I_\pm$. Hence the kernel of the operator $\tilde{\boA}_c^*$ must be understood in the previous claim as the two-dimensional space of continuously differentiable functions $W$ on $I_\pm$, which solve the ordinary differential equation
$$ 
W'(x) = \big( B_c(x) + c \, J \big) W(x).
$$

In order to describe this kernel completely, we compute
 $$
 B_c(x) + c \, J = \begin{pmatrix} 2 \omega_c \tanh(\omega_c \, x) & 0 \\ - c & - \frac{2 \omega_c}{\sinh(2 \omega_c \, x)} \end{pmatrix}, \quad \forall x \neq 0.
 $$
Therefore, the previous ordinary differential equation can be written as the system
$$
\begin{cases} W_1'(x) = 2 \omega_c \tanh(\omega_c \, x) \, W_1(x), \\ W_2'(x) = - c W_1(x) - \frac{2 \omega_c}{\sinh(2 \omega_c \, x)} \, W_2(x), \end{cases} \quad \forall x \in I_\pm.
$$
The one-dimensional space of the solutions of the first equation in this system is spanned by the function $W_1(x) = \cosh(\omega_c \, x)^2$, so that solving the second one reduces to solve the ordinary differential equation
$$
W_2'(x) = - c \cosh(\omega_c \, x)^2 - \frac{2 \omega_c}{\sinh(2 \omega_c \, x)} \, W_2(x).
$$
The one-dimensional space of solutions of the corresponding homogeneous equation is spanned by the function $W_2(x) = \coth(\omega_c \, x)$, and by variation of parameters, a special solution is given by the function $W_2(x) = - c \sinh(2 \omega_c \, x)/(4 \omega_c)$. In conclusion, the kernel of the operator $\tilde{\boA}_c$ is spanned by the two functions
$$
W_+(x) := \begin{pmatrix} \cosh(\omega_c \, x)^2 \\ - \frac{c}{4 \omega_c} \sinh(2 \omega_c \, x) \end{pmatrix} \quad \text{ and } \quad W_-(x) := \begin{pmatrix} 0 \\ \coth(\omega_c \, x) \end{pmatrix}.
$$

As a consequence, when $V$ lies in the kernel of the operator $\boL_c$, the vector $\boA_c \, V$ must be a linear combination of these two functions on the two intervals $I_\pm$. Since the vector $\boA_c \, V$ is square integrable at $\pm \infty$, whereas none of the two functions $W_\pm$ is, the vector $\boA_c \, V$ must be identically equal to $0$ on these two intervals. Hence we have on both these intervals
$$
\partial_x \big( \Pi_c(x)^{- 1} \, V(x) \big) = \Pi_c(x)^{- 1} \Big( V'(x) - \partial_x \Pi_c(x) \Pi_c(x)^{- 1} \, V(x) \Big) = 0,
$$
so that the vector $V$ is a linear combination of the two columns of the matrix $\Pi_c(x)$, that is of the vectors $V_+(x)$ and $V_-(x)$. Again only the vector $V_+$ is square integrable on these intervals, so that $V$ is equal to $\alpha_\pm \, V_+$ on the intervals $I_\pm$ for some real numbers $\alpha_\pm$. Since the function $V$ is continuously differentiable on $\R$, we necessarily have $\alpha_+ = \alpha_-$, which amounts to claim that the kernel of the operator $\boL_c$ is spanned by the derivative $S_c'$.
\end{proof}

\begin{remark}
\label{rem:kernel}
From the previous computations, one can check that the four-dimensional space of the twice continuously differentiable solutions $V$ of the ordinary differential equation $\boL_c \, V = 0$ is spanned by the functions $S_c'$ and $i S_c$, as well as by the functions
$$
V_-(x) := \frac{c}{2 \omega_c^2} \Big( \omega_c \, x - \frac{3 \omega_c \, x}{2 \cosh(\omega_c \, x)^2} - \frac{3 \sinh(\omega_c \, x)}{2 \cosh(\omega_c \, x)} \Big) + \frac{i}{\omega_c} \Big( \frac{\omega_c \, x \sinh(\omega_c \, x)}{\cosh(\omega_c \, x)} - 1\Big),
$$
and
\begin{align*}
V_+(x) := & \frac{1}{16 \omega_c^3} \Big( - 2 c^2 \omega_c \, x + \frac{3 \omega_c \, x}{\cosh(\omega_c \, x)^2} + 2 (1 - c^2) \sinh(\omega_c \, x) \cosh(\omega_c \, x) + \frac{3 \sinh(\omega_c \, x)}{\cosh(\omega_c \, x)} \Big) \\
& - \frac{c \, i}{4 \omega_c^2} \Big( \frac{\omega_c \, x \sinh(\omega_c \, x)}{\cosh(\omega_c \, x)} + \sinh(\omega_c \, x)^2\Big),
\end{align*}
corresponding to the functions $W_\pm$ in the kernel of the operator $\tilde{\boA}_c$.
\end{remark}

\begin{merci}
The authors acknowledge support from CY Initiative of Excellence (Grant ``Investissements d'Avenir'' ANR-16-IDEX-0008). P.~Gravejat is also grateful to A.~Aftalion, E.~Pacherie, \'E.~Sandier and F.~Valet for interesting and helpful discussions while preparing this manuscript.
\end{merci}

\bibliographystyle{plain}
\bibliography{Bibliogr}

\end{document}